\documentclass[a4paper,reqno,11pt]{amsart}
\numberwithin{equation}{section}
\usepackage{amsfonts,txfonts}
\usepackage{amsmath,amscd,amssymb}
\usepackage{graphicx,epsfig}
\usepackage{array}
\usepackage{verbatim}
\usepackage[enableskew]{youngtab}
\usepackage[notref,notcite,final]{showkeys}
\usepackage{ytableau}
\usepackage{fourier}
\usepackage{tikz}
\usepackage{tikz-cd}
\usepackage{braket}

\usepackage{mathrsfs}  

\usepackage{url}
\input xy
\xyoption{all}

\usepackage[colorlinks=true, pdfstartview=FitV, citecolor=green, urlcolor=blue]{hyperref}	

\definecolor{cardinal}{rgb}{0.77, 0.12, 0.23}
\definecolor{maroon}{rgb}{128, 0, 0}
\definecolor{glasgowblue}{rgb}{0.16, 0.32, 0.75}
\definecolor{applegreen}{rgb}{0.55, 0.71, 0.0}
\newcounter{Todo}

\newtheorem{theorem}{Theorem}
\theoremstyle{plain}

\newtheorem{corollary}[theorem]{Corollary}
\newtheorem{definition}[theorem]{Definition}
\newtheorem{example}[theorem]{Example}
\newtheorem{lemma}[theorem]{Lemma}

\newtheorem{proposition}[theorem]{Proposition}
\newtheorem{remark}[theorem]{Remark}

\numberwithin{theorem}{section}
\numberwithin{equation}{section}
\numberwithin{figure}{section}

\newcommand{\B}{\Phi}

\newcommand{\N}{\mathbb{N}}
\newcommand{\Q}{\mathbb{Q}}
\newcommand{\R}{\mathbb{R}}
\newcommand{\C}{\mathbb{C}}

\newcommand{\V}{\mathsf{V}}
\newcommand{\X}{\mathbb{X}}
\newcommand{\Z}{\mathbb{Z}}

\newcommand{\sP}{\mathsf{P}}
\newcommand{\SP}{\mathsf{SP}}

\newcommand{\OP}{\mathsf{OP}}

\newcommand{\cH}{\mathcal{H}}
\newcommand{\cR}{\mathcal{R}}

\newcommand{\sT}{\mathsf{T}}
\newcommand{\bQ}{{\bf Q}}
\newcommand{\h}{\mathfrak{h}}

\newcommand{\p}{\delta}
\newcommand{\q}{\epsilon}
\newcommand{\e}{\mathsf{e}}
\newcommand{\m}{\mathsf{m}}

\newcommand{\het}{\rm{ht}}
\newcommand{\wid}{\rm{wd}}

\newcommand{\wt}{\text{\rm wt}}
\newcommand{\Wt}{\text{\rm Wt}}

\newcommand{\End}{\operatorname{End}}
\newcommand{\id}{\operatorname{id}}

\newcommand{\mb}[1]{\mathbb{#1}}
\newcommand{\mc}[1]{\mathcal{#1}}
\newcommand{\mf}[1]{\mathfrak{#1}}

\newcommand{\bs}[1]{\boldsymbol{#1}}
\newcommand{\op}[1]{\operatorname{#1}}

\newcommand{\prob}{\rm{prob}}

\newcommand{\vertex}[4]{\tikz[baseline=1ex]{
\draw[black] (0,0) -- (0,0.5);
\draw[black] (-0.25, 0.25) -- (0.25, 0.25);
\node at (0,-0.2) {$#4$};
\node at (0,0.7) {$#2$};
\node at (0.39,0.25) {$#3$};
\node at (-0.39,0.25) {$#1$};}}

\newcommand{\turnup}{\tikz[baseline=1ex]{
\draw[black] (0,0) -- (0,0.5);
\filldraw[color=black, fill=white] (0,0) circle (2pt);
\filldraw[black] (0,0.5) circle (2pt);
\draw[black] (-0.25, 0.25) -- (0.25, 0.25);
\filldraw[black] (0.25,0.25) circle (2pt);
\filldraw[color=black, fill=white] (-0.25,0.25) circle (2pt);} }

\newcommand{\turndown}{\tikz[baseline=1ex]{
\draw[black] (0,0) -- (0,0.5);
\filldraw[black] (0,0) circle (2pt);
\filldraw[color=black, fill=white] (0,0.5) circle (2pt);
\draw[black] (-0.25, 0.25) -- (0.25, 0.25);
\filldraw[color=black, fill=white] (0.25,0.25) circle (2pt);
\filldraw[black] (-0.25,0.25) circle (2pt);} }

\newcommand{\horizontal}{\tikz[baseline=1ex]{
\draw[black] (0,0) -- (0,0.5);
\filldraw[color=black, fill=white] (0,0) circle (2pt);
\filldraw[color=black, fill=white] (0,0.5) circle (2pt);
\draw[black] (-0.25, 0.25) -- (0.25, 0.25);
\filldraw[black] (0.25,0.25) circle (2pt);
\filldraw[black] (-0.25,0.25) circle (2pt);} }

\newcommand{\vertical}{\tikz[baseline=1ex]{
\draw[black] (0,0) -- (0,0.5);
\filldraw[black] (0,0) circle (2pt);
\filldraw[black] (0,0.5) circle (2pt);
\draw[black] (-0.25, 0.25) -- (0.25, 0.25);
\filldraw[color=black, fill=white] (0.25,0.25) circle (2pt);
\filldraw[color=black, fill=white] (-0.25,0.25) circle (2pt);} }

\newcommand{\fullvertex}{\tikz[baseline=1ex]{
\draw[black] (0,0) -- (0,0.5);
\filldraw[black] (0,0) circle (2pt);
\filldraw[black] (0,0.5) circle (2pt);
\draw[black] (-0.25, 0.25) -- (0.25, 0.25);
\filldraw[black] (0.25,0.25) circle (2pt);
\filldraw[black] (-0.25,0.25) circle (2pt);} }

\newcommand{\emptyvertex}{\tikz[baseline=1ex]{
\draw[black] (0,0) -- (0,0.5);
\filldraw[color=black, fill=white] (0,0) circle (2pt);
\filldraw[color=black, fill=white] (0,0.5) circle (2pt);
\draw[black] (-0.25, 0.25) -- (0.25, 0.25);
\filldraw[color=black, fill=white] (0.25,0.25) circle (2pt);
\filldraw[color=black, fill=white] (-0.25,0.25) circle (2pt);} }

\newcommand{\turnUp}{\tikz[baseline=1ex]{
\draw[black] (0,0) -- (0,0.5);
\filldraw[color=black, fill=white] (0,0.5) circle (2pt);
\filldraw[black] (0,0) circle (2pt);
\draw[black] (-0.25, 0.25) -- (0.25, 0.25);
\filldraw[black] (0.25,0.25) circle (2pt);
\filldraw[color=black, fill=white] (-0.25,0.25) circle (2pt);} }

\newcommand{\turnDown}{\tikz[baseline=1ex]{
\draw[black] (0,0) -- (0,0.5);
\filldraw[black] (0,0.5) circle (2pt);
\filldraw[color=black, fill=white] (0,0) circle (2pt);
\draw[black] (-0.25, 0.25) -- (0.25, 0.25);
\filldraw[color=black, fill=white] (0.25,0.25) circle (2pt);
\filldraw[black] (-0.25,0.25) circle (2pt);} }

\begin{document}

\title[Vertex operators via exactly solvable lattice models]{Vertex operators for Schur and Schur's Q-functions via\\ exactly solvable lattice models}
	
\author{Ben Brubaker}
\address[B.~Brubaker]{School of Mathematics, University of Minnesota, United States
	}
\email{brubaker@umn.edu}	
	
\author{Andrew Hardt}
\address[A.~Hardt]{Department of Mathematics, Towson University, United States
	}
\email{ahardt@towson.edu}

\author{Christian Korff}
\address[C.~Korff]{School of Mathematics and Statistics, University of Glasgow, 
	United Kingdom}
\email{christian.korff@glasgow.ac.uk}

\author{Simon Wood}
\address[S.~Wood]{School of Mathematics, Cardiff University, 
	United Kingdom}
\email{woodsi@cardiff.ac.uk}


\begin{abstract}
Vertex operators for symmetric functions play an important role in representation theory and integrable hierarchies of PDEs such as the Kadomtsev-Petiashvili hierarchies of type A and $B$. In this article we give a novel construction of the vertex operators for Schur and Schur's Q-functions over the integers. Previously known expressions for these vertex operators are given in terms of Dirac (charged) or Majorana (neutral) fermions. Here we realise them in terms of transfer matrices of an exactly solvable lattice model from statistical mechanics, the asymmetric six-vertex model. This allows us to work over the integers and directly relate our construction to the Grothendieck rings for linear and projective representations of the symmetric groups. We also use our approach to give a new combinatorial description of the product structure on both rings.
\end{abstract}

\maketitle

\tableofcontents
\section{Introduction}

In this article we use exactly solvable lattice models in the sense of Baxter \cite{Baxter:book}, so-called five and six-vertex models, to give a novel combinatorial description of the Grothendieck ring $\cR_A$ of {\em linear} representations and of the ring $\cR_B$ of {\em projective} representations of the symmetric groups $S_n$, the Weyl groups of type A. Let us briefly explain the notation. There exists an equivalence of categories that maps the projective representations of $S_n$ to so-called `spin representations' of the double cover $\tilde B_n$ of the hyperoctahedral group $B_n$, the Weyl group of type B; see  \cite{jozefiak1990class}. Hence, we have chosen the notation for both rings according to the type of their respective Weyl groups. This shift of perspective from projective representations of $S_n$ to spin representations for type B greatly simplifies some technical aspects of the definition of the ring $\cR_B$; see e.g. \cite{wan2011lectures} and references therein.

\subsection{Grothendieck rings and characteristic maps}
We recall that $\cR_A=\bigoplus_{n\ge 0}K_0(\C S_n\text{-mod})$ can be given the structure of a graded ring by considering the `outer tensor product' 
\begin{equation}
M\boxtimes N:=\mathrm{ind}_{S_m\times S_n}^{S_{m+n}}M\otimes N
=\C S_{m+n}\otimes_{S_{m}\times S_n}(M\otimes N)\;,
\end{equation}
where $M\in K_0(\C S_m\text{-mod})$ and $N\in K_0(\C S_n\text{-mod})$. The resulting ring (over the integers $\Z$) is unital and associative. Moreover, it carries a natural inner product $\langle\bullet\,,\,\bullet\rangle_A=\bigoplus_{n\ge 0}\langle\bullet\,,\,\bullet\rangle_{S_n}$ that is induced by the standard inner product on each Grothendieck group for fixed $n$,
\begin{equation}\label{typeAbracket}
\langle M,N\rangle_{S_n}=\dim\op{Hom}_{S_n}(M,N),\qquad\forall M,N\in K_0(\C S_n\text{-mod})\;.
\end{equation}
There is a well-known (isometric) ring isomorphism, called the {\em Frobenius characteristic map}, $\op{ch}_A:\cR_A\to \Lambda$, where $\Lambda=\lim\limits_{\longleftarrow}\Z[x_1,\ldots,x_n]^{S_n}$ is the projective limit of symmetric polynomials in the category of graded rings; see \cite[Chapter I]{Macdonald:symmetric} for details. This ring isomorphism sends a simple $S_n$-module $X_\lambda$ to a Schur function $s_\lambda$. Using Schur-Weyl duality, the latter also have the interpretation as Weyl characters of the general linear group $\mathrm{GL}_m(\C)$ if we restrict to $m$ variables.

Similarly, one can define an outer tensor product and ring structure for type B. We recall that the group algebra of $\tilde B_n$ can be identified with the {\em Clifford-Hecke algebra} $\mc{H}_n=\op{Cl}_n\rtimes\C S_n$, which is a superalgebra consisting of the skew ring of a Clifford algebra $\op{Cl}_n$ and the symmetric group algebra $\C S_n$. There also exists an exact functor from the category of $\mc{H}_n$-modules to the category of `spin representations' of the symmetric group; see e.g. \cite{brundan2001hecke,kleshchev2005linear} for details. Setting $\cR_B=\bigoplus_{n\ge 0}K_0(\cH_n\text{-mod})$ one defines a graded product via
\begin{equation}
    M\boxtimes N:=\op{ind}_{\mc{H}_{m,n}}^{\mc{H}_{m+n}}M\otimes N=\cH_{m+n}\otimes_{\cH_{m,n}}(M\otimes N)\;,
\end{equation}
where $M\in K_0(\cH_m\text{-mod}),\;N\in K_0(\cH_n\text{-mod})$ and $\mc{H}_{m,n}\subset\mc{H}_{m+n}$ is the subalgebra generated by $\op{Cl}_{m+n}$ and $\C S_m\otimes\C S_n$. 
For further details see e.g. the textbook \cite{kleshchev2005linear} as well as the exposition in \cite{wan2011lectures} and references therein. As in type A we choose the natural inner product on each Grothendieck group $K_0(\cH_n\text{-mod})$,
\begin{equation}\label{typeBbracket}
    \langle M,N\rangle_{\tilde B_n}=\dim\op{Hom}_{\tilde B_n}(M,N),\quad\forall M,N\in K_0(\cH_n\text{-mod}),
\end{equation}
and, as before, we define an inner product on $\cR_B$ by setting $\langle\bullet,\bullet\rangle_B=\bigoplus_{n}\langle\bullet,\bullet\rangle_{\tilde B_n}$.

An analogue of a characteristic map for $\cR_B$ was considered from both viewpoints, the one from projective representations \cite{Stembridge89} and the one from the hyperoctahedral group \cite{jozefiak1990class}. Here we shall adopt the latter one: for an odd partition $\mu\in\OP\subset\sP$ of $n$ consider the tensor product $\cH_\mu=\cH_{\mu_1}\otimes\cdots\otimes\cH_{\mu_\ell}$ and denote by $S_\mu=S_{\mu_1}\times\cdots\times S_{\mu_\ell}$ the corresponding Young subgroup. Then one has the following (see e.g \cite{wan2011lectures} and \cite{Macdonald:symmetric}): there exists a ring isomorphism  $\op{ch}_B:\cR_B\to\Lambda$ that sends the induced $\cH_n$-module 
    \begin{equation}\label{qmodule}
    M^\mu:=\cH_n\otimes_{\C S_\mu}\mb{1}_n\simeq\cH_n\otimes_{\cH_\mu}(\op{Cl}_{\mu_1}\otimes\cdots\otimes\op{Cl}_{\mu_\ell})
    \end{equation}
    to the symmetric function $\op{ch}_B(M^\mu)=q_\mu=q_{\mu_1}\ldots q_{\mu_\ell}$, where the individual factors are given in terms of the generating function
\begin{equation}\label{Q}
Q(z)=\sum_{n\ge 0}z^nq_n=\prod_{i>0}\frac{1+zx_i}{1-zx_i}\;.
\end{equation}
If we restrict the codomain of this map to the subring $\Gamma=\Z[q_1,q_3,q_5,\ldots]\subset\Lambda$, then $\op{ch}_B:\cR_B\to\Gamma$ becomes an isomorphism, which we call the characteristic map of type B.

There also exists an analogue of Schur-Weyl duality for type B, which is called {\em Sergeev-Schur duality}, a double centraliser statement regarding the Clifford-Hecke algebra $\cH_n$ and the universal enveloping algebra of $\mf{q}(m)$, the so-called {\em queer Lie superalgebra}. Define Schur's $Q$-functions $Q_\lambda\in\Gamma$ with $\lambda\in\SP_n$ a strict partition (all parts are distinct) of length $\ell(\lambda)\le n$ to be the coefficient of $z^\lambda=z_1^{\lambda_1}z_2^{\lambda_2}\cdots$ in the formal power series expansion \cite[III.8, (8.8)]{Macdonald:symmetric}
\begin{equation}\label{SchursQ}
Q(z_1)Q(z_2)\cdots Q(z_n)\prod_{1\le i<j\le n}\frac{z_i-z_j}{z_i+z_j}=\sum_{\lambda\in\SP_n}Q_\lambda(x) z^\lambda\;.
\end{equation}
The functions $\{Q_\lambda\}_{\lambda\in\SP}$ with $\SP=\bigcup_{n>0}\SP_n$ are a basis of $\Gamma$ and can be identified with the characters of simple $\mf{q}(m)$-modules if we restrict to $m$ variables.

Finally, both rings $\cR_A$ and $\cR_B$ and their corresponding characteristic maps are known to be related, because the Clifford-Hecke algebra $\cH_n$ contains the symmetric group algebra as a subalgebra. More precisely, there exists a family of functors $F_n:S_n\text{-mod}\to\cH_n\text{-mod}$ with $F_n:M\mapsto\op{ind}_{\C S_n}^{\cH_n}M$ which induces a ring epimorphism $\Pi:\cR_A\twoheadrightarrow\cR_B$ and, moreover, we have that $\op{ch}_B(M)=\op{ch}_A(\op{res}^{\cH_n}_{\C S_n}M)$ for all $M\in K_0(\cH_n\text{-mod})$, where $\op{res}$ is the restriction functor; see e.g. \cite{wan2011lectures} for further details.

\subsection{Heisenberg actions on Grothendieck rings}
One of the key ingredients we will use in our discussion is the boson-fermion correspondence from mathematical physics. The latter is an isomorphism of Heisenberg modules where on one side one has the bosonic Fock space, corresponding to the ring of symmetric functions, and on the other side a fermionic Fock space; see e.g. the text books \cite{kac1998vertex,kac1990infinite,miwa2000solitons,kac2013bombay}. In the mathematical physics literature, the Heisenberg algebra and the boson-fermion correspondence are commonly discussed over the base of $\C$ or $\Q$. In this article we wish to work over the integers $\Z$ instead in order to relate the action of the Heisenberg algebra directly to the induction and restriction functors acting on the Grothendieck rings $\cR_A$ and $\cR_B$.

Denote by $\mb{1}_n$ the trivial $S_n$-module and by  $h_n=\mb{1}_n\boxtimes\bullet$ the multiplication operator $K_0(S_m\text{-mod})\to K_0(S_{m+n}\text{-mod})$. Employing Frobenius reciprocity,
\[
\langle \mathrm{ind}_{S_m\times S_n}^{S_{m+n}}M\otimes N,U\rangle_{S_{m+n}}=
\langle M\otimes N,\mathrm{res}_{S_m\times S_n}^{S_{m+n}}U\rangle_{S_m\times S_n},
\]
where $\mathrm{res}$ is the restriction functor, one can also define the adjoint operator $h^\perp_n:K_0(S_m\text{-mod})\to K_0(S_{m-n}\text{-mod})$. Here $h^\perp_{n}$ acts trivially for $m<n$ and we set $h_0=h^\perp_0=1$, the identity map. The family $\{h_n,h^\perp_n~:~n\in\Z_{\ge 0}\}$ of operators in $\End\mc{R}_A$ generates a representation of what we call the {\em integral Heisenberg algebra} $\h_A$ of type A. In order to describe the commutation relations of the generators $h_n$ and $h^\perp_n$, it is convenient to introduce the following current operators where $z$ is a formal indeterminate,
\begin{equation}\label{H&Hperp}
    H(z)=\sum_{n\ge 0}h_nz^n\qquad\text{and}\qquad
    H^\perp(z)=\sum_{n\ge 0}h^\perp_nz^{n}\;.
\end{equation}
Under the characteristic map $\op{ch}_A$ the operators $h_n$ correspond in $\End\Lambda$ to multiplication with the complete symmetric function of degree $n$ and by abuse of notation we shall use the same notation for both. The following result is well-known; see e.g. \cite[I.5, Ex. 29]{Macdonald:symmetric}.
\begin{lemma}\label{lem:heis}
The operators $h_n,h_n^\perp$ with $n\in\Z_{\ge 0}$ are subject to the relations 
\begin{gather}\label{heis_rel}
H^\perp(z) H(w)=(1-z w)^{-1}H(w) H^\perp(z),\\
H(z)H(w)=H(w)H(z),\qquad\label{heis_rel2}
H^\perp(z)H^\perp(w)=H^\perp(w)H^\perp(z),
\end{gather}
where the above identities are understood in terms of formal power series in the variables $z,w$.
\end{lemma}

Alternatively, one can also consider taking the outer tensor product with the alternating sign representation $\varepsilon_n$ of $S_n$. Denote the corresponding multiplication operator by $e_n=\varepsilon_n\boxtimes\bullet$ and its adjoint by $e_n^\perp$, then the  $\{e_n,e_n^\perp~:~n\in\Z_{\ge 0}\}$ generate the same subalgebra  $\h_A\subset\End\mc{R}_A$ and the corresponding current operators $E(z)$ and $E^\perp(z)$ satisfy relations analogous to \eqref{heis_rel}. In fact, $\omega:\h_A\to\h_A$ with $h_n\mapsto e_n$ and $h_n^\perp\mapsto e^{\perp}_n$ defines an algebra automorphism which is closely related to the antipode when considering $\cR_A$ as a Hopf algebra.\footnote{Define  $S:\cR_A\to\cR_A$, $X_\lambda\mapsto (-1)^{|\lambda|}X_{\lambda'}$ with $\lambda'$ denoting the conjugate partition, then $\cR_A$ together with the induction and restriction functors forms a self-dual commutative and co-commutative Hopf algebra.} In what follows we will use both presentations of $\h_A$.

For type B one considers instead the action of the multiplication operators $q_n=\tilde X_n\boxtimes\bullet$, where the role of the trivial (alternating) representation is now played by the so-called `basic spin representation' $\tilde X_n\simeq\op{Cl}_n$ of $\cH_n$, where $\op{Cl}_n$ acts on itself and $S_n$ acts by permuting the generators of $\op{Cl}_n$. Under the characteristic map $\op{ch}_B$ the operators $q_n$ correspond in $\End\Gamma$ to multiplication by the symmetric functions defined in \eqref{Q} and we have used again the same notation for both. 

We shall denote the adjoint of $q_n$ with respect to the inner product \eqref{typeBbracket} by $q^{\Perp}_n$. The family $\{q_n,q^\Perp_n~:~n\in\N\}$ generates a subalgebra $\h_B\subset\End\cR_B$, which we shall call the {\em integral twisted Heisenberg algebra} or the {\em integral Heisenberg algebra} of type B. Its defining relations are summarised in the following lemma; see e.g. \cite[III.8, Ex. 8]{Macdonald:symmetric}.

\begin{lemma}\label{lem:heisB}
Introduce the currents $Q^\bullet(z)=\sum_{r\ge 0}z^rq^\bullet_r$, where $q_0=q^\Perp_0=1$. The latter are subject to the relations 
\begin{gather}\label{twheis_rel}
Q^\Perp(z) Q(w)=\frac{1+z w}{1-z w}Q(w) Q^\Perp(z),\qquad Q(z)Q(-z)=Q^\Perp(z)Q^\Perp(-z)=1,\\
Q(z)Q(w)=Q(w)Q(z),\qquad
Q^\Perp(z)Q^\Perp(w)=Q^\Perp(w)Q^\Perp(z)\;.
\end{gather} 
\end{lemma}
Note that due to the second relation only the generators $q_n,q^\Perp_n$ with $n\in 2\Z_{\ge 0}+1$ are algebraically independent. 


\subsection{Main Results: Vertex operators and the asymmetric six-vertex model}

The actual computations of the product expansion in $\mc{R}_A$, the Littlewood-Richardson rule, or the computation of structure constants of $\cR_B$, are formulated in terms of the combinatorics of partitions and tableaux; see e.g. \cite{fulton1997young}. The multiplication of symmetric functions and their expansions are often impractical and too cumbersome for actual computations. 

\begin{figure}
\centering
\includegraphics[width=.9\textwidth]{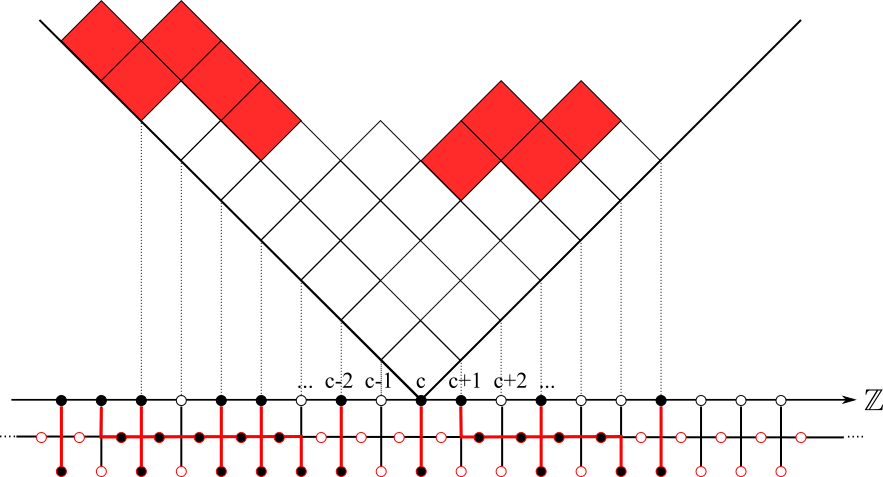} 
\caption{A graphical depiction of the bijection between Maya diagrams and Young diagrams of partitions of fixed charge $c$ for $\lambda=(6,4,3,3,2,1,1)$. Below a single row of six-vertex configurations that lead to the addition of a broken rim hook indicated in red.}
\label{fig:BFcorrespondence}
\end{figure}

Therefore, we shall consider instead combinatorial versions of the characteristic maps $\op{ch}_A$ and $\op{ch}_B$ that exploit the boson-fermion correspondence (over the integers) and exactly solvable lattice models in statistical mechanics, such as the five and six-vertex models. The latter offer the advantage of providing an intuitive graphical calculus for handling the related combinatorics of Young diagrams and their tableaux.

\subsection{The boson-fermion correspondence of type A}
Our starting point for type A is the following known bijection between Young diagrams of partitions $\lambda$ and so-called Maya diagrams $\ket{\lambda}$ (of fixed charge $c\in\Z$), doubly infinite sequences of black and white go-stones, that stabilise at $\pm\infty$; see Figure \ref{fig:BFcorrespondence} for an example. Precise definitions and references will be provided in the text. 

Our first result is the definition of a combinatorial operator directly on the $\Z$-span of Maya diagrams that yields the expansions $h_r.X_\lambda=\mb{1}_r\boxtimes X_\lambda$ and $e_r.X_\lambda=\varepsilon_r\boxtimes X_\lambda$, where $X_\lambda$ is a simple module of $S_{|\lambda|}$ which we identify with its corresponding Maya diagram via the bijection in Figure \ref{fig:BFcorrespondence}. Namely, let $a_i,b_i$ with $i\ge 1$ be a set of commuting indeterminates and consider the (asymmetric) six-vertex model on a square lattice with $n$ rows and infinitely many columns labelled by the integers $\Z$. On each lattice edge we are allowed to either place a black go-stone (electron) or white go-stone (positron) such that at each vertex $(i,j)\in[1,n]\times\Z$ only one of the following six weighted configurations occurs:
\begin{equation}
    \label{RQ}
    \underset{1}{\emptyvertex}\qquad\underset{b_i}{\fullvertex}\qquad
    \underset{1}{\vertical}\qquad\underset{a_i}{\horizontal}\qquad
    \underset{a_i+b_i}{\turndown}\qquad\underset{1}{\turnup}\quad.
\end{equation}
Here it is understood that the black and white go-stones placed on the edges need to match the one from adjacent vertices and that the weights below each vertex depend on the lattice row $i$. The weight of a lattice configuration is then simply the product over all of its vertex weights.

In order to obtain lattice configurations with a well-defined weight (finite monomials in the $a_i,b_i$) we impose in the horizontal direction of the lattice the boundary conditions that in lattice columns with $j\ll -1$ only vertices of the type $\vertical$ and in columns with $j\gg 1$ only vertices of type $\emptyvertex$ are allowed. For given $\lambda,\mu\in\sP$ and $n\ge 1$ we impose also boundary conditions on the upper and lower vertical edges of the square lattice as follows: 
\begin{itemize}
\item the vertices in row 1 that have a black go-stone on the top vertical edge must occur in the columns labelled by $\mu_j+1-j$ with $j>0$;
\item the vertices in row $n$ that have a black go-stone on the lower vertical edge must occur in the columns $\lambda_j+1-j$ with $j>0$. 
\end{itemize}
Denote by $\mc{F}_A^{(c)}$ the $\Z$-module freely generated by all Maya diagrams of charge $c$ and by $A(a,b)\in\End\mc{F}_A^{(c)}$ the operator whose matrix elements $\bra{\lambda}A(a,b)\ket{\mu}$ are the weighted sums over all allowed single row configurations subject to the above boundary conditions, called the {\em six-vertex transfer matrix}. Consider the following commuting diagram of $\Z$-module isomorphisms,
\begin{equation}\label{BFcdA}
\begin{tikzcd}[sep=large]
\mc{R}_A \arrow[d,"\op{ch}_A'",swap] \arrow[dr,"\op{ch}_A"]&\\
\mc{F}_A^{(c)}\arrow[r,"\sigma_A",swap] & \Lambda
\end{tikzcd}\;,
\end{equation}
where $\op{ch}_A$ is the characteristic map discussed earlier, the isomorphism $\op{ch}'_A:\mc{R}_A\to\mc{F}_A^{(c)}$ is given by the bijection $X_\lambda\mapsto\ket{\lambda}$ and $\sigma_A$ is the `boson-fermion correspondence' which maps a Maya diagram $\ket{\lambda}$ to a Schur function $s_\lambda$. Since the characteristic map $\op{ch}_A$ is an isometry it is natural to push the inner product from $\mc{R}_A$ forward to $\mc{F}_A^{(c)}$ such that all maps become isometries. We have the following result:
\begin{proposition}\label{prop:chprime}
    The maps $\op{ch}'_A$ and $\sigma_A$ are $\h_A$-module isomorphisms. More precisely, we have that
    \begin{equation}
        \op{ch}'_A\circ H(a)E(b)=A(a,b)\circ\op{ch}'_A
        \qquad\text{and}\qquad
        \sigma_A\circ A(a,b)=\prod_{i>0}\frac{1+b\, x_i}{1-a\, x_i}\,\circ\sigma_A\;.
    \end{equation}
    The analogous identities hold for the adjoint operators $A^\perp,E^\perp,H^\perp$, since the maps are isometries. Setting either $b=0$ or $a=0$ in \eqref{RQ} we specialise to two different five-vertex models that describe the current operators $H(a)$ and $E(b)$, respectively, and, thus, give representations of $\h_A$. 
\end{proposition}
What is not obvious from the last proposition is whether the adjoint operators also allow for a `local' description in terms of a statistical mechanics model. We will show that this is indeed the case: exchanging black and white go-stones in a Maya diagram while also reversing its parity, one obtains the vertex configurations
\begin{equation} \label{RQperp}
    \underset{1}{\emptyvertex}\qquad
    \underset{b_i}{\fullvertex}\qquad
    \underset{1}{\vertical}\qquad\underset{a_i}{\horizontal}\qquad
    \underset{1}{\turnUp}\qquad\underset{a_i+b_i}{\turnDown}\;.
\end{equation}
We then consider lattice configurations with the same boundary conditions as previously for given $\lambda,\mu\in\sP$ and $n\ge 1$ and define the corresponding transfer matrix $A^\perp$ and partition function analogously; further details will be explained in the text.
\begin{corollary}
    The operators $\V(z)=A(z,0)\circ A^\perp(0,-z^{-1})$ and $\V^\perp(z)=A(0,-z)\circ A^{\perp}(z^{-1},0)$ give a representation of the Bernstein vertex operators for Schur functions in $\End\mc{F}_A^{(c)}$ over $\Z$. That is, we have the formal power series identity 
    \begin{equation}\label{VOA}
    \V(z)\V^\perp(w)+\frac{z}{w}\;\V^\perp(w)\V(z)=\sum_{n\in\Z}\frac{z^n}{w^n}\;.
    \end{equation}
\end{corollary}
The relations \eqref{VOA} are the same relations as the ones for the bosonic vertex operators defined in $\End\Lambda$; compare with e.g. \cite[I.5 Ex.29]{Macdonald:symmetric}.

As another direct consequence of Proposition \ref{prop:chprime} we have the following result for the so-called partition function of the six-vertex model, the weighted sum over all allowed lattice configuration with $n$ rows:
\begin{corollary}
    For given $\lambda,\mu\in\sP$ and $n\ge 1$ we have that
    \begin{equation}
        Z_{\lambda/\mu}(a_1,\ldots,a_n|b_1,\ldots,b_n)=\langle s_\lambda,E(b_1)H(a_1)\cdots E(b_n)H(a_n)s_\mu\rangle=
        s_{\lambda/\mu}(a|b)
    \end{equation}
    where the bilinear form on the right is the Hall inner product in $\Lambda$ and 
    \begin{equation}\label{susySchur}
    s_{\lambda/\mu}(a|b)=\det(h_{\lambda_i-\mu_j-i+j}(a|b)),\qquad
    \prod_{i=1}^n\frac{1+z b_i}{1-za_i}=\sum_{n\ge0}z^nh_n(a|b)\;.
    \end{equation}
\end{corollary}
The symmetric function \eqref{susySchur} is the so-called {\em supersymmetric} skew Schur polynomial; see e.g. %
    \cite[6th variation]{macdonald:theme:variation} and references therein
    \footnote{An alternative reference for supersymmetric skew Schur polynomials is \cite[I.3,Ex.23 and I.5,Ex.23]{Macdonald:symmetric} and the notation in {\em loc. cit.} is related to ours via $s_{\lambda/\mu}(a|b)= s_{\lambda/\mu}(b/-a)=\sum_{\nu}s_{\lambda/\nu}(a)s_{\nu'/\mu'}(b)$.}.
    
While for the finite lattice (with domain wall boundary conditions) the relation between vertex lattice models and (skew) Schur polynomials is a known (combinatorial) result (see e.g. \cite{zinnjustin2009sixvertex,ZinnJustin2009,brubaker2011schur,Korff-vicious-osculating,naprienko2024free} as well as references therein) we give here an in-depth (algebraic) discussion for the infinite lattice limit providing rigorous arguments as to how to define the transfer matrices of the lattice models on the fermionic Fock space and relate them to the half-vertex operators $H(z)$ and $H^\perp(z)$ in \eqref{H&Hperp} using a new integral version of the boson-fermion correspondence; compare with the discussions in \cite{korff21,Hardt}.


Another consequence of Proposition \ref{prop:chprime} is that we can endow $\mc{F}_A^{(c)}$ with a product structure such that the map $\op{ch}'_A:\mc{R}_A\to\mc{F}_A^{(c)}$ becomes a ring isomorphism. Consider the following power series expansion of the six-vertex transfer matrix,
\begin{equation}\label{A2hooks}
    A(a,b)=1+(a+b)\sum_{r,s\ge0}a^rb^sA_{(r,s)},\qquad A_{(r,s)}\in\End\mc{F}_A^{(c)},
\end{equation}
where it follows from Proposition \ref{prop:chprime} that the operator coefficients $A_{(r,s)}$ generate a commutative subalgebra in $\End\mc{F}_A^{(c)}$. We use the latter to directly define a ring structure on each $\mc{F}_A^{(c)}$.

Given a partition $\lambda\in\sP$ we express it in Frobenius notation $\lambda=(\alpha|\beta)$, where $\alpha=(\alpha_1,\ldots,\alpha_\ell)$ and $\beta=(\beta_1,\ldots,\beta_\ell)$ are the arm and leg lengths in the Young diagram of $\lambda$.

\begin{theorem}\label{thm:Aringiso}
    Define a product $*:\mc{F}_A^{(c)}\times\mc{F}_A^{(c)}\to\mc{F}_A^{(c)}$ via
    \begin{equation}
        \ket{\lambda}*\ket{\mu}:=\det(A_{(\alpha_i,\beta_j)})_{1\le i,j\le \ell}\ket{\mu},\qquad\forall\lambda=(\alpha|\beta),\mu\in\sP\;.
    \end{equation}
    Then $(\mc{F}_A^{(c)},*)$ is a well-defined unital associative and commutative ring and the map $\op{ch}'_A$ is a ring isomorphism, i.e. $(\mc{R}_A,\boxtimes)\simeq(\mc{F}_A^{(c)},*)$. In particular, the matrix elements $c^\nu_{\lambda\mu}=\bra{\nu}\det(A_{(\alpha_i,\beta_j)})\ket{\mu}\in\Z_{\ge 0}$ are the celebrated Littlewood-Richardson coefficients.
\end{theorem}
This last result directly ties the six-vertex model to the outer tensor product in $\mc{R}_A$ and provides a purely combinatorial description of it. 

In this context we note the earlier work \cite{ZinnJustin2009} on Littlewood-Richardson coefficients and tiling models; the latter discusses tiling models equivalent to the five-vertex models considered here and also supersymmetric Schur functions albeit using a tiling model with a considerably larger $R$-matrix \cite[Eq. (4.1)]{ZinnJustin2009} defined in $\End\C^3\otimes\C^3$.

\subsection{The boson-fermion correspondence for type B}
We extend the results for type A to type B in this article; see Theorem \ref{thm:BFQint} and Corollary \ref{cor:ringB}. Up to certain technicalities, the main difference is that for the boson-fermion correspondence of type B the asymmetric six-vertex model is considered on the semi-infinite lattice with open boundary condition on the left and that semi-infinite Maya diagrams are identified with strict partitions. 

More precisely, we now consider the lattice $[1,n]\times\Z_{>0}$ and label our lattice columns by positive integers only. At the same time we modify our boundary conditions as follows: let $\lambda,\mu\in\SP$ be two strict partitions (i.e. all parts are distinct) and fix $n\ge 1$, then
\begin{itemize}
\item in columns with $j\gg 1$ only vertices of the type $\emptyvertex$ are allowed to occur;
\item in row 1 those vertices which have a black go-stone on the top vertical edge must occur in the columns labelled by the parts $\mu_i$ of $\mu$;
\item in row $n$ those vertices which have a black go-stone on the bottom vertical edge must occur in the columns labelled by the parts $\lambda_i$ of $\lambda$.
\end{itemize}
Note that we have imposed no boundary conditions on horizontal edges located on the left boundary, in each row we might either have a black or white go-stone on these edges. 

Due to the inner product \eqref{typeBbracket} it will be necessary to work for type B over the ring of integers localised at 2, which we denote by $\Z\left[\frac{1}{2}\right]$. Thus, we will need to consider the extensions $\cR_B\otimes_\Z\Z\left[\frac{1}{2}\right]$ and $\Gamma_{\Z\left[\frac{1}{2}\right]}=\Gamma\otimes_\Z\Z\left[\frac{1}{2}\right]$. Along similar lines as before we define $\mc{F}^{(0)}_B$ to be the $\Z\left[\frac{1}{2}\right]$-module freely generated by all `half-Maya diagrams' $\ket{\lambda}$, (semi-infinite) sequences of black and white go-stones which stabilise at $+\infty$, and which we identify with strict partitions $\lambda\in\SP$ by agreeing that the non-zero parts of $\lambda$ give the positions of the black go-stones. Denote by
\begin{equation}
\bQ(z)=\sum_{n\ge 0}z^n{\bf q}_n\in\End\mc{F}^{(0)}_B[[z]]\qquad\text{and}\qquad
\bQ^\Perp(z)=\sum_{n\ge 0}z^n{\bf q}^\Perp_n\in\End\mc{F}^{(0)}_B[[z]]
\end{equation}
the current operators whose respective matrix elements $\langle\lambda|\bQ(z)|\mu\rangle$ and $\langle\lambda|\bQ^\Perp(z)|\mu\rangle$ are the single row configurations of the vertex models \eqref{RQ} and \eqref{RQperp} with $a_1=b_1=z$ subject to the boundary conditions for the semi-infinite lattice as prescribed above.
\begin{proposition}
Let $\sigma_B:\mc{F}^{(0)}_B\to\Gamma_{\Z\left[\frac{1}{2}\right]}$ be the isomorphism of $\Z\left[\frac{1}{2}\right]$-modules defined by mapping $\sigma_B:\ket{\lambda}\mapsto P_\lambda=2^{-\ell(\lambda)}Q_\lambda$ with $\ell(\lambda)$ being the number of nonzero parts of $\lambda$. Then
    \begin{equation}
        \sigma_B\circ\bQ(z)=Q(z)\circ\sigma_B\qquad\text{and}\qquad\sigma_B\circ\bQ^\Perp(z)=Q^\Perp(z)\circ\sigma_B\;,
    \end{equation}
    where $Q^\Perp$ denotes the adjoint with respect to \eqref{typeBbracket}.  In particular, the single row transfer matrices $\bQ(z),\bQ^\Perp(z)$ satisfy the relations from Lemma \eqref{lem:heisB} and the diagram of (isometric) $\Z\left[\frac{1}{2}\right]$-module isomorphisms
    \begin{equation}
\begin{tikzcd}
\cR_B\otimes_\Z\Z\left[\frac{1}{2}\right] \arrow[d,"\op{ch}'_B",swap] \arrow[dr,"\op{ch}_B"]&\\
\mc{F}^{(0)}_B\arrow[r,"\sigma_B",swap] & \Gamma_{\Z\left[\frac{1}{2}\right]}
\end{tikzcd}\;,
\end{equation}
where $\op{ch}'_B:\cR_B\otimes_\Z\Z\left[\frac{1}{2}\right]\to\mc{F}^{(0)}_B$ maps the module $M^\mu$ from \eqref{qmodule} to ${\bf q}_\mu\ket{0}$, commutes.
\end{proposition}
Note that this result implies that the operator product $\bQ(z)\bQ^\Perp(-z^{-1})$ gives a new presentation of Jing's vertex operators \cite{jing1991vertex} for Schur's $Q$-functions on the type B Fock space over $\Z\left[\frac{1}{2}\right]$; see Corollary \ref{cor:vertexQ}. 

We note that Jing's construction is over the rational numbers instead and uses a different combinatorics of neutral fermions. Extending our result over the rational numbers $\Q$, this implies that the transfer matrices of the asymmetric six-vertex model on the semi-infinite lattice can be written in exponential form using the twisted Heisenberg algebra; see Corollary \ref{cor:Q2H} and Equation \eqref{Q2H}. This is a new result.

Similar to type A we can introduce a product structure directly on the fermionic Fock space $\mc{F}^{(0)}_B$ of type B, but it will now be given in terms of a Pfaffian (the square root of a determinant) of the row-to-row transfer matrices of the six-vertex model on the semi-infinite lattice; see EQ. \eqref{Bstar} and Corollary \ref{cor:ringB}. %
In summary, we end up with the following:
\begin{theorem}
    There exists a commuting diagram of ring homomorphisms over $\Z\left[\frac{1}{2}\right]$,
    \begin{equation}\label{BFcd}
\begin{tikzcd}[sep=huge]
&\mc{R}_A \arrow[dl,"\op{ch}'_A",swap] \arrow[d,"\op{ch}_A"]\arrow[r,"\Pi",two heads]&
\mc{R}_B\arrow[d,"\op{ch}_B"]\arrow[dr,"\op{ch}'_B"]\\
\mc{F}_A^{(0)}\arrow[r,"\sigma_A",swap] & \Lambda\arrow[r,"\pi",two heads] &
\Gamma &\arrow[l,"\sigma_B"]\mc{F}_B^{(0)}
\end{tikzcd}\;,
\end{equation}
where $\pi:h_n\mapsto q_n$ and the product structure on $\mc{F}_A^{(0)}$ and $\mc{F}_B^{(0)}$ is described by the action of the row-to-row transfer matrix of the asymmetric six-vertex model \eqref{RQ} on the double and semi-infinite lattice, respectively.
\end{theorem}

From the perspective of solvable lattice models our results provide a rigorous discussion of the (semi-)infinite lattice limit for the asymmetric six-vertex model at the so-called free fermion point. Recent years have seen a surge in works focusing on combinatorial applications of vertex models to the theory of special functions, pre-dominantly symmetric functions. Many of these have focused on the free fermion point and finite lattices; see e.g. \cite{zinnjustin2009sixvertex,ZinnJustin2009,brubaker2011schur,bump:mcnamara:nakasuji,Korff-vicious-osculating,korff21,aggarwal2023free,Hardt,naprienko2024free} for a small sample of works. There are two main new aspects of our work we wish to highlight:
\begin{itemize}
    \item[(1)] The representation theoretic origin of the rings $\cR_A$ and $\cR_B$ makes it natural to work over the integers and it is only because of the combinatorial nature of the lattice models we employ that we can state an integral version of the boson-fermion correspondence $\sigma_A$ for type A and over $\Z\left[\frac{1}{2}\right]$ for the correspondence $\sigma_B$ in type B.
    \item[(2)] We use these integral combinatorics to derive novel constructions of the vertex operators for Schur functions over $\Z$ and for Schur's $Q$ functions over $\Z\left[\frac{1}{2}\right]$; the previously known constructions \cite{jimbo1983solitons,jing1991vertex} require one to work over the rational or complex numbers instead. 
\end{itemize} 

Besides the representation theoretic interpretation of the rings $\cR_A$ and $\cR_B$, additional motivation to work over the integers comes from  the categorification of the Heisenberg algebra; see e.g. \cite{khovanov2014heisenberg,cautis2015categorical,hill2016categorification,frenkel2016categorification,jing2016vertex,tian2020towards}. The vertex operators we construct play an important role in the representation theory of infinite-dimensional Lie algebras \cite{kac1990infinite} and their associated Lie groups. They are also essential in the algebraic description of solutions of certain integrable hierarchies of nonlinear partial differential equations introduced by Sato  \cite{sato1981soliton}, called the Kadomtsev-Petiashvili (KP) hierarchy, which is related to the Lie algebra of type $A_\infty$, and the so-called BKP-hierarchy introduced by Date, Jimbo, Kashiwara and Miwa \cite{DJKM82}, which is related to the Lie algebra of type $B_\infty$; for a review see e.g. \cite{jimbo1983solitons,miwa2000solitons} and \cite{kac1990infinite} as well as references therein.

Therefore, our results also provide a new link between quite different classes of integrable systems, exactly solvable lattice models arising from solutions of the quantum Yang-Baxter equation \cite{Baxter:book} and hierarchies of nonlinear PDEs, the KP and BKP-hierarchies; see e.g. \cite{jimbo1983solitons,kac1990infinite,kac2013bombay} and references therein.

\bigskip
\noindent{\bf Acknowledgments.} It is a pleasure to thank Valentin Buciumas and Simone Castellan for discussions. B.B. was partially supported by NSF grant DMS-2401470. A.H. was partially supported by NSF RTG grant DMS-1937241. C.K. and S.W. acknowledge the financial support of EPSRC (grants EP/V053728/1 and EP/V053787/1).

\medskip
\noindent{\bf Tool and computational resource disclosure.} The authors used an institutional Microsoft copilot licence to audit the paper with ChatGPT 5.6, checking for typos and potential mistakes. The content was not used to train any AI models. Some examples were produced and checked with Wolfram Mathematica.

\section{Preliminaries}
We start by collecting some known combinatorial definitions needed for the description of supersymmetric Schur functions and Schur's $Q$-functions; see e.g. \cite{Macdonald:symmetric}.

\subsection{Marked shifted tableaux}
Denote by $\SP$ the set of all strict partitions, by $\SP(n)$ the subset of strict partitions of $n$ and by $\SP_k$ the subset of strict partitions with $k$ non-zero parts. Let $\rho_k\in\SP_k$ denote the staircase partition $\rho_k=(k,k-1,\ldots,2,1)$. If the integer $k$ is clear from the context and no confusion can arise, we might omit the index.

A {\em shifted Young diagram} $S(\lambda)$ of a strict partition $\lambda\in\SP$ is obtained by shifting the $i$th row in the usual Young diagram $Y(\lambda)$ by $(i-1)$ squares to the right for each $i>1$. This notion extends to skew diagrams by setting $S(\lambda/\mu)$ to be the complement of $S(\mu)$ in $S(\lambda)$ if $\mu\subset\lambda$. Recall that a horizontal strip $\lambda/\mu$ under this shift is transformed into a {\em broken rim hook}, a possibly disjoint union of border strips not containing any $2\times2$ square. We denote by $\#(\lambda/\mu)$ the number of connected rim hooks in $S(\lambda/\mu)$. 

A {\em shifted tableau} of shape $\lambda/\mu$ is a map $\sT:S(\lambda/\mu)\to\N$ such that the entries in each row (left to right) and each column (top to bottom) are weakly increasing. Alternatively, we can view $\sT$ as a sequence $(\lambda^{(0)},\ldots,\lambda^{(\ell)})$ of strict partitions, where each $S(\lambda^{(i)}/\lambda^{(i-1)})$ is a broken rim hook. 

It will also be useful to consider {\em marked shifted tableaux}.  Consider the ordered alphabet $\N'\cup\N=\{1'<1<2'<2<\ldots\}$ then a {\em marked shifted tableau} is a map $\sT:S(\lambda/\mu)\to\N'\cup\N$ such that the entries in rows and columns are weakly increasing (left to right and top to bottom) and, in addition, each row contains at most one marked letter $i'$ and each column at most one unmarked letter $i$. 

\subsection{Power sums and the Heisenberg Lie algebra}
\label{sub:symmetric}
In this section we summarise the precise relationship between the Heisenberg actions on $\cR_A$ and $\cR_B$, discussed in the introduction, and the more familiar action of the Heisenberg Lie algebra on $\Lambda_\Q=\Lambda\otimes_\Z\Q$ and $\Gamma_\Q=\Gamma\otimes_\Z\Q$ using power sums.

Historically, the Frobenius characteristic map $\op{ch}_A$ was used for finding the irreducible characters of $S_n$ by expanding Schur polynomials into power sums $p_n=\sum_{i>0}x_i^n$, and vice versa, when working over the rationals. Specifically, consider $\Lambda_\Q$, then one has in the projective limit the so-called Frobenius formula and its inverse,
    \begin{equation}\label{Frobenius}
    p_\mu=\sum_{\lambda\vdash n}\chi^{\lambda}(\mu)s_\lambda
    \qquad\text{and}\qquad s_\lambda=\sum_{\mu\vdash n}z^{-1}_\mu\chi^\lambda(\mu)p_\mu\;,
    \end{equation}
where $p_\lambda=p_{\lambda_1}p_{\lambda_2}\cdots$, $z_\mu$ is the size of the centraliser of a permutation of cycle type $\mu$ in $S_{|\lambda|}$ and  $\chi^\lambda(\mu)$ denotes the value of the irreducible character of the symmetric group $S_{|\lambda|}$ when evaluated on a permutation of cycle type $\mu$. We recall that the power sums $\{p_\lambda=p_{\lambda_1}p_{\lambda_2}\ldots\}_{\lambda\in\sP}$ form a basis of $\Lambda_\Q$ but not of $\Lambda$. 

The associative Heisenberg algebra $\mf{H}_A$ is defined to be the subalgebra of $\End_\Q \Lambda_\Q$ generated by the following operators: each power sum $p_n$ acts by multiplication on $\Lambda_\Q$ and, thus, naturally embeds into $\End_\Q\Lambda_\Q$. We shall not distinguish in our notation between the function and the operator. Denote by $p_n^\perp$ the adjoint operator with respect to the inner product \eqref{typeAbracket} when pushed forward to $\Lambda_\Q$ under the Frobenius characteristic map. The latter reads explicitly,
\begin{equation}\label{Hall2p}
\langle p_\lambda,p_\mu\rangle_A=\delta_{\lambda\mu}\,z_\lambda,\qquad z_\lambda=\prod_{i\ge 1}m_i!\,i^{m_i}\;,
\end{equation}
where $m_i=m_i(\lambda)$ is the multiplicity of the part $i$ in $\lambda$. Define
\begin{equation}\label{heisA2p}
\pi^A_n = \left\{
\begin{array}{ll}
p_{-n},& n<0\\
0,& n=0\\
p_{n}^\perp=n\partial/\partial p_{n}, &n>0
\end{array}
\right.,
\end{equation}
 then the $\pi^A_n$ satisfy the commutation relations of the Heisenberg Lie algebra:
\begin{equation}\label{heisA}
[\pi^A_m,\pi^A_n]=m\delta_{m+n,0}\,\id_{\Lambda_{\Q}},\qquad n,\,m \in \Z.
\end{equation}
 In the literature (when working over $\C$ or $\Q$) it is common to reserve the notation $\mf{H}_A$ for the Heisenberg Lie algebra but to then work with its universal enveloping algebra represented in $\End_\Q\Lambda_\Q$ via the $\pi^A_n$ above. 

 The following proposition provides the relation between the algebra $\h_A\subset\End\Lambda$ defined via the induction and restriction functors in the introduction (using the characteristic map $\op{ch}_A:\mc{R}_A\to\Lambda$) and the rational form $\mf{H}_A\subset\End_\Q\Lambda_\Q$ of the Heisenberg algebra \cite[I.2, Eq. (2.14)]{Macdonald:symmetric}:
\begin{proposition}\label{prop_heis}
    We have $\h_A\otimes_\Z\Q\cong\mf{H}_A$ with the isomorphism given by $h_n\mapsto\sum_{\lambda\vdash n}p_\lambda/z_\lambda$. In particular, we have the following expressions for the current operators defined in the introduction (see \eqref{H&Hperp} and the paragraph after Lemma \ref{lem:heis}),
    \begin{equation}\label{HE2p}
    H(z)=\exp\left(\sum_{b>0}\frac{p_n}{n}\,z^n\right)
    \qquad\text{and}\qquad
    E(z)=\exp\left(-\sum_{b>0}\frac{p_n}{n}\,(-z)^n\right)\;.
    \end{equation}
    Analogous expressions hold for the adjoint operators $H^\perp$ and $E^\perp$ replacing $p_n$ with $p_n^\perp$ everywhere.
\end{proposition}
 We note that while the action of the complete and elementary symmetric functions (over $\Z$) has a direct representation theoretic interpretation in the Grothendieck ring $\cR_A$ via the outer tensor product, this is not true for the action of the power sums.
However, Schur functions can be directly linked to the irreducible characters $\chi^\lambda$ of symmetric groups via the Frobenius formula and power sums: within $\Lambda_\Q$ we have the Frobenius formula and its inverse \cite[Chapter I]{Macdonald:symmetric},
    \begin{equation}\label{Frobenius}
    p_\mu=\sum_{\lambda\vdash n}\chi^{\lambda}(\mu)s_\lambda
    \qquad\text{and}\qquad s_\lambda=\sum_{\mu\vdash n}\chi^\lambda(\mu)\,\frac{p_\mu}{z_\mu}\;.
    \end{equation}
Conventionally, one considers the connection between the Frobenius formula and the character ring of the symmetric group in terms of the following commutative diagram over $\Q$, 
\begin{equation}\label{BFcd}
\begin{tikzcd}
\mc{R}_A \arrow[r,"\sim"] \arrow[d,"\sim"] \arrow[dr,"\op{ch}_A"] & \mc{Z}_A \arrow[d,"F"]\\
\mc{F}^{(c)}_A\arrow[r,"\sigma_A"] & \Lambda_\Q
\end{tikzcd}\;,
\end{equation}
where in the upper triangle of the diagram $\mc{Z}_A=\bigoplus_{n\ge 0}\mc{Z}(\Q S_n)$ and $\mc{Z}(\Q S_n)$ is the centre of the group algebra. 

We recall that there is a natural linear isomorphism $\mc{R}_A\to\mc{Z}_A$ which maps a module to its character, a class function $f:S_n\to\Q$, and then sends the latter to $\sum_{\lambda\vdash n}f(\lambda)c_\lambda$ with $c_\lambda$ being the sum of all permutations of cycle type $\lambda$. In particular, the Frobenius map $F$ sends $c_\lambda$ to $p_\lambda/z_\lambda$. Thus, the upper commutative triangle diagram is only defined over $\Q$. 

In contrast, the lower triangle in \eqref{BFcd} can be restricted to  $\Z$ using an integral version of the boson-fermion correspondence (of type A) $\sigma_A:\mc{F}_A^{(c)}\to\Lambda$ with $\mc{F}^{(c)}_A$ which we are putting forward in this paper. Here the fermionic Fock space of charge $c\in\Z$ is an integral restriction of the one defined over $\Q$ or $\C$; see e.g. \cite{kac2013bombay}. 

Among other applications, the correspondence is commonly used to describe solutions of the Kadomtsev-Petiashvili (KP) hierarchy combinatorially which correspond to points on the Sato Grassmannian. We will review the lower triangle in more detail later in the article. This concludes our brief review of the type A structures and we now turn to their counterparts for type B.

\subsection{The twisted Heisenberg Lie algebra and spin characters}\label{sub:spin}

As mentioned in the introduction, the study of projective representations of the symmetric groups goes back to Schur \cite{Schur} who introduced a class of symmetric functions, which are now called Schur's Q-functions $Q_\lambda$, to study their projective or {\em spin characters}, which we denote by $\varphi^\lambda$. The connection between spin characters of $S_n$ and $Q_\lambda$ was clarified by Stembridge in \cite{Stembridge89}, who defined an analogue of the characteristic map for spin representations of $S_n$, which he called the spin characteristic, and is an alternative approach to that outlined in the introduction based on the Clifford-Hecke algebra. We briefly recall the necessary definitions. 

Schur introduced the {\em spin symmetric group} $\tilde S_n$, a double cover of the symmetric group, generated by $\tau_1,\ldots,\tau_{n-1},z$ and subject to the relations 
\[
\tau_i^2=(\tau_{i}\tau_{i+1})^3=z,\qquad\tau_i\tau_j=z\tau_j\tau_i\quad\text{ for }\quad |i-j|>1
\]
and $z$ is central with $z^2=1$. Irreducible representations of $\tilde S_n$ where $z=-1$ are called {\em spin representations} and Schur showed that these are labelled by strict partitions $\lambda\in\SP$ with $\lambda\vdash n$ although this map is not injective: if $n-\ell(\lambda)$ is odd then there are two irreducible spin characters otherwise there is only one. Accordingly, one calls a strict partition {\em odd} in the former and {\em even} in the latter case. Denote by $\Q(\sqrt{2})$ the simple field extension of the rationals by $\sqrt{2}$ and introduce $\varepsilon:\SP\to\{1,\sqrt{2}\}$ by setting $\varepsilon_\lambda=1$ if $\lambda$ is even and $\varepsilon_\lambda=\sqrt{2}$ if $\lambda$ is odd. In order to connect our discussion of Schur's Q-functions with the spin characters we will use the following known expansions over $\Q(\sqrt{2})$ (see e.g. \cite[Section 7]{Stembridge89}), 
\begin{equation}\label{p2Q}
p_\mu=\sum_{\lambda\in\SP(n)}2^{-\frac{\ell(\lambda)+\ell(\mu)}{2}}\varepsilon_\lambda\;\varphi^\lambda(\mu)\;Q_\lambda
\quad\text{and}\quad
Q_\lambda=\sum_{\mu\in\OP}2^{\frac{|\lambda|+|\mu|}{2}}\varepsilon_\lambda\varphi^\lambda(\mu)\frac{p_\mu}{z_\mu}\;,
\end{equation}
where $\mu\in\OP(n)$ is an odd partition and $\lambda\in \SP(n)$ a strict partition of $n$. Similar to the case of the Frobenius formula from type A, these two identities connect the computation of spin characters to a presentation of a Heisenberg algebra $\mf{H}_B$ in terms of power sums. Namely, we now define in type B for every odd integer
\begin{equation}\label{heisB2p}
\pi^B_n = \left\{
\begin{array}{ll}
p_{-n},& n<0\\
0,& n=0\\
\frac{1}{2}p_{n}^\perp=\frac{n}{2}\;\frac{\partial}{\partial p_{n}}
, &n>0
\end{array}
\right.,\qquad n\in 2\Z+1
\end{equation}
where $p^\Perp_n=p^\perp_n/2$ for $n\in 2\Z_{>0}-1$ is the adjoint operator with respect to the inner product \eqref{typeBbracket} which when pushed forward to $\Gamma_\Q=\Gamma\otimes_\Z\Q$ via $\op{ch}_B:\cR_B\to\Gamma$ reads,
\begin{equation}\label{Bform2p}
\langle p_\lambda,p_\mu\rangle_B=\frac{z_\lambda}{2^{\ell(\lambda)}}\,\delta_{\lambda\mu},\qquad
\forall\lambda,\mu\in\OP\;.
\end{equation}
The operators $\pi^B_n\in\End_\Q\Gamma_\Q$ generate a representation of the (universal enveloping algebra) of the {\em twisted} Heisenberg Lie algebra $\mf{H}_B$, i.e. they are subject to the relations
\begin{equation}\label{heisB}
[\pi^B_m,\pi^B_n]=\frac{|m|}{2}\delta_{m+n,0},\qquad \forall m,n\in 2\Z+1\;.
\end{equation}
Analogous to type A we can now state the precise relationship between the twisted Heisenberg algebra $\mf{H}_B$ and the integral Heisenberg algebra $\h_B$ from the introduction (c.f. \cite[III.8.Ex.6]{Macdonald:symmetric}) and also recall the known construction of the vertex operators for Schur's $Q$-functions from \cite{jing1991vertex}.
\begin{proposition}
    The map $q_n\mapsto \sum_{\mu\in\OP(n)}2^{\ell(\mu)}p_\mu/z_\mu$ defines an isomorphism of algebras in $\End_\Q\Gamma_\Q$, namely $\h_B\otimes_\Z\Q\cong\mf{H}_B$. Moreover, we have the following identities for the half-vertex operators from \eqref{twheis_rel} over the rational numbers $\Q$,
    \begin{equation}\label{Q&Qperp2p}
        Q(z)=\exp\left(2\sum_{n\in2\Z_{\ge0}+1}\frac{p_n}{n}z^n\right)\quad\text{and}\quad
        Q^\Perp(z)=\exp\left(\sum_{n\in2\Z_{\ge0}+1}\frac{\partial}{\partial p_n}z^n\right)\;.
    \end{equation}
\end{proposition}
In this article we will provide a new combinatorial construction of these vertex operators over the integers $\Z$ using the asymmetric six-vertex model.

\section{The six-vertex model and marked shifted tableaux}
In this section we explain our approach to the combinatorics of marked shifted tableaux and Schur's Q-functions via exactly solvable lattice models in the sense of Baxter \cite{Baxter:book}.

\subsection{Definition of the six-vertex model}
Consider a rectangular lattice $\Gamma = [1,n]\times [1,m]\subset\Z\times\Z$ with $n$ rows and $m$ columns. We call each point $\mathrm{v}=(i,j)\in\Gamma$ a {\em vertex} and two neighbouring vertices $\mathrm{v}=(i,j)$, $\mathrm{v'}=(i',j')$ an edge if either $i'=i$ and $j'=j\pm1$ or $i'=i\pm 1$ and $j'=j$. Denote by $\mathbb{E}$ the set of lattice edges.

A {\em lattice configuration} $\mathcal{C}$ is a map $\mathbb{E}\rightarrow \{0,1\}$. Graphically, we shall depict the value 1 on an edge by attaching a black dot or `go-stone' to it and the value 0 by attaching a white go-stone. For example, for a fixed lattice configuration the following six vertex configurations might occur,
\[
\vertex{0}{0}{0}{0}=\emptyvertex,\;
\vertex{1}{1}{1}{1}=\fullvertex,\;
\vertex{0}{1}{0}{1}=\vertical,\;
\vertex{1}{0}{1}{0}=\horizontal,\;
\vertex{1}{0}{0}{1}=\turndown,\;
\vertex{0}{1}{1}{0}=\turnup
\]
et cetera. We now declare that except for these six vertex configurations all other ones are `forbidden' in our lattice model, that is we restrict to a subset of lattice configurations in which each vertex configuration is one of the depicted six types. Let $\Bbbk$ be a commutative unital and associative ring  and introduce a set of `Boltzmann weights'\footnote{For a proper probability the values must lie in the interval $[0,1]\subset\R$, but here we loosely borrow the term from statistical mechanics.} $\omega_1,\omega_2,\ldots,\omega_6\in\Bbbk^\times$ which we assign to these six vertex configurations (from left to right) and which we assume to be units in our base ring $\Bbbk$ so that we can divide by them in formulae. The precise choice of the weights will depend on the combinatorial application of the model and is part of the definition of the vertex model,
 \begin{equation}\label{6vconfig}
    \underset{\;\;\omega_1}{\emptyvertex}\qquad\underset{\;\;\omega_2}{\fullvertex}\qquad
    \underset{\;\;\omega_3}{\vertical}\qquad\underset{\;\;\omega_4}{\horizontal}\qquad
    \underset{\;\;\omega_5}{\turndown}\qquad\underset{\;\;\omega_6}{\turnup}\;.
    \end{equation}
If $\omega_1=\omega_2$, $\omega_3=\omega_4$ and $\omega_5=\omega_6$ then the model is called {\em symmetric}, otherwise {\em asymmetric}. While the set of allowed vertex configurations will remain the same across the square lattice, we will allow for the weights $\omega_1,\ldots,\omega_6$ to depend on the lattice row and column.

The next step in the setup of the model is to consider weighted sums over lattice configurations $\mc{C}$ by setting the weight or probability of $\mc{C}$ to be the product%
\begin{equation}\label{probC}
\prob(\mathcal{C})=\prod_{\mathrm{v}\in \Gamma}\omega(\mathrm{v}),
\end{equation}%
where $\omega(\mathrm{v})=\omega_{i}$ with $i=1,\ldots,6$ if $\mathrm{v}$ is one of the six vertex configurations detailed above or zero otherwise. Note that in order to compute the actual probability $\op{Prob}(\mc{C})$ for a certain lattice configuration $\mc{C}$ to occur, one must divide by the {\it partition function} $Z\in\Bbbk$ of the model -- the weighted sum over all lattice configurations given  by%
\begin{equation}\label{Z}
Z(\omega _{1},\ldots ,\omega _{6})=\sum_{\mathcal{C}}\prob(\mathcal{C}%
)=\sum_{\mathcal{C}}\prod_{\mathrm{v}\in \Gamma}\omega(\mathrm{v}%
)\;.
\end{equation}%
It is the computation of the latter which is the main challenge when the lattice becomes large and we describe how this can be done using linear algebra next. Note that here we have tacitly assumed that all of the above expressions are finite. For the infinite lattice we will ensure this by imposing suitable boundary conditions at infinity.


\subsection{Boltzmann weights and Yang-Baxter algebras}\label{sub:BwandYBE}
Rather than computing the partition function \eqref{Z} by brute force, one rewrites $Z$ in terms of matrix elements of operators acting on a tensor product of modules. Consider the free $\Bbbk$-module $V=\Bbbk v_0\oplus\Bbbk v_1$. We then interpret the weights $\omega_i\in\Bbbk$ as matrix elements of the so-called $R$-matrix $\in\End(V\otimes_\Bbbk V)$ with respect to the basis $\{v_0,v_1\}$ according to the following convention
\begin{equation}\label{Rmatrix}
R(\omega)v_{\alpha}\otimes v_\beta=
\sum_{\gamma,\delta=0,1}R(\omega)^{\gamma\delta}_{\alpha\beta}\;v_{\gamma}\otimes v_\delta=
\sum_{\gamma,\delta=0,1}\omega\left(
\vertex{\alpha}{\beta}{\gamma}{\delta}
\right)
v_{\gamma}\otimes v_\delta,
\end{equation}
where $\alpha,\beta\in\{0,1\}$ and the nonzero matrix elements $R(\omega,\omega')^{\gamma\delta}_{\alpha\beta}$ are fixed by the parameters $\omega_i$ of the model. Consider now the tensor product $W=V^{\otimes n}$ (here and henceforth all tensor products are taken over $\Bbbk$ unless stated otherwise) with $n\ge 2$ and define the so-called {\em monodromy matrix} via
\begin{equation}\label{T2R}
T(\omega)=R_{0n}(\omega)\cdots R_{02}(\omega)R_{01}(\omega)\in\End (V\otimes W)    
\end{equation}
where the label $0$ refers to the first factor in the tensor product $V\otimes W$ and the labels $1,2,\ldots,n$ to the factors in $W=V^{\otimes n}$. They indicate on which of the factors the respective $R$-matrices act non-trivially. It will often be convenient to make the decomposition
\begin{equation}\label{ABCD}
    T(\omega)=\left(\begin{smallmatrix}
    1&0\\0&0
    \end{smallmatrix}\right)\otimes A(\omega)+
    \left(\begin{smallmatrix}
    0&1\\0&0
    \end{smallmatrix}\right)\otimes B(\omega)+
    \left(\begin{smallmatrix}
    0&0\\1&0
    \end{smallmatrix}\right)\otimes C(\omega)+
    \left(\begin{smallmatrix}
    0&0\\0&1
    \end{smallmatrix}\right)\otimes D(\omega)=
    \begin{pmatrix}
    A(\omega) & B(\omega) \\
    C(\omega) & D(\omega)
    \end{pmatrix},
\end{equation}
where $A(\omega),B(\omega),C(\omega),D(\omega)\in\End W$. These matrix elements are called {\em row-to-row transfer matrices}, as they describe the partition function of a single lattice row (for various boundary conditions on the outer horizontal edges) in the setting of statistical lattice models; see e.g., \cite{Baxter:book}. The partition function \eqref{Z} of a finite lattice (with fixed boundary conditions on the outer edges) is always a matrix product of the $A$, $B$, $C$, and $D$-operators defined in \eqref{ABCD} and it is the subalgebra they generate in $\End W$, which is of interest for our discussion.
\begin{definition}
Let $n\ge 2$ be arbitrary but fixed and set $W=V^{\otimes n}$ as before. The subalgebra $\op{YB}_n\subset\End W$  generated by the entries  $A$, $B$, $C$ and $D$ of the monodromy matrix \eqref{ABCD} is called the {\em Yang-Baxter algebra} of the six-vertex model.
\end{definition} 

Suppose we are given another set of weights $\omega'_1,\ldots,\omega'_6\in\Bbbk^\times$ for the same six vertices \eqref{6vconfig} as before. We call the original model {\em exactly solvable} if there exist solutions of the following operator equation in $\End(V\otimes V\otimes W)$
\begin{equation}\label{RTT}
R_{12}(\omega,\omega')T_{13}(\omega)T_{23}(\omega')=T_{23}(\omega')T_{13}(\omega)R_{12}(\omega,\omega'),
\end{equation}
where the matrix $R(\omega,\omega')\in\End V\otimes V$ is itself a solution of the {\em quantum Yang-Baxter equation},
\begin{equation}\label{QYBE}
R_{12}(\omega,\omega')R_{13}(\omega)R_{23}(\omega')=R_{23}(\omega')R_{13}(\omega)R_{12}(\omega,\omega')\;.
\end{equation}
In addition, we require that for `generic' parameters $\omega,\omega'$ the matrix $R(\omega,\omega')$ is non-singular. The latter constraint ensures that one can apply Baxter's railroad or train track argument to obtain commuting transfer matrices; see \cite{Baxter:book}.

\begin{lemma}
(i) Let $a,b,c,d\in\Bbbk$ and in \eqref{6vconfig} set
\begin{gather}
\omega_1=\omega_3=\omega_6=1,\qquad \omega_2=b,\;\omega_4=a,\;\omega_5=a+b, \label{omegaweights} \\
\omega'_1=\omega'_3=\omega'_6=1,\qquad \omega'_2=d,\;\omega'_4=c,\;\omega'_5=c+d \label{omegaprimeweights}
\end{gather}
Then the resulting $R$-matrices as defined by \eqref{Rmatrix} satisfy \eqref{QYBE} with $R(\omega,\omega')=R(a,b,c,d)$ given by 
\begin{equation}
    \label{R}
    \underset{a+d}{\emptyvertex}\qquad\underset{b+c}{\fullvertex}\qquad
    \underset{d-b}{\vertical}\qquad\underset{a-c}{\horizontal}\qquad
    \underset{a+b}{\turndown}\qquad\underset{c+d}{\turnup}\quad.
\end{equation}
(ii) All the $R$-matrices in \eqref{QYBE} with weights \eqref{omegaweights}, \eqref{omegaprimeweights}, \eqref{R} are non-singular for $a,b,c,d\in\Bbbk$, provided  
\begin{equation}
\det R(\omega)=-b^2\neq0\quad\text{and}\quad \det R(\omega,\omega')=-(a+d)^2(b+c)^2  \neq0\;. 
\end{equation}
Denote by $\Bbbk_{\rm loc}$ the appropriate localisation of $\Bbbk$ where the inverse of $(a+d)(b+c)$ exists. Then the inverse $R(\omega,\omega')^{-1}=R(a,b,c,d)^{-1}$ of the $R$-matrix \eqref{R} over $\Bbbk_{\rm loc}$ is given by the weights
\begin{equation}
    \label{inverseR}
    \underset{\frac{b+c}{(a+d)(b+c)}}{\emptyvertex}\qquad\underset{\frac{a+d}{(a+d)(b+c)}}{\fullvertex}\qquad
    \underset{\frac{c-a}{(a+d)(b+c)}}{\vertical}\qquad\underset{\frac{b-d}{(a+d)(b+c)}}{\horizontal}\qquad
    \underset{\frac{a+b}{(a+d)(b+c)}}{\turndown}\qquad\underset{\frac{c+d}{(a+d)(b+c)}}{\turnup}\quad .
\end{equation}
\end{lemma}
\begin{proof}
  A somewhat tedious and lengthy, but straightforward, computation whose details we omit.  
\end{proof}

\begin{remark}\rm
    The solutions we consider are part of the asymmetric six-vertex model \cite{Baxter:book}. All our solutions satisfy the constraint
    \[
    \omega_1\omega_2+\omega_3\omega_4-\omega_5\omega_6=0\;.
    \]
    This is known as the {\em free-fermion} point of the six-vertex model in the literature. 
\end{remark}

Let $T=T(\omega):=T(a,b)$ be the resulting monodromy matrix as in (\ref{T2R}) with Boltzmann weights $\omega$ depending on $a$ and $b$ as in (\ref{omegaweights}). Similarly, let $T' = T(\omega') := T(c,d)$ be the monodromy matrix with weights $\omega'$ as in (\ref{omegaprimeweights}). We use the shorthand notation $A,B,C,D$ (resp. $A',B',C',D'$) for the row-to-row transfer matrices associated to $T$ (resp. $T'$) as in (\ref{ABCD}).

\begin{lemma}\label{lem:ABCrelations}
    The monodromy matrices $T=T(a,b)$ and $T'=T(c,d)$ form a solution of \eqref{RTT} with $\omega=(a,b)$, $\omega'=(c,d)$ and the $R(\omega,\omega')$-matrix given by \eqref{R}.
\end{lemma}

\begin{proof}
The assertion is proved by a standard argument, see e.g. \cite{Baxter:book}, called the railroad argument or principle, where one applies repeatedly \eqref{QYBE}.
\end{proof}

To obtain a better algebraic understanding of the Yang-Baxter algebra $\op{YB}_n$ generated by the solutions of \eqref{QYBE}, we first rewrite the six-vertex $R$-matrix with weights \eqref{omegaweights} in operator form,
\begin{equation}\label{RisT}
R(a,b)=\left(\begin{smallmatrix}
1&0\\0&0\end{smallmatrix}\right)\otimes\left(\begin{smallmatrix}1&0\\0&1\end{smallmatrix}\right)
+\left(\begin{smallmatrix}
0&1\\0&0\end{smallmatrix}\right)\otimes\left(\begin{smallmatrix}0&0\\a+b&0\end{smallmatrix}\right)
+\left(\begin{smallmatrix}
0&0\\1&0\end{smallmatrix}\right)\otimes\left(\begin{smallmatrix}0&1\\0&0\end{smallmatrix}\right)
+\left(\begin{smallmatrix}
0&0\\0&1\end{smallmatrix}\right)\otimes\left(\begin{smallmatrix}a&0\\0&b\end{smallmatrix}\right)=
\begin{pmatrix}
\left(\begin{smallmatrix}1&0\\0&1\end{smallmatrix}\right) &
\left(\begin{smallmatrix}0 &0\\a+b&0\end{smallmatrix}\right)\vspace{0.1cm}\\
\left(\begin{smallmatrix}0&1\\0&0\end{smallmatrix}\right)&
\left(\begin{smallmatrix}a&0\\0&b\end{smallmatrix}\right)
\end{pmatrix}
\end{equation}
from which we can now easily read of the Yang-Baxter algebra $\op{YB}_1$ for $n=1$. To construct the algebra $\op{YB}_n$ for $n>1$ we can employ the coproduct relations,
\begin{gather}
    \Delta A=A\otimes A+C\otimes B\label{copA}\\
    \Delta B=B\otimes A+D\otimes B\\
    \Delta C=A\otimes C+C\otimes D\\
    \Delta D=B\otimes C+D\otimes D
\end{gather}
which express the algebra $\op{YB}_{m+n}\subset\End V^{\otimes(m+n)}$ on the left in terms of the algebras $\op{YB}_{m}\subset\End V^{\otimes m}$ and $\op{YB}_{n}\subset\End V^{\otimes n}$ on the right. They are a direct consequence of the definitions \eqref{T2R} and \eqref{ABCD}.

Employing the coproduct formulae one computes via induction in $n$ the explicit form of the elements in $\op{YB}_n$ for $n>1$: define for $1\le i<j\le n$ in $\End V^{\otimes n}$ the operators
\begin{equation} \label{Eij}
E_{ij}(a,b)=\left(\begin{smallmatrix}1&0\\0&1\end{smallmatrix}\right)\otimes\cdots\otimes
\left(\begin{smallmatrix}1&0\\0&1\end{smallmatrix}\right)\otimes
\underset{i}{\left(\begin{smallmatrix}0&1\\0&0\end{smallmatrix}\right)}\otimes
\left(\begin{smallmatrix}a&0\\0&b\end{smallmatrix}\right)\otimes\cdots\otimes
\left(\begin{smallmatrix}a&0\\0&b\end{smallmatrix}\right)\otimes
\underset{j}{\left(\begin{smallmatrix}0&0\\a+b&0\end{smallmatrix}\right)}\otimes
\left(\begin{smallmatrix}1&0\\0&1\end{smallmatrix}\right)\otimes\cdots\otimes
\left(\begin{smallmatrix}1&0\\0&1\end{smallmatrix}\right)
\end{equation}
and set
\begin{eqnarray}
    E_{-\infty, j}(a,b) &=& \left(\begin{smallmatrix}a&0\\0&b\end{smallmatrix}\right)\otimes\cdots\otimes
\left(\begin{smallmatrix}a&0\\0&b\end{smallmatrix}\right)\otimes
\underset{j}{\left(\begin{smallmatrix}0&0\\a+b&0\end{smallmatrix}\right)}\otimes
\left(\begin{smallmatrix}1&0\\0&1\end{smallmatrix}\right)\otimes\cdots\otimes
\left(\begin{smallmatrix}1&0\\0&1\end{smallmatrix}\right)\\
    E_{i,\infty}(a,b) &=& \left(\begin{smallmatrix}1&0\\0&1\end{smallmatrix}\right)\otimes\cdots\otimes
\left(\begin{smallmatrix}1&0\\0&1\end{smallmatrix}\right)\otimes
\underset{i}{\left(\begin{smallmatrix}0&1\\0&0\end{smallmatrix}\right)}\otimes
\left(\begin{smallmatrix}a&0\\0&b\end{smallmatrix}\right)\otimes\cdots\otimes
\left(\begin{smallmatrix}a&0\\0&b\end{smallmatrix}\right)\;.
\end{eqnarray}
Then one has the following expressions for the $A,B,C$ and $D$-operators:
\begin{lemma}
\begin{eqnarray}
    A(a,b)&=& 1+\sum_{r\ge 1}\;\sum_{1\le i_1<j_1<\ldots<i_r<j_r\le n}E_{i_1j_1}(a,b)\cdots E_{i_rj_r}(a,b) \label{Aop}\\
    B(a,b)&=& \sum_{r\ge 1}\;\sum_{1\le j_1<\ldots<i_r<j_r\le n}E_{-\infty,j_1}(a,b)E_{i_2j_2}(a,b)\cdots E_{i_rj_r}(a,b)\\
    C(a,b)&=& \sum_{r\ge 1}\;\sum_{1\le i_1<j_1<\ldots<i_r\le n}E_{i_1j_1}(a,b)\cdots E_{i_{r-1}j_{r-1}}(a,b)E_{i_r,\infty}(a,b)\\
    D(a,b)&=& 
    \left(\begin{smallmatrix}
a&0\\0&b
\end{smallmatrix}\right)^{\otimes n}+
    \sum_{r\ge 1}\;\sum_{1\le j_1<\ldots<i_r\le n}E_{-\infty,j_1}(a,b)E_{i_2j_2}(a,b)\cdots E_{i_{r-1}j_{r-1}}(a,b)E_{i_r,\infty}(a,b)\notag
\end{eqnarray}
Here the sums run over all possible ordered tuples of integers satisfying the inequalities as indicated. 
\end{lemma}

\begin{proof}
The proof proceeds by induction in $n$, the size of the chain, and makes use of the coproduct relations. For brevity, let $A=A(a,b), B=B(a,b),\ldots, E_{ij} = E_{ij}(a,b)$ etc. The formula for $n=1$ follows from \eqref{RisT} and is easily checked,
\[
A=\left(\begin{smallmatrix}
1&0\\0&1
\end{smallmatrix}\right),\quad
B=\left(\begin{smallmatrix}
0&0\\a+b&0
\end{smallmatrix}\right),\quad
C=\left(\begin{smallmatrix}
0&1\\0&0
\end{smallmatrix}\right),\quad
D=\left(\begin{smallmatrix}
a&0\\0&b
\end{smallmatrix}\right)\;.
\]
Now assume that the asserted expressions hold for $n\ge 1$ and denote them by $A^{(n)},B^{(n)},C^{(n)},D^{(n)}$. Then according to \eqref{copA} and \eqref{RisT} we have for $n+1$ that
\[
A^{(n+1)}=(1\otimes\Delta)A^{(n)}=A^{(n)}\otimes\left(\begin{smallmatrix}
    1&0\\0&1
\end{smallmatrix}\right)+C^{(n)}\otimes\left(\begin{smallmatrix}
0&0\\a+b&0
\end{smallmatrix}\right)\;,
\]
The first term in the sum gives
\[
A^{(n)}\otimes\left(\begin{smallmatrix}
    1&0\\0&1
\end{smallmatrix}\right)=
1+\sum_{r\ge 1}\;\sum_{1\le i_1<j_1<\ldots<i_r<j_r< n+1}E_{i_1j_1}\cdots E_{i_rj_r}
\]
while the second term yields the missing terms where $j_r=n+1$,
\[
C^{(n)}\otimes\left(\begin{smallmatrix}
0&0\\a+b&0
\end{smallmatrix}\right)=\sum_{r\ge 1}\;\sum_{1\le i_1<j_1<\ldots<i_r<j_r= n+1}E_{i_1j_1}\cdots E_{i_rj_r}\;.
\]
The other cases $B^{(n+1)},C^{(n+1)},D^{(n+1)}$ are similar.
\end{proof}

The expressions simplify in the special case where we set $a=b=x$. As this is the case which we will connect to the construction of Schur's $Q$-functions, we cover it in some detail here. The general case with $a\neq b$ will describe supersymmetric Schur functions instead.

First we note that for $a=b=x$ the $R$-matrix in \eqref{RisT} simplifies to
\begin{equation}
    R(x,x)=\begin{pmatrix}
        1 & 2 x \sigma^+\\
        \sigma^- & x\cdot 1
    \end{pmatrix}
\end{equation}
where $\sigma^+=\left(\begin{smallmatrix}0&0\\1&0\end{smallmatrix}\right)$ and $\sigma^-=\left(\begin{smallmatrix}0&1\\0&0\end{smallmatrix}\right)$. Denote by $\sigma^{\pm}_i\in\End V^{\otimes n}$ with $1\le i\le n$ the operators that act in the $i$th factor of the tensor product as $\sigma^\pm$ and as the identity everywhere else. We trivially have for $1\le i\neq j\le n$ the relations,
\begin{equation}\label{hcbosons}
    (\sigma_i^{\pm})^2=0,\qquad \sigma^-_i\sigma^+_i+\sigma^+_i\sigma^-_i=1,\qquad
    \sigma^-_i\sigma^+_j-\sigma^+_j\sigma^-_i=\sigma_i^\pm\sigma^\pm_j-\sigma^\pm_j\sigma^\pm_i=0\;.
\end{equation}
Specialising $a=b=x$ in the expressions for the Yang-Baxter algebra we now obtain the following simplified expressions:
\begin{lemma}\label{lem:hcbosons}
\begin{eqnarray}
    A(x)&=& 1+\sum_{r\ge 1}2^r\sum_{1\le i_1<j_1<\ldots<i_r<j_r\le n}x^{j_1-i_1+\cdots+j_r-i_r}\sigma^-_{i_1}\sigma^+_{j_1}\cdots\sigma^-_{i_r}\sigma^+_{j_r}\\
    B(x)&=& \sum_{r\ge 1}2^r\sum_{1\le j_1<\ldots<i_r<j_r\le n}x^{j_1+j_2-i_2+\cdots+j_r-i_r}\sigma^+_{j_1}\sigma^-_{i_2}\sigma^+_{j_2}\cdots\sigma^-_{i_r}\sigma^+_{j_r}\\
    C(x)&=& \sum_{r\ge 1}2^r\sum_{1\le i_1<j_1<\ldots<i_r\le n}x^{j_1-i_1+\cdots+j_{r-1}-i_{r-1}+n-i_r}\sigma^-_{i_1}\sigma^+_{j_1}\cdots\sigma^{+}_{j_{r-1}}\sigma^-_{i_r}\\
    D(x)&=&x^n+ \sum_{r\ge 1}2^r\sum_{1\le j_1<i_2<\ldots<j_{r-1}<i_r\le n}x^{j_1+j_2-i_2+\cdots+j_{r-1}-i_{r-1}+n-i_r}\sigma^+_{j_1}\sigma^-_{i_2}\sigma^+_{j_2}\cdots\sigma^{+}_{j_{r-1}}\sigma^-_{i_r}\notag
\end{eqnarray}
\end{lemma}

\begin{remark}\rm\label{rmk:hcbosons}
The expressions for the Yang-Baxter algebra in the last lemma allow for the following quantum particle interpretation: the commutation relations \eqref{hcbosons} define so-called {\em hard-core bosons} on a one-dimensional lattice; see e.g. \cite{Matsubara-Matsuda}. The latter are quantum particles which obey Bose statistics with respect to different lattice sites but behave like fermions at the same lattice site due to an infinite repulsion, the hard-core. In fact, one easily verifies that the $RTT$-relation \eqref{RTT} holds for any representation of hard-core bosons not just the one we are using in $\End V^{\otimes n}$. That is, consider the free algebra generated by the $\sigma_i^\pm$ modulo the relations \eqref{hcbosons}, then the expressions for the $A,B,C$ and $D$-operator still satisfy the relations \eqref{RTT}. Interpret $\sigma^+_i$ as the creation operator for a hard-core boson at site $i$ and $\sigma^-_i$ as the annihilation operator, then we see that each individual term in the $A$-operator displaces $r$ bosons to the right. The $B$-operator does the same but in addition adds a single boson to the left of all the other bosons which are moving. The $D$-operator on the other hand moves bosons to the left and the $C$-operator does the same but removes in addition a single boson at a site right to all the other bosons moving.
\end{remark}

We now return to the general case where $a\neq b$. The following proposition summarises some of the commutation relations resulting from \eqref{RTT}.
\begin{proposition}
    Let $\p,\q$ be indeterminates that are central in $\op{YB}_n$, i.e. $\p$ and $\q$ both commute with the entries of $T$ and $T'$. Assuming that $a+d$ is invertible in $\Bbbk$ (or in a suitable localisation thereof) we have the following commutation relations in $\End W$,
    \begin{gather}
    [A,A']=0\\
  \label{eq:A+B}  [A+\p B,A'+\p B']=\p^2\frac{b+c-a-d}{a+d}\;B'B\\ 
  \label{eq:A+C}  [A'+\q(c+d)C',A+\q(a+b)C]=\q^2(a+b)(c+d)\frac{b+c-a-d}{a+d}CC'\;.
    \end{gather}
 \end{proposition}

\begin{remark}\rm
    In the special case where $\p^2=\q^2=0$ or $a+d=b+c$ it follows from \eqref{eq:A+B} and \eqref{eq:A+C} that
     \begin{equation}
    [A+\p B,A'+\p B']=[A+\q(a+b)C,A'+\q(c+d)C']=0\;.
    \end{equation}
    In this case, we call the respective model {\em integrable} in the sense of Baxter \cite{Baxter:book} as for fixed $\p$ (or $\q$) we have a two-parameter family of commuting transfer matrices, $\{A(a,b)+\p B(a,b)~:~a,b\in\Bbbk\}$ (or $\{A(a,b)+\q (a+b)C(a,b)~:~a,b\in\Bbbk\}$). In the following, we will mainly focus on the special case $a=b=x$ and $c=d=y$, that is, we reduce to the simpler one-parameter case.
\end{remark}

\begin{proof}
We employ Lemma \ref{lem:ABCrelations}: acting with the matrix equation \eqref{RTT} on basis vectors in $V\otimes V\otimes W$, we obtain
    \begin{gather}
        (a+d)AA'=(a+d)A'A\\
        (a+d)BB'=(b+c)B'B \label{eq:BB'}\\
         (a+d)AB'=(c+d)A'B+(d-b)B'A \label{eq:AB'}\\
        (a+d)BA'=(a-c)A'B+(a+b)B'A \label{eq:BA'}
    \end{gather}
    and
    \begin{gather}
        (a+d)C'C=(b+c)CC'\\
         (a+d)A'C=(c+d)AC'+(a-c)CA'\\
        (a+d)C'A=(d-b)AC'+(a+b)CA'\;.
    \end{gather}
    Using the latter, one computes in a second step the relations
     \begin{gather}
     (A+\p B)(A'+\p B')=(A'+\p B')(A+\p B)+\p^2\frac{b+c-a-d}{a+d}\;B'B
    \end{gather}
    and for $\kappa,\kappa'$ central in $\op{YB}_n$
    \begin{multline}
        (A'+\kappa' C')(A+\kappa C)=(A+\kappa C)(A'+\kappa'C')+\\
        \frac{\kappa(c+d)-\kappa'(a+b)}{a+d}\;AC'+\frac{\kappa'(a+b)-\kappa(c+d)}{a+d}\;CA'+\kappa\kappa'\frac{b+c-a-d}{a+d}\;CC'\;.
    \end{multline}
    From these relations together with the prerequisite that $\p,\q$ commute with $A,A'$, $B,B'$ and $C,C'$ the claimed identities are now easily deduced upon setting $\kappa=\q(a+b)$ and $\kappa'=\q(c+d)$.
\end{proof}


\subsection{Skew diagrams and the six-vertex Yang-Baxter algebra}
We now give a combinatorial description of the action of the Yang-Baxter algebra in $\End V^{\otimes n}$ very similar to the one obtained in \cite{korff21}. To this end we need some additional notions first.

Let $n\ge2$ and consider the tensor product $V^{\otimes n}$. We index its standard basis as follows: 
\begin{equation}\label{spin_basis}
\{\ket{\lambda}=v_{\m_1}\otimes\cdots\otimes v_{\m_n}\in V^{\otimes n}~:~\m\in\Z_2^n\}\;,
\end{equation}
where we identify the binary string $\m$ with a strict partition $\lambda\in\SP$ whose parts are given by the positions of the 1-letters in the string $\m$ in descending order (from left to right). The length of $\lambda$, denoted by $\ell(\lambda)$, is the number of 1-letters in the binary string, or equivalently, the number of non-zero parts in the partition $\lambda$. We have the following decomposition of $V^{\otimes n}$,
\begin{equation}\label{quantum_space}
V^{\otimes n}=\bigoplus_{k=0}^n V_k,\qquad \textrm{where} \qquad V_k=\bigoplus_{\ell(\lambda)=k}\Bbbk \ket{\lambda}\;.
\end{equation}
Thus, for fixed $n$ the basis elements \eqref{spin_basis} in $V^{\otimes n}$ are indexed by the subset of strict partitions with $\lambda_1\le n$ (which implies $\ell(\lambda)\le n$).

If $\lambda,\mu$ are partitions (not necessarily strict) with $\mu\subset\lambda$, then we call a skew diagram $\lambda/\mu$ a {\em connected} border strip 
if it does not contain any $2\times 2$ square and each box in $\lambda/\mu$ shares at least one common edge with another box in $\lambda/\mu$. 
If $\lambda/\mu$ is a disjoint union of such connected border strips, then we call it a {\em disjoint} border strip or 
a broken rim hook and denote the number of connected components by $\#(\lambda/\mu)$. 

For each connected border strip $s$ in $\lambda/\mu$ define its width $\wid(s)$ as the number of columns it intersects in $\lambda/\mu$ and its height $\het(s)$ to be the number of rows it intersects\footnote{We note that in the context of the Murnaghan-Nakayama rule it is common in the literature to define the height as the number of rows minus one instead.}.

\begin{lemma}\label{lem:AandB} Let $a,b\in\Bbbk$ be arbitrary but fixed and $\mu\in\SP$ be a strict partition with $\mu_1\le n$. The following describes the actions of the $A,B,C$ and $D$-operator (as defined in \eqref{ABCD}) of the monodromy matrix $T=T(a,b)$ in terms of the basis \eqref{spin_basis}.\medskip

\noindent (i) The $A$-operator acts according to
    \begin{equation}
    A\,\ket{\mu}= \sum_{\lambda}(a+b)^{\#(\lambda/\mu)}\prod_{s\in\lambda/\mu}a^{\wid(s)-1}b^{\het(s)-1}\;\ket{\lambda},
    \end{equation}
    where the sum runs over all strict partitions $\lambda$ with $\lambda_1\le n$ such that $\lambda/\mu$ is a broken rim hook  
    and $\ell(\lambda)=\ell(\mu)$, and where the product runs over all connected border strips $s$ in $\lambda/\mu$. In particular, we allow for the case $\lambda=\mu$, that is, $\lambda/\mu=\emptyset$.
\medskip

\noindent (ii) The $B$-operator acts according to
    \begin{equation}
    B\,\ket{\mu}=\sum_{\lambda}(a+b)^{\#(\lambda/\mu)}\prod_{s\in\lambda/\mu}a^{\wid(s)-1}b^{\het(s)-1}\;\ket{\lambda},
    \end{equation}
    where the sum runs over all strict partitions $\lambda$ with $\lambda_1\le n$ such that $\lambda/\mu$ is a broken rim hook and $\ell(\lambda)=\ell(\mu)+1$, and where the product runs over all connected border strips $s$ in $\lambda/\mu$. That is, the skew diagram $\lambda/\mu$ must be a broken rim hook which adds a new row.
    \medskip
    
\noindent (iii)  The $C$-operator acts according to
    \begin{equation}
    C\,\ket{\mu}=\sum_{\lambda}(a+b)^{\#(\mu/\lambda)-1} a^{n-\ell(\mu)+1}b^{\ell(\mu)}\prod_{s\in\mu/\lambda}a^{-\wid(s)}b^{-\het(s)}\;\ket{\lambda},
    \end{equation}
    where the sum runs over all strict partitions $\lambda$ with $\lambda_1\le n$ such that $\mu/\lambda$ is a broken rim hook and $\ell(\lambda)=\ell(\mu)-1$, and where the product runs over all connected border strips $s$ in $\mu/\lambda$. That is, the skew diagram $\mu/\lambda$ must be a broken rim hook that removes a row.
    \medskip    
    
\noindent (iv)   The $D$-operator acts according to
    \begin{equation}
    D\,\ket{\mu}=\sum_{\lambda}(a+b)^{\#(\mu/\lambda)} a^{n-\ell(\mu)}b^{\ell(\mu)}\prod_{s\in\mu/\lambda}a^{-\wid(s)}b^{-\het(s)}\;\ket{\lambda},
    \end{equation}
    where the sum runs over all strict partitions $\lambda$ with $\lambda_1\le n$ such that $\mu/\lambda$ is a broken rim hook and $\ell(\lambda)=\ell(\mu)$, and where the product runs over all connected border strips $s$ in $\mu/\lambda$.   
\end{lemma}

\begin{proof}
    The proof is analogous to the one in \cite{korff21}: observe that under the bijection between binary strings $\m$ and strict partitions $\lambda$ the vertex configurations $\turnup$ and $\turndown$ correspond to the start and end of a connected border strip, respectively. Hence, counting their occurrence in a lattice row configuration gives the total number of connected pieces in a border strip. Note that for the $A$-operator it follows from the `ice rule' that the number of both types of vertices must be equal, while for the $B$-operator we have one additional vertex $\turndown$ corresponding to a border strip starting on the main diagonal and increasing the length of the strict partition.

    The vertices $\fullvertex$ and $\horizontal$ can only occur between a pair of vertices $\turnup$ (to the left) and $\turndown$ (to the right) and signal respectively a step up or a step to the left in a connected piece of a border strip. Thus, they measure the height and width of the piece. The decrease by one in both cases results from the fact that the end of a connected border strip also belongs to a square in the skew diagram resulting from the vertex $\turndown$.

    Finally, the remaining vertices $\emptyvertex$ and $\vertical$ can only occur in between connected pieces of a broken rim hook (right of a vertex $\turndown$ and left of a vertex $\turnup$) and because they both have weight one they do not contribute to the weight of the skew diagram.
\end{proof}

We include an example to illustrate the combinatorial description of the $A$ and $B$-operator and the proof of the last lemma.

\begin{figure}
\centering
\includegraphics[width=.9\textwidth]{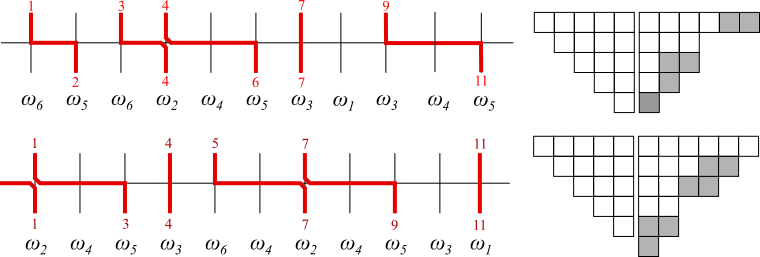} 
\caption{The action of the $A$ and $B$-operator in terms of (shifted) Young diagrams.}
\label{fig:AandB}
\end{figure}

\begin{example}\rm
    Let $n=11$. An example of the action of the $A$ and $B$-operator is shown in Figure \ref{fig:AandB}. Consider the top lattice row configuration for the $A$-operator. The strict partition given by the binary string on the top vertical edges is $\mu=(9,7,4,3,1)$, while the resulting strict partition obtained from the binary string on the bottom vertical edges is $\lambda=(11,7,6,4,2)$. The resulting shifted skew diagram is obviously a disconnected border strip but we can directly read its shape off from the lattice row configuration: starting from the left consider the first path segment connecting position 1 on the top and position 2 at the bottom. The latter corresponds to adding a single box in row one of the diagram of $\mu$. The next segments contain the vertex $\fullvertex$ followed by the vertex $\horizontal$ that signals the addition of a connected border strip to $\mu$ starting in the second row and has two boxes in the same column and two boxes in the row above. The straight line $\vertical$ signals that no box is added in that row, and, finally, the last segment is adding again two boxes in the same row. Thus, there are in total 3 connected components of the broken rim hook $\lambda/\mu$, one of height and width 1, one of height and width 2 and one of height 1 and width 2. Therefore, we obtain the weight $(a+b)^3a^2b$ according to Lemma \ref{lem:AandB}. 
\end{example}

Let $T^\perp(a,b)$ be the monodromy matrix whose entries are the adjoint operators of $A,B,C$ and $D$ in $V^{\otimes n}$. That is, its entries are the operators $A^\perp$, $B^\perp$, $C^\perp$, and $D^\perp$ whose matrix elements are given by $\bra{\lambda}\mc{O}^\perp(a,b)\ket{\mu}=\bra{\mu}\mc{O}(a,b)\ket{\lambda}$ with $\mc{O}=A,B,C,D$ and $\lambda,\mu\in\SP$ satisfying $\lambda_1,\mu_1\le n$. Here $\bra{\lambda}$ denotes, as usual, the dual basis of \eqref{spin_basis}, i.e. we have that $\langle\lambda|\mu\rangle=\delta_{\lambda,\mu}$.

\begin{lemma} \label{perplemma}
Recall the definition \eqref{quantum_space} of the subspaces $V_\ell = \{|\lambda\rangle | \ell(\lambda) = \ell\}$ with $1\le \ell\le n$. For each such $\ell$ we have that $A$, $D$, $A^\perp$, and $D^\perp\in\End V_\ell$, while $B,C^\perp: V_\ell\to V_{\ell+1}$ for $\ell<n$ and $C,B^\perp: V_\ell\to V_{\ell-1}$ for $\ell>1$ and are the null-operator otherwise. If $a,b,a+b\in\Bbbk$ are invertible, then we have the identities
\begin{equation}
A^\perp(a,b)=b^\ell a^{n-\ell}D(a^{-1},b^{-1}), \qquad B^\perp(a,b)= (a+b)b^{\ell-1} a^{n-\ell}C(a^{-1},b^{-1})\;,
\end{equation}
\begin{equation}
D^\perp(a,b)=b^\ell a^{n-\ell}A(a^{-1},b^{-1}),\qquad C^\perp(a,b)= (a+b)^{-1}b^{\ell+1} a^{n-\ell}B(a^{-1},b^{-1})\;.
\end{equation}
Moreover, the transposed operators have a `local' (graphical) description in terms of the following vertices and Boltzmann weights, obtained by reflecting the original vertices \eqref{6vconfig} across the horizontal axis:
\begin{equation} \label{Rperp}
    \underset{1}{\emptyvertex}\qquad
    \underset{b}{\fullvertex}\qquad
    \underset{1}{\vertical}\qquad\underset{a}{\horizontal}\qquad
    \underset{1}{\turnUp}\qquad\underset{a+b}{\turnDown}\;.
\end{equation}
\end{lemma}

\begin{proof}
The graphical description of the adjoint operators in terms of the reflected vertices is a direct consequence of the definition of the adjoint. For any weights $\omega$, using \eqref{Rmatrix}, we have \[R^\perp(\omega)v_{\alpha}\otimes v_\delta = \sum_{\gamma,\beta=0,1}R(\omega)^{\gamma\delta}_{\alpha\beta}\;v_{\gamma}\otimes v_\beta= \sum_{\gamma,\beta=0,1}\omega\left(\vertex{\alpha}{\beta}{\gamma}{\delta}\right) v_{\gamma}\otimes v_\beta = \sum_{\gamma,\beta=0,1}\omega^\perp\left(\vertex{\alpha}{\delta}{\gamma}{\beta}\right) v_{\gamma}\otimes v_\beta,\] where the adjoint is taken in the second tensor factor, and $\omega^\perp$ is the weight defined as 
$$(\omega^\perp_1,\omega^\perp_2,\omega^\perp_3,\omega^\perp_4,\omega^\perp_5,\omega^\perp_6)=(\omega_1,\omega_2,\omega_3,\omega_4,\omega_6,\omega_5)$$ 
where $\omega^\perp_i$ with $i=1,\ldots,6$ are the weights of the vertices shown in \eqref{Rperp} from left to right.

The first part of the assertion, the identities between the entries of $T^\perp$ and $T$, follows from Lemma \ref{lem:AandB}. For example, by that lemma, \[A(a,b)\,\ket{\mu}= \sum_{\lambda}(a+b)^{\#(\lambda/\mu)}\prod_{s\in\lambda/\mu}a^{\wid(s)-1}b^{\het(s)-1}\;\ket{\lambda},\] where $\mu\in\SP$ is a strict partition with $\mu_1\le n$ and the sum runs over all strict partitions $\lambda\in\SP$ with $\lambda_1\le n$ such that $\lambda/\mu$ is a broken rim hook and $\ell(\lambda)=\ell(\mu)$. Therefore, \begin{align*} A^\perp(a,b)\,\ket{\lambda} &= \sum_{\mu}(a+b)^{\#(\lambda/\mu)}\prod_{s\in\lambda/\mu}a^{\wid(s)-1}b^{\het(s)-1}\;\ket{\mu} \\&= b^\ell a^{n-\ell}\sum_{\mu} b^{-\ell}a^{\ell-n} (ab(a^{-1}+b^{-1}))^{\#(\lambda/\mu)}\prod_{s\in\lambda/\mu}a^{\wid(s)-1}b^{\het(s)-1}\;\ket{\mu} \\&= b^\ell a^{n-\ell}\sum_{\mu}(a^{-1}+b^{-1})^{\#(\lambda/\mu)} a^{\ell-n}b^{-\ell}\prod_{s\in\lambda/\mu}a^{\wid(s)}b^{\het(s)}\;\ket{\mu} \\&= b^\ell a^{n-\ell}D(a^{-1},b^{-1})\,\ket{\lambda},
\end{align*}
where the sum now runs over all partitions $\mu$ such that $\lambda/\mu$ is a broken rim hook and $\ell(\lambda)=\ell(\mu)$.

The other cases are similar.
\end{proof}

\begin{remark}\label{rmk:perp}\rm
In the case $a=b=x$ and $x\in\Bbbk$ invertible, the relations of Lemma \ref{perplemma} simplify and do not depend on the restriction to the subspaces $V_\ell$. Namely, we have 
\[A^\perp(x)=x^nD(x^{-1}), \qquad B^\perp(x)= 2x^n C(x^{-1}), \qquad C^\perp(x)= \frac{1}{2}x^nB(x^{-1}), \qquad D^\perp(x)=x^nA(x^{-1})\] and the corresponding Boltzmann weights simplify to
\begin{equation}\label{Rperp_a=b}
    \underset{1}{\emptyvertex}\qquad
    \underset{x}{\fullvertex}\qquad
    \underset{1}{\vertical}\qquad\underset{x}{\horizontal}\qquad
    \underset{1}{\turnUp}\qquad\underset{2x}{\turnDown}.
\end{equation}
\end{remark}

\subsection{Spin reversal}
There is a natural involution of exchanging black and white go-stones in \eqref{6vconfig} which leaves this set of vertex configurations invariant, albeit it swaps pairs of Boltzmann weights. In the physics literature on the six-vertex model which is intimately linked to the Heisenberg XXZ quantum spin-chain, this is known as "spin-reversal" \cite{Baxter:book}. In terms of the basis \eqref{spin_basis} this involution corresponds to exchanging 0 and 1-letters in a binary string, 
\begin{equation}\label{spin_reversal}
v_{\m_1}\otimes\cdots\otimes v_{\m_n}\mapsto v_{1-\m_1}\otimes\cdots\otimes v_{1-\m_n},
\end{equation}
and extending by linearity this defines an involutive map $V_k\to V_{n-k}$ on the vector space \eqref{quantum_space}. 

We now describe spin-reversal in terms of strict partitions in order to discuss how the Yang-Baxter algebra and its combinatorial action transform under spin-reversal.

\begin{lemma}\label{lem:spinreversal}
Given a binary string $\m=\m_1\ldots\m_n$ with $k$ one-letters and $n-k$ zero-letters, denote by $\bar\m$ the binary string with $\bar\m_i=1-\m_i$. Let $\lambda,\bar\lambda\in\SP$ be the corresponding strict partitions and $\rho_n=(n,\ldots,2,1)$ the staircase partition of size $n$. Then the shifted Young diagram $S(\bar\lambda)$ is (up to a reflection and rotation) the complement of the shifted Young diagram $S(\lambda)$ in the Young diagram of $\rho_n$.
\end{lemma}

\begin{figure}
\begin{center}
\[
\scalebox{0.75}{
\begin{tikzpicture}
  
  \draw (0,8)--(7,8);
  \draw (0,7)--(7,7);
  \draw (1,6)--(6,6);
  \draw (2,5)--(4,5);

  \draw (0,8)--(0,7);
  \draw (1,8)--(1,6);
  \draw (2,8)--(2,5);
  \draw (3,8)--(3,5);
  \draw (4,8)--(4,5);
  \draw (5,8)--(5,6);
  \draw (6,8)--(6,6);
  \draw (7,8)--(7,7);
  
  \draw (8,7)--(9,7);
  \draw (7,6)--(9,6);
  \draw (5,5)--(9,5);
  \draw (4,4)--(9,4);
  \draw (4,3)--(9,3);
  \draw (5,2)--(9,2);
  \draw (6,1)--(9,1);
  \draw (7,0)--(9,0);
  \draw (8,-1)--(9,-1);

  \draw (4,4)--(4,3);
  \draw (5,5)--(5,2);
  \draw (6,5)--(6,1);
  \draw (7,6)--(7,0);
  \draw (8,7)--(8,-1);
  \draw (9,7)--(9,-1);

  \draw[fill=white] (3,5) circle (.15);
  \draw[fill=black] (4,5) circle (.15);
  \draw[fill=white] (4,6) circle (.15);
  \draw[fill=white] (5,6) circle (.15);
  \draw[fill=black] (6,6) circle (.15);
  \draw[fill=white] (6,7) circle (.15);
  \draw[fill=black] (7,7) circle (.15);
  \draw[fill=white] (7,8) circle (.15);

  \draw[fill=black] (4,4) circle (.15);
  \draw[fill=white] (5,4) circle (.15);
  \draw[fill=black] (5,5) circle (.15);
  \draw[fill=black] (6,5) circle (.15);
  \draw[fill=white] (7,5) circle (.15);
  \draw[fill=black] (7,6) circle (.15);
  \draw[fill=white] (8,6) circle (.15);
  \draw[fill=black] (8,7) circle (.15);

  \node at (3.5,8.5) {{\huge $\lambda$}};
  \node at (-0.5,7.5) {{\Large 7}};
  \node at (0.5,6.5) {{\Large 5}};
  \node at (1.5,5.5) {{\Large 2}};

  \node at (9.7,3.5) {{\huge $\bar\lambda$}};
  \node at (8.5,-1.5) {{\Large 8}};
  \node at (7.5,-0.5) {{\Large 6}};
  \node at (6.5,0.5) {{\Large 4}};
  \node at (5.5,1.5) {{\Large 3}};
  \node at (4.5,2.5) {{\Large 1}};
  
\end{tikzpicture}}\]
\end{center}
\caption{Spin-reversal in terms of shifted Young diagrams.}
\label{fig:spinreversal}
\end{figure}
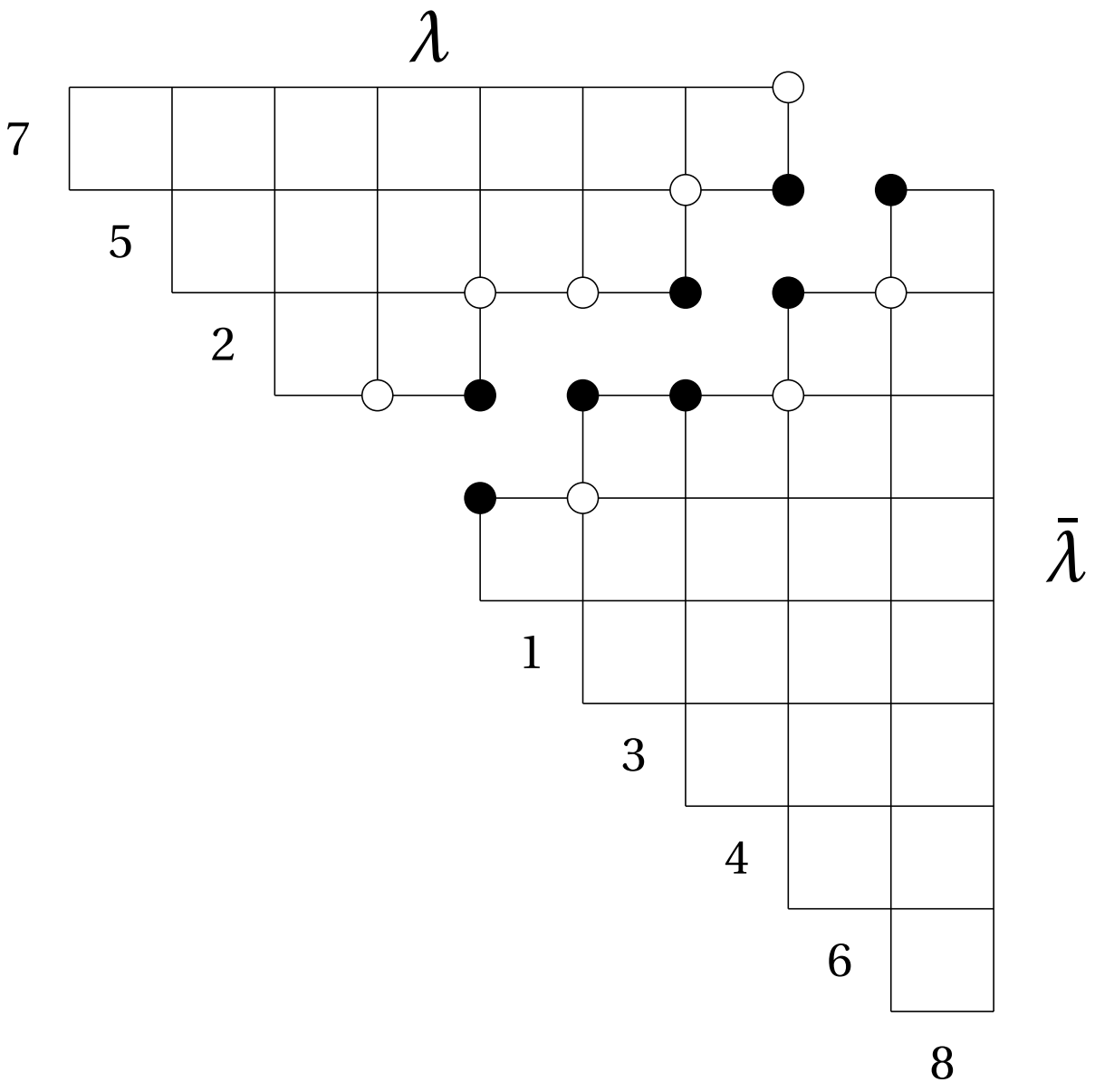

\begin{example}\rm 
    We present a simple example which will make the claim obvious: set $n=8$ and $\lambda=(7,5,2)$. That is, $\m=01001010$. Hence, we find that $\bar m=10110101$ and $\bar \lambda=(8,6,4,3,1)$. See Figure \ref{fig:spinreversal} for the construction in terms of shifted Young diagrams.
\end{example}

\begin{proof}
    Let $\lambda$ be the strict partition corresponding to the binary string $\m$. Interpreted as a set we then have $\lambda\subset\{1,\ldots,n\}$. By construction, $\bar \lambda$ is the strict partition which as a set is the complement of $\lambda$ in $\{1,\ldots,n\}$ with the latter being the $n$-staircase partition $\rho_n\in\SP$.
\end{proof}

The following lemma is a reformulation of the action of the Yang-Baxter algebra under spin-reversal. We will need in particular the formulae for the $A$ and $C$-operator for our discussion of the type-B boson-fermion correspondence below.
\begin{lemma}\label{lem:AandC}
 (i)   For fixed $a,b\in\Bbbk$ the $A$-operator of the monodromy matrix $T=T(a,b)$ acts according to
    \begin{equation}
    A\,\ket{\mu}= \sum_{\lambda}(a+b)^{(\#\bar \lambda/\bar \mu)}\prod_{s\in\bar \lambda/\bar \mu}b^{\wid(s)-1}a^{\het(s)-1}\;\ket{\lambda},
    \end{equation}
    where $\mu$ is a strict partition with $\mu_1\le n$ and the sum runs over all strict partitions $\lambda$ with $\lambda_1\le n$ such that $\bar \lambda/\bar \mu$ is a broken rim hook and $\ell(\lambda)=\ell(\mu)$. As before, we allow for the case $\lambda=\mu$, that is, $\bar \lambda/\bar \mu=\emptyset$.
\medskip

\noindent (ii)    For fixed $a,b\in\Bbbk$ the $C$-operator of the monodromy matrix $T=T(a,b)$ acts according to
    \begin{equation}
    C\,\ket{\mu}=\sum_{\lambda}(a+b)^{(\#\bar \lambda/\bar \mu)-1}\prod_{s\in\bar \lambda/\bar \mu}b^{\wid(s)-1}a^{\het(s)-1}\;\ket{\lambda},
    \end{equation}
    where $\mu$ is a strict partition with $\mu_1\le n$ and the sum runs over all strict partitions $\lambda$ with $\lambda_1\le n$ such that $\bar \lambda/\bar \mu$ is a broken rim hook and $\ell(\lambda)=\ell(\mu)+1$. That is, the skew diagram $\bar \lambda/\bar \mu$ must be a broken rim hook which adds a new row.

    \noindent (iii)    For fixed $a,b\in\Bbbk$ the $B$-operator of the monodromy matrix $T=T(a,b)$ acts according to
    \begin{equation}
    B\,\ket{\mu}=\sum_{\lambda}(a+b)^{\#(\bar \mu/\bar \lambda)} b^{\ell(\mu)+1}a^{n-\ell(\mu)}\prod_{s\in\bar \mu/\bar \lambda}b^{-\wid(s)}a^{-\het(s)}\;\ket{\lambda},
    \end{equation}
    where $\mu$ is a strict partition with $\mu_1\le n$ and the sum runs over all strict partitions $\lambda$ with $\lambda_1\le n$ such that $\bar \mu/\bar \lambda$ is a broken rim hook and $\ell(\lambda)=\ell(\mu)-1$. That is, the skew diagram $\bar \mu/\bar \lambda$ must be a broken rim hook which deletes a row.
    \medskip    
    
\noindent (iv)    For fixed $a,b\in\Bbbk$ the $D$-operator of the monodromy matrix $T=T(a,b)$ acts according to
    \begin{equation}
    D\,\ket{\mu}=\sum_{\lambda}(a+b)^{\#(\bar \mu/\bar \lambda)} b^{\ell(\mu)}a^{n-\ell(\mu)}\prod_{s\in\bar \mu/\bar \lambda}b^{-\wid(s)}a^{-\het(s)}\;\ket{\lambda},
    \end{equation}
    where $\mu$ is a strict partition with $\mu_1\le n$ and the sum runs over all strict partitions $\lambda$ with $\lambda_1\le n$ such that $\bar \mu/\bar \lambda$ is a broken rim hook and $\ell(\lambda)=\ell(\mu)$.   
\end{lemma}

N.B. despite negative powers occurring in the above combinatorial writing of the formulae the sum over all exponents of $a,b$ and $a+b$ appearing in each term must always be positive as only positive powers enter the weights of individual vertices occurring in a lattice configuration. One can therefore formally invert $a,b,a+b$ in the combinatorial computation, the final result will only contain positive powers.

\begin{proof}
We apply the map \eqref{spin_reversal} to $W$. This has the effect of sending $\lambda\mapsto\bar \lambda$ and results in another $R$-matrix with Boltzmann weights
\begin{equation}\label{weight_reversal}    
    \underset{1}{\emptyvertex}\qquad\underset{a}{\fullvertex}\qquad
    \underset{1}{\vertical}\qquad\underset{b}{\horizontal}\qquad
    \underset{1}{\turndown}\qquad\underset{a+b}{\turnup}\;,
\end{equation}
and also swaps the $B$ and $C$-operators. Up to the swap in the weights of $\turnup$ and $\turndown$, these are the Boltzmann weights in \ref{omegaweights} with $a$ and $b$ swapped. Therefore, applying the analogous reasoning as in the proof of Lemma \ref{lem:AandB} gives the result, noting that $\ell(\bar \lambda) = n-\ell(\lambda)$.
\end{proof}

\begin{figure}
\centering
\includegraphics[width=.9\textwidth]{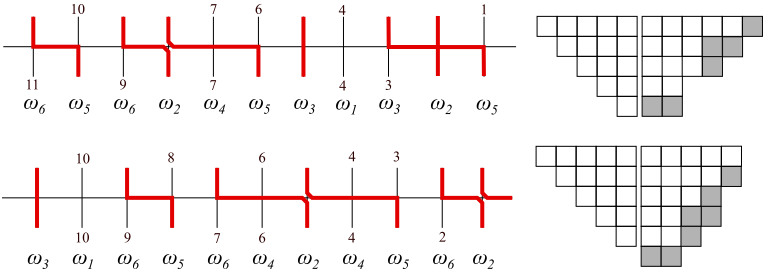} 
\caption{The action of the $A$ and $C$-operator in terms of (shifted) Young diagrams.}
\label{fig:AandC}
\end{figure}


\subsection{Factorisation into five-vertex models} \label{sec:layer5v}
The combinatorial description of the six-vertex Yang-Baxter algebra in Lemma \ref{lem:AandB} suggests a possible simplification of lattice models that split each border strip into horizontal and vertical strips. This is indeed possible by specialising either the parameter $a$ or the parameter $b$ in the weights \eqref{omegaweights} of $T(a,b)$ to zero. Explicitly, this leads to the following two five-vertex models with nonzero Boltzmann weights
\begin{equation}
    \label{R1}
    \underset{1}{\emptyvertex}\qquad
    \underset{1}{\vertical}\qquad\underset{a}{\horizontal}\qquad
    \underset{a}{\turndown}\qquad\underset{1}{\turnup}
\end{equation}
and
\begin{equation}
    \label{R2}
    \underset{1}{\emptyvertex}\qquad\underset{b}{\fullvertex}\qquad
    \underset{1}{\vertical}\qquad
    \underset{b}{\turndown}\qquad\underset{1}{\turnup}\;.
\end{equation}
The lattice configurations of both five-vertex models give rise to non-intersecting lattice paths (where the vertex $\fullvertex$ is interpreted as two paths touching but not intersecting) which in the literature  have been called {\em vicious} and {\em osculating walkers}, respectively \cite{Fisher-vicious-walks, Brak-osculating, Korff-vicious-osculating}.

We now state an algebraic proof how these two five-vertex models are related to the six-vertex model with weights \eqref{omegaweights} by looking at the corresponding $R$-matrices and their decomposition with respect to an exact short sequence $0\to U\hookrightarrow V\otimes V\twoheadrightarrow U'\to 0$. Assume for simplicity that $a,b\in\Bbbk^\times$ are invertible (if not localise accordingly) and define $U\subset V\otimes V$ to be the subspace spanned by $u_0=(a/b)v_0\otimes v_1-v_1\otimes v_0$ and $u_1=v_1\otimes v_1$ and denote by $U'=V\otimes V/U$ the corresponding quotient space. 

\begin{proposition}\label{prop:6to5}
    Let $\imath:V\otimes V\to U'\otimes V$ be the linear map given by $v_\alpha\otimes v_\beta\mapsto u'_\alpha\otimes v_\beta$, where $\alpha,\beta\in\{0,1\}$ and $u'_0=v_0\otimes v_0$, $u'_1=v_0\otimes v_1+v_1\otimes v_0$. Then $\imath$ is a linear isomorphism and we have that
    \begin{equation} \label{eq:degen-fusion}
        \imath\circ R(a,b)=R_{13}(a,0)R_{23}(0,b)\circ\imath\;,
    \end{equation}
    where on the left we have the $R$-matrix \eqref{Rmatrix} with weights \eqref{omegaweights} and on the right the $R$-matrices have weights \eqref{R1} and \eqref{R2}, respectively.
\end{proposition}

\begin{proof}
     Let $R(a,0,0,b)$ be the six-vertex $R$-matrix \eqref{Rmatrix} with weights \eqref{R} when replacing $a\to a$, $b\to0$, $c\to0$, $d\to b$. Note that $u_0,u_1,u_0'$, and $u_1'$ of $V\otimes V$ are a basis of $V\otimes V$. One verifies that $U$ is the kernel of $R(a,0,0,b)$ by applying $R(a,0,0,b)$ to the vectors $u_0,u_1$. For example,
    \[\begin{array}{c@{\hspace{0pt}}c@{\hspace{0pt}}c@{\hspace{0pt}}c}
\scalebox{1}{
\begin{tikzpicture}
\draw[black] (-0.3,0) -- (0.3,0);
\draw[black] (0, -0.3) -- (0, 0.3);
\filldraw[color=black, fill=white] (-0.3,0) circle (3pt);
\filldraw[color=black, fill=black] (0,0.3) circle (3pt);
\filldraw[color=black, fill=black] (0.3,0) circle (3pt);
\filldraw[color=black, fill=white] (0,-0.3) circle (3pt);
\node at (-2.1,0) {$R(a,0,0,b) (u_0) = \frac{a}{b}$};
\node at (1.1,0) {$v_1\otimes v_0$};
\node at (0,-0.7) {$b$};
\end{tikzpicture}}&
\scalebox{1}{
\begin{tikzpicture}
\draw[black] (-0.3,0) -- (0.3,0);
\draw[black] (0, -0.3) -- (0, 0.3);
\filldraw[color=black, fill=white] (-0.3,0) circle (3pt);
\filldraw[color=black, fill=black] (0,0.3) circle (3pt);
\filldraw[color=black, fill=white] (0.3,0) circle (3pt);
\filldraw[color=black, fill=black] (0,-0.3) circle (3pt);
\node at (-1.2,0) {$+$};
\node at (-0.7,0) {$\frac{a}{b}$};
\node at (1.1,0) {$v_0\otimes v_1$};
\node at (0,-0.7) {$b$};
\end{tikzpicture}}&

\scalebox{1}{
\begin{tikzpicture}
\draw[black] (-0.3,0) -- (0.3,0);
\draw[black] (0, -0.3) -- (0, 0.3);
\filldraw[color=black, fill=black] (-0.3,0) circle (3pt);
\filldraw[color=black, fill=white] (0,0.3) circle (3pt);
\filldraw[color=black, fill=white] (0.3,0) circle (3pt);
\filldraw[color=black, fill=black] (0,-0.3) circle (3pt);
\node at (-0.9,0) {$-$};
\node at (1.1,0) {$v_0\otimes v_1$};
\node at (0,-0.7) {$a$};
\end{tikzpicture}}&

\scalebox{1}{
\begin{tikzpicture}
\draw[black] (-0.3,0) -- (0.3,0);
\draw[black] (0, -0.3) -- (0, 0.3);
\filldraw[color=black, fill=black] (-0.3,0) circle (3pt);
\filldraw[color=black, fill=white] (0,0.3) circle (3pt);
\filldraw[color=black, fill=black] (0.3,0) circle (3pt);
\filldraw[color=black, fill=white] (0,-0.3) circle (3pt);
\node at (-0.9,0) {$-$};
\node at (1.1,0) {$v_1\otimes v_0$,};
\node at (0,-0.7) {$a$};
\end{tikzpicture}}
\end{array}\]
which equals 0.

From \eqref{QYBE} one finds by setting $\omega=(a,0)$ and $\omega'=(0,b)$ that
    \[
    R_{12}(a,0,0,b)R_{13}(a,0)R_{23}(0,b)=R_{23}(0,b)R_{13}(a,0)R_{12}(a,0,0,b)\;.
    \]
This equation shows that the product  $R_{13}(a,0)R_{23}(0,b)$ leaves $U\otimes V$ invariant. 
Therefore, the restriction of $R_{13}(a,0)R_{23}(0,b)$ to the quotient $U'\otimes V$ is well-defined. Computing the action of $R_{13}(a,0)R_{23}(0,b)$ on $U\otimes V$ and $U'\otimes V$ explicitly using the bases provided, one finds that $R_{13}(a,0)R_{23}(0,b)$ maps $U\otimes V$ to zero, while its restriction to $U'\otimes V$ gives the six-vertex model $R$-matrix $R(a,b)$.

For example, we apply both sides of (\ref{eq:degen-fusion}) to $v_1\otimes v_0\in V\otimes V$:

\[\begin{array}{c@{\hspace{0pt}}c@{\hspace{0pt}}c@{\hspace{0pt}}c@{\hspace{0pt}}c}
\scalebox{1}{
\begin{tikzpicture}
\draw[black] (0,-0.6) -- (0,0.6);
\draw[black] (-0.3, 0.3) -- (0.3, 0.3);
\draw[black] (-0.3, -0.3) -- (0.3, -0.3);
\filldraw[color=black, fill=white] (-0.3,-0.3) circle (3pt);
\filldraw[color=black, fill=black] (-0.3,0.3) circle (3pt);
\filldraw[color=black, fill=white] (0,0.6) circle (3pt);
\filldraw[color=black, fill=white] (0.3,0.3) circle (3pt);
\filldraw[color=black, fill=white] (0.3,-0.3) circle (3pt);
\filldraw[color=black, fill=black] (0,-0.6) circle (3pt);
\filldraw[color=black, fill=black] (0,0) circle (3pt);
\node at (0,1.2) {$R_{13}(a,0)R_{23}(0,b) (u_1'\otimes v_0) =$};
\node at (1.1,0) {$u_0'\otimes v_1$};
\node at (1.9,0) {$+$};
\node at (0,-1.0) {$b$};
\end{tikzpicture}}&
\scalebox{1}{
\begin{tikzpicture}
\draw[black] (0,-0.6) -- (0,0.6);
\draw[black] (-0.3, 0.3) -- (0.3, 0.3);
\draw[black] (-0.3, -0.3) -- (0.3, -0.3);
\filldraw[color=black, fill=white] (-0.3,-0.3) circle (3pt);
\filldraw[color=black, fill=black] (-0.3,0.3) circle (3pt);
\filldraw[color=black, fill=white] (0,0.6) circle (3pt);
\filldraw[color=black, fill=white] (0.3,0.3) circle (3pt);
\filldraw[color=black, fill=black] (0.3,-0.3) circle (3pt);
\filldraw[color=black, fill=white] (0,-0.6) circle (3pt);
\filldraw[color=black, fill=black] (0,0) circle (3pt);
\node at (1.4,0) {$v_1\otimes v_0\otimes v_0$};
\node at (0,-1.0) {$b$};
\end{tikzpicture}}&
\scalebox{1}{
\begin{tikzpicture}
\draw[black] (0,-0.6) -- (0,0.6);
\draw[black] (-0.3, 0.3) -- (0.3, 0.3);
\draw[black] (-0.3, -0.3) -- (0.3, -0.3);
\filldraw[color=black, fill=black] (-0.3,-0.3) circle (3pt);
\filldraw[color=black, fill=white] (-0.3,0.3) circle (3pt);
\filldraw[color=black, fill=white] (0,0.6) circle (3pt);
\filldraw[color=black, fill=white] (0.3,0.3) circle (3pt);
\filldraw[color=black, fill=black] (0.3,-0.3) circle (3pt);
\filldraw[color=black, fill=white] (0,-0.6) circle (3pt);
\filldraw[color=black, fill=white] (0,0) circle (3pt);
\node at (-1,0) {$+$};
\node at (1.4,0) {$v_1\otimes v_0\otimes v_0$};
\node at (0,-1.0) {$a$};
\end{tikzpicture}}&
\scalebox{1}{
\begin{tikzpicture}
\draw[black] (0,-0.6) -- (0,0.6);
\draw[black] (-0.3, 0.3) -- (0.3, 0.3);
\draw[black] (-0.3, -0.3) -- (0.3, -0.3);
\filldraw[color=black, fill=black] (-0.3,-0.3) circle (3pt);
\filldraw[color=black, fill=white] (-0.3,0.3) circle (3pt);
\filldraw[color=black, fill=white] (0,0.6) circle (3pt);
\filldraw[color=black, fill=white] (0.3,0.3) circle (3pt);
\filldraw[color=black, fill=white] (0.3,-0.3) circle (3pt);
\filldraw[color=black, fill=black] (0,-0.6) circle (3pt);
\filldraw[color=black, fill=white] (0,0) circle (3pt);
\node at (-1,0) {$+$};
\node at (1.1,0) {$u_0'\otimes v_1$};
\node at (0,-1.0) {$a$};
\end{tikzpicture}}&
\end{array}\]

In the quotient $U'$, we may freely add and subtract vectors of $U$, so \begin{align*} R_{13}(a,0)R_{23}(0,b)(u_1'\otimes v_0) &= (a+b)u_0'\otimes v_1 + (a+b)v_1\otimes v_0\otimes v_0 \\&= (a+b)u_0'\otimes v_1 + (a+b)v_1\otimes v_0\otimes v_0 + b((a/b)v_0\otimes v_1 - v_1\otimes v_0)\otimes v_0 \\&= (a+b)u_0'\otimes v_1 + au_1'\otimes v_0.\end{align*}
Next, we apply $R(a,b)$ to $v_1\otimes v_0$.

\[\begin{array}{c@{\hspace{0pt}}c}

\scalebox{1}{
\begin{tikzpicture}
\draw[black] (-0.3,0) -- (0.3,0);
\draw[black] (0, -0.3) -- (0, 0.3);
\filldraw[color=black, fill=black] (-0.3,0) circle (3pt);
\filldraw[color=black, fill=white] (0,0.3) circle (3pt);
\filldraw[color=black, fill=white] (0.3,0) circle (3pt);
\filldraw[color=black, fill=black] (0,-0.3) circle (3pt);
\node at (-2,0) {$R(a,b) (v_1\otimes v_0) =$};
\node at (1.1,0) {$v_0\otimes v_1$};
\node at (0,-0.7) {$a+b$};
\end{tikzpicture}}&

\scalebox{1}{
\begin{tikzpicture}
\draw[black] (-0.3,0) -- (0.3,0);
\draw[black] (0, -0.3) -- (0, 0.3);
\filldraw[color=black, fill=black] (-0.3,0) circle (3pt);
\filldraw[color=black, fill=white] (0,0.3) circle (3pt);
\filldraw[color=black, fill=black] (0.3,0) circle (3pt);
\filldraw[color=black, fill=white] (0,-0.3) circle (3pt);
\node at (-1,0) {$+$};
\node at (1.1,0) {$v_1\otimes v_0$.};
\node at (0,-0.7) {$a$};
\end{tikzpicture}}
\end{array}\]

Applying $\imath$ gives $(a+b)u_0'\otimes v_1 + au_1'\otimes v_0$, so both sides are equal. The remaining identities are verified in a similar manner.
\end{proof}

The $R$-matrix identity \eqref{eq:degen-fusion} implies via \eqref{T2R} the following identities for the corresponding Yang-Baxter algebras of the 5 and six-vertex models.
\begin{corollary}\label{cor:6to5}
    Let $\q$ be an indeterminate that is central in $\op{YB}_n$, i.e. $\q$ commutes with the entries of $T$ and $T'$. We have the following identities relating the transfer matrices of the six and five-vertex models,
    \begin{equation}\label{AB6to5}
        A(a,b)=A(a,0)A(0,b)\qquad\text{and}\qquad B(a,b)=B(a,0)A(0,b)+A(a,0)B(0,b)\;.
    \end{equation}
    Furthermore, if we define $\bQ(a,b)= A(a,b) + \q B(a,b)$, then we have the additional identity
\begin{equation} \label{ABQ}
    \bQ(a,b) = \bQ(a,0)\bQ(0,b)\;.
\end{equation}
\end{corollary}
N.B. the introduction of the central indeterminate $\q$ is useful as its power keeps track of the number of new parts added to a partition. 

\begin{proof}
The first two identities \eqref{AB6to5} are derived by making use of the map $\imath:V\otimes V\to U'\otimes V$ from Proposition \ref{prop:6to5}. Extend the latter as follows, $\imath^{\otimes n}:V\otimes V^{\otimes n}\to U'\otimes V^{\otimes n}$ with $v_\alpha\otimes\ket{\lambda}\mapsto u'_\alpha\otimes\ket{\lambda}$ and recall that the operators $A(a,b),\;B(a,b)$ and $A(a,0),\,A(0,b),\, B(a,0),\,B(0,b)$ all act on the space $V^{\otimes n}$. It then follows from Definition \eqref{T2R} and Proposition \ref{prop:6to5} that \[\imath^{\otimes n}(T(a,b)v_\alpha\otimes \ket{\lambda}) = T_1(a,0)T_2(0,b)\imath^{\otimes n}( v_\alpha\otimes \ket{\lambda}) = T_{1}(a,0)T_{2}(0,b) u'_\alpha\otimes \ket{\lambda},\] 
Setting $\alpha=0$ we note that $A(a,b)\ket{\lambda}$ is the coefficient of $v_0$ in $T(a,b)v_0\otimes \ket{\lambda}$, while $A(a,0)A(0,b)\ket{\lambda}$ is the coefficient of $u_0'$ in $T_{1}(a,0)T_{2}(0,b) u_0'\otimes \ket{\lambda}$. Thus, since $v_0$ is mapped to $u_0'$ under $\imath$, the $A$-operators are equal. The proof of the second identity is similar: set $\alpha=1$ and note that $B(a,b)\ket{\lambda}$ is the coefficient of $v_0$ in  $T(a,b) v_1\otimes \ket{\lambda}$, while $(B(a,0)A(0,b)+A(a,0)B(0,b))\ket{\lambda}$ is the coefficient of $u_0'$ in $T_{1}(a,0)T_{2}(0,b) u_1'\otimes \ket{\lambda}$, and since $v_1$ is mapped to $u_1'$ under $\imath$, the second identity for the $B$-operators now follows.

Employing \eqref{AB6to5}, we then have 
    \[\bQ(a,b) = A(a,0)A(0,b) + \q B(a,0)A(0,b) + \q A(a,0)B(0,b)\] and \[\bQ(a,0)\bQ(0,b) = A(a,0)A(0,b) + \q B(a,0)A(0,b) + \q A(a,0)B(0,b) + \q^2B(a,0)B(0,b),\] 
    so we just need to show that $B(a,0)B(0,b)=0$, which follows from (\ref{eq:BB'}) in the case where $a+b\ne 0$. This means that for fixed $\lambda,\mu$, $\langle\lambda|B(a,0)B(0,b)|\mu\rangle$ is a polynomial in $a,b$ that is zero on the Zariski-open set $a\ne -b$, so it is zero for all $a,b$.
\end{proof}

By formally setting either $a$ or $b$ to zero in Lemma \ref{lem:AandB} we can immediately deduce the action of the Yang-Baxter algebra of the five-vertex models \eqref{R1} and \eqref{R2} in the basis \eqref{spin_basis} and their description in terms of skew diagrams: under the specialisation $a=0$ (resp. $b=0$), the sums over border strips become sums over horizontal strips (resp. vertical strips).

\begin{corollary} Let $a,b\in\Bbbk$ be arbitrary but fixed and $\mu\in\SP$ strict with $\mu_1\le n$.
\medskip

\noindent (i)   The action of the five-vertex A-operators simplifies to,
    \begin{equation}
    A(a,0)\,\ket{\mu}= \sum_{\lambda}a^{|\lambda/\mu|}\;\ket{\lambda}
    \qquad\text{and}\qquad
    A(0,b)\,\ket{\mu}= \sum_{\lambda} b^{|\lambda/\mu|}\;\ket{\lambda},
    \end{equation}
    where the first sum runs over all strict partitions $\lambda$ with $\lambda_1\le n$ such that $\lambda/\mu$ is a horizontal strip (at most one box in each column), while in the second sum it is a vertical strip (at most one box in each row). In both cases, one has in addition the restriction that $\ell(\lambda)=\ell(\mu)$. In particular, we allow for the case $\lambda=\mu$, that is, $\lambda/\mu=\emptyset$.
\medskip

\noindent (ii)    The action of the five-vertex $B$-operators simplifies to
    \begin{equation}
    B(a,0)\,\ket{\mu}=\sum_{\lambda} a^{|\lambda/\mu|}\;\ket{\lambda}
    \qquad\text{and}\qquad
    B(0,b)\,\ket{\mu}=\sum_{\lambda} b^{|\lambda/\mu|}\;\ket{\lambda},
    \end{equation}
    where the first sum runs over all strict partitions $\lambda$ with $\lambda_1\le n$ such that $\lambda/\mu$ is a horizontal strip, while in the second sum it is a vertical strip. In both cases, one now has in addition the restriction that $\ell(\lambda)=\ell(\mu)+1$. That is, the skew diagram $\lambda/\mu$ must be non-empty.
\end{corollary}
Using the transformation under spin reversal and Lemma \ref{lem:AandC}, analogous formulae for $C$ and $D$ follow similarly. As we shall not make use of them in this article we omit them here.

\subsection{Bijection with Marked Shifted Tableaux}

\begin{figure}[h]
\begin{center}$
\begin{array}{c}
\scalebox{0.8}{
\begin{tikzpicture}
  \draw (0.5,0)--(0.5,8);
  \draw (1.5,0)--(1.5,8);
  \draw (2.5,0)--(2.5,8);
  \draw (3.5,0)--(3.5,8);
  \draw (4.5,0)--(4.5,8);
  \draw (5.5,0)--(5.5,8);
  \draw (6.5,0)--(6.5,8);
  \draw (7.5,0)--(7.5,8);
  
  \draw (0,0.5)--(8,0.5);
  \draw (0,1.5)--(8,1.5);
  \draw (0,2.5)--(8,2.5);
  \draw (0,3.5)--(8,3.5);
  \draw (0,4.5)--(8,4.5);
  \draw (0,5.5)--(8,5.5);
  \draw (0,6.5)--(8,6.5);
  \draw (0,7.5)--(8,7.5);

\draw[line width=0.8mm, blue] (2.5,8)--(2.5,7.5)--(3.5,7.5)--(3.5,7);
\draw[line width=0.8mm, red] (3.5,7)--(3.5,6);
\draw[line width=0.8mm, blue] (3.5,6)--(3.5,5);
\draw[line width=0.8mm, red] (3.5,5)--(3.5,4);
\draw[line width=0.8mm, blue] (3.5,4)--(3.5,3);
\draw[line width=0.8mm, red] (3.5,3)--(3.5,2.5)--(6.5,2.5)--(6.5,2);
\draw[line width=0.8mm, blue] (6.5,2)--(6.5,1);
\draw[line width=0.8mm, red] (6.5,1)--(6.5,0);

\draw[line width=0.8mm, blue] (0.5,8)--(0.5,7);
\draw[line width=0.8mm, red] (0.5,7)--(0.5,6.5)--(1.5,6.5)--(1.5,6);
\draw[line width=0.8mm, blue] (1.5,6)--(1.5,5);
\draw[line width=0.8mm, red] (1.5,5)--(1.5,4);
\draw[line width=0.8mm, blue] (1.5,4)--(1.5,3.5)--(2.5,3.5)--(2.5,3);
\draw[line width=0.8mm, red] (2.5,3)--(2.5,2);
\draw[line width=0.8mm, blue] (2.5,2)--(2.5,1.5)--(3.5,1.5)--(3.5,1);
\draw[line width=0.8mm, red] (3.5,1)--(3.5,0);

\draw[line width=0.8mm, red] (0,4.5)--(0.5,4.5)--(0.5,4);
\draw[line width=0.8mm, blue] (0.5,4)--(0.5,3.5)--(1.5,3.5)--(1.5,3);
\draw[line width=0.8mm, red] (1.5,3)--(1.5,2);
\draw[line width=0.8mm, blue] (1.5,2)--(1.5,1);
\draw[line width=0.8mm, red] (1.5,1)--(1.5,0.5)--(2.5,0.5)--(2.5,0);

\draw[line width=0.8mm, blue] (0,1.5)--(0.5,1.5)--(0.5,0.5);
\draw[line width=0.8mm, red] (0.5,0.5)--(0.5,0);
  
  \node at (-0.5,7.5) {1'};
  \node at (-0.5,6.5) {1};
  \node at (-0.5,5.5) {2'};
  \node at (-0.5,4.5) {2};
  \node at (-0.5,3.5) {3'};
  \node at (-0.5,2.5) {3};
  \node at (-0.5,1.5) {4'};
  \node at (-0.5,0.5) {4};
  
  \node at (0.5,8.5) {1};
  \node at (1.5,8.5) {2};
  \node at (2.5,8.5) {3};
  \node at (3.5,8.5) {4};
  \node at (4.5,8.5) {5};
  \node at (5.5,8.5) {6};
  \node at (6.5,8.5) {7};
  \node at (7.5,8.5) {8};
 \end{tikzpicture}}

\hspace{50pt}

 \scalebox{0.8}{
\begin{tikzpicture}
  \draw[line width=0.7mm] (3,4)--(7,4);
  \draw[line width=0.7mm] (2,3)--(7,3);
  \draw[line width=0.7mm] (2,2)--(5,2);
  \draw[line width=0.7mm] (2,1)--(5,1);
  \draw[line width=0.7mm] (3,0)--(4,0);

  \draw[line width=0.7mm] (2,1)--(2,3);
  \draw[line width=0.7mm] (3,0)--(3,4);
  \draw[line width=0.7mm] (4,0)--(4,4);
  \draw[line width=0.7mm] (5,1)--(5,4);
  \draw[line width=0.7mm] (6,3)--(6,4);
  \draw[line width=0.7mm] (7,3)--(7,4);

  \draw[gray] (0,4) -- (3,4);
  \draw[gray] (0,3) -- (2,3);
  \draw[gray] (1,2) -- (2,2);
  \draw[gray] (0,3) -- (0,4);
  \draw[gray] (1,2) -- (1,4);
  \draw[gray] (2,3) -- (2,4);

  \node at (3.5,3.5) {\Large 1'};
  \node at (4.5,3.5) {\Large 3};
  \node at (5.5,3.5) {\Large 3};
  \node at (6.5,3.5) {\Large 3};
  \node at (2.5,2.5) {\Large 1};
  \node at (3.5,2.5) {\Large 3'};
  \node at (4.5,2.5) {\Large 4'};
  \node at (2.5,1.5) {\Large 2};
  \node at (3.5,1.5) {\Large 3'};
  \node at (4.5,1.5) {\Large 4};
  \node at (3.5,0.5) {\Large 4'};
  
 \end{tikzpicture}}
 \end{array}$
\end{center}
\caption{An example of the bijection between configurations of the layered five-vertex model and marked shifted tableaux. Here, $\lambda = (7,4,3,1)$ and $\mu = (3,1)$. The marked shifted (skew) tableau on the right can be read off row-by-row from the lattice configuration on the left by recording for each path (from right to left) the lattice row in which horizontal path edges occur. Paths entering from the left correspond to entries on the main diagonal in the skew tableau.}
\label{fig:Hamel-King-example}
\end{figure}
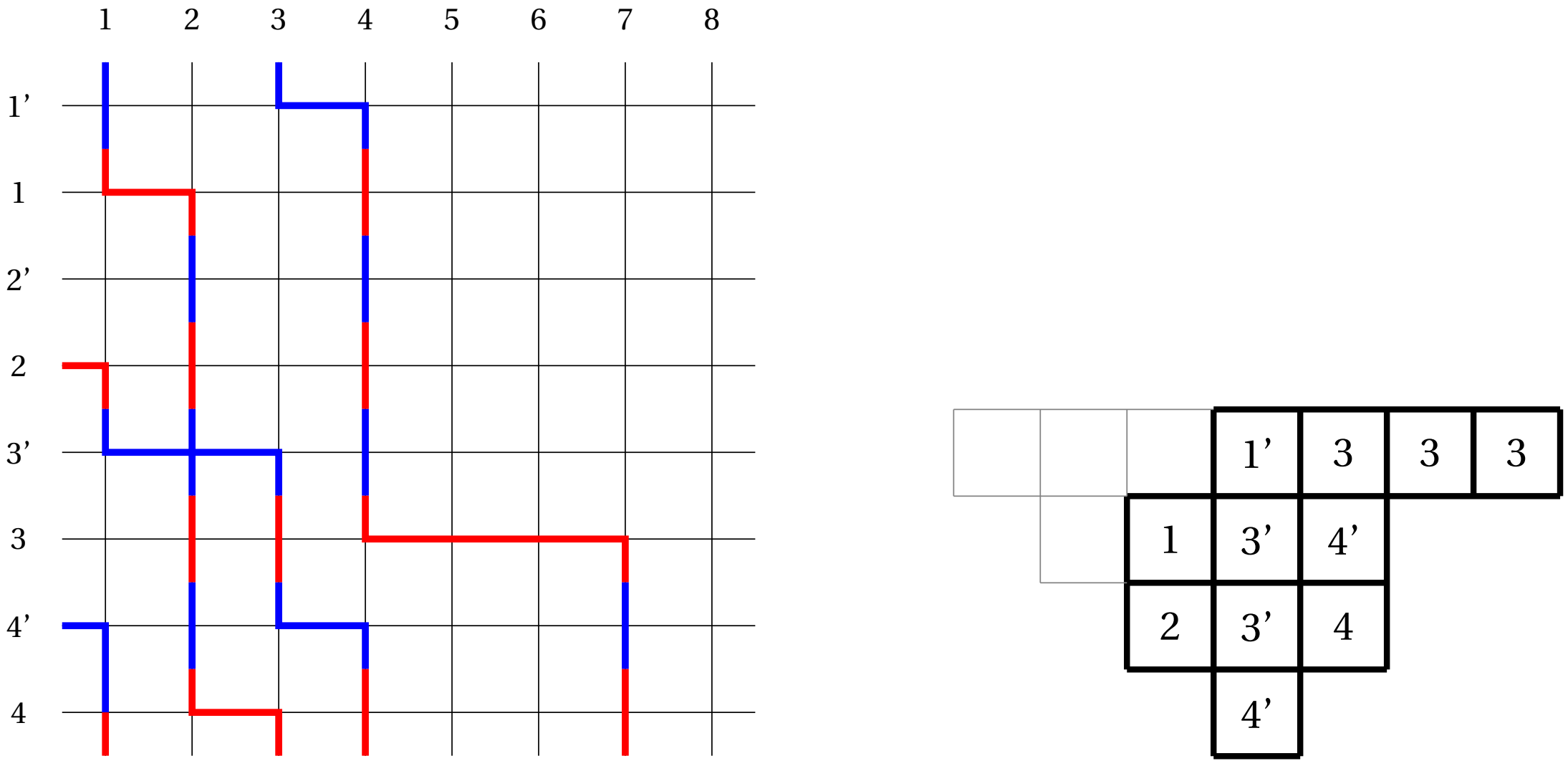

We now state explicit bijections between configurations of lattice models and (marked) shifted tableaux. In light of Corollary \ref{cor:6to5} we consider both, the six-vertex model and  lattice configurations where we alternate in the lattice rows between the two five-vertex models \eqref{R1} and \eqref{R2}. More precisely, we split each lattice row of the six-vertex model into two lattice rows, one for each five-vertex model, where the weight from \eqref{R2} are used in the top and the ones from \eqref{R1} in the bottom row. We call this arrangement the {\em layered five-vertex model}; see Figure \ref{fig:Hamel-King-example} for an example of such a lattice configuration.

\begin{lemma} \label{lem:HKbij}
    (i) Lattice configurations of the six-vertex model with weights \eqref{omegaweights} are in bijection with (unmarked) \emph{shifted tableaux}, while (ii) lattice configurations of the layered five-vertex models with weights given in \eqref{R1} and \eqref{R2} are in bijection with \emph{marked shifted tableaux}.
\end{lemma}

\begin{proof}
Most of the proof is the same for both cases, since every marked shifted tableau is also a shifted tableau, while every lattice configuration of the layered five-vertex model is also a configuration of the six-vertex model by Proposition \ref{prop:6to5} and Corollary \ref{cor:6to5}.

Starting with a lattice configuration $\mathcal{C}$ of either lattice model, we produce a shifted tableaux $\sT$ as follows. Let $b(i,j)$ denote the box in $i$th row and $j$th column of the shifted Young diagram $S(\lambda/\mu)$. Counting the paths from right to left in the lattice model (where we recall that none of the paths intersect, the vertex $\fullvertex$ is interpreted as two paths touching but not intersecting), we associate the $i$th path with the $i$th row of $S(\lambda/\mu)$. (When $\lambda_i=\mu_i$, this row will be empty, but we still include it in our count). For example, in Figure \ref{fig:Hamel-King-example}, path 1 enters the top of the lattice model in column 3 and exits the bottom in column 7, while path 2 starts at the top in column 1, meets but not intersects path 3, and then exits the bottom in column 4.

If path $i$ has a horizontal edge in row $k$ (marked or unmarked) of the lattice model between columns $j-1$ and $j$, we fill the box $b(i,i+j)$ with the entry $k$. Path $i$ has the same number of horizontal edges as the number of boxes in the $i$th row of $S(\lambda/\mu)$, and because paths move down and right in the lattice model, the entries in a given row of $S(\lambda/\mu)$ will be weakly increasing. For instance, in Figure \ref{fig:Hamel-King-example}, path 3 enters from the left of the lattice model and has horizontal edges in rows $2, 3'$, and $4$, and these are the entries of the third row of the tableau in columns 3, 4, and 5. N.B. the action of the $B$-operator corresponds to placing boxes on the main diagonal in the skew shifted tableau.

Now, consider two boxes $b = b(i,j), b' = b(i+1,j)$, with $\sT(b)=k_1, \sT(b')=k_2$. $b$ corresponds to path $i$ in the lattice model, which must have a horizontal edge in row $k_1$ between columns $j-1$ and $j$, and likewise path $i+1$ must have a horizontal edge in row $k_2$. Since paths do not cross or share edges, we must have $k_1\le k_2$, so columns of $\sT$ are also weakly increasing. Equality happens precisely when the lattice model has a vertex \fullvertex, as in Figure \ref{fig:Hamel-King-example}, where the \fullvertex in row $3'$, column 1 corresponds to the two $3'$ entries of the tableau.

In addition, if $b=b(i,j), b'=b(i+1,j+1)$, then since the boxes in $\sT$ with a given entry form a broken rim hook, we must have $\sT(b)<\sT(b')$. This is guaranteed by the lattice model, since paths $i$ and $i+1$ cannot have both an edge between columns $j-1$ and $j$ in the same row.

In the case of the layered five-vertex model, in a marked row the weight of \horizontal is 0, so path $i$ can only have at most one horizontal edge in any given marked row $k'$. This means that at most one entry in row $i$ of $\sT$ can equal $k'$. Additionally, in an unmarked row the weight of \fullvertex is 0, so if path $i$ has a horizontal edge in row $k$ between columns $j-1$ and $j$, path $i+1$ cannot have a horizontal edge in row $k$ between columns $j-2$ and $j-1$. This means that at most one entry in column $j$ of the tableau can equal $k$. Together, these restrictions ensure that $\sT$ is a marked shifted tableau. Conversely, by reversing the algorithm above, one can see that these are the only restrictions on $\sT$: lattice configurations of the six-vertex model map bijectively to shifted tableaux, whereas lattice configurations of the layered five-vertex model map bijectively to marked shifted tableaux.
\end{proof}

Fix two integers $m,n\ge 1$ and strict partitions $\lambda,\mu$, such that $m \ge \lambda_1 + \ell(\lambda)$, $m \ge \mu_1 + \ell(\mu)$. Consider the six-vertex model on the finite square lattice $\Gamma = [1,n]\times [1,m]$ with Boltzmann weights \eqref{omegaweights} which we now make dependent on the lattice row as follows: consider $\Bbbk=\Z[\q,x_1,y_1,\ldots,x_n,y_n]$ and in lattice row $1\le i\le n$ we set $a=x_i$ and $b=y_i$, where $\{\q,x_1,y_1,\ldots,x_n,y_n\}$ are some commuting indeterminates. We denote the $x$-variables collectively by $\mathbf{x}$ and the $y$-variables by $\mathbf{y}$. In addition, we impose the following boundary conditions for lattice configurations $\mc{C}:\mb{E}\to\{0,1\}$:

\begin{itemize}
\item The vertical edge on the top of column $i$ is 1 if $\mu$ has a part of size $i$, and 0 otherwise;
\item The vertical edge on the bottom of column $i$ is 1 if $\lambda$ has a part of size $i$, and 0 otherwise;
\item The values on the outer horizontal edges on the left can take values $0$ or $1$; when such an edge takes a value of 1, we obtain a factor of $\q$;
\item The outer horizontal edges on the right always have value $0$.
\end{itemize}
We denote the corresponding partition function defined in \eqref{Z} which is subject to these boundary conditions by $Z=Z_{\lambda}^\mu(\mathbf{x};\mathbf{y})\in\Z[\q,x_1,y_1,\ldots,x_n,y_n]$.

\begin{lemma} \label{lem:5equals6}
The partition function $Z_{\lambda}^\mu(\mathbf{x};\mathbf{y})\in\Z[\q,x_1,y_1,\ldots,x_n,y_n]$ of the six-vertex model subject to the above boundary conditions equals the matrix element
\[
Z_{\lambda}^\mu(\mathbf{x};\mathbf{y})= \langle\lambda|\bQ(x_n,y_n)\bQ(x_{n-1},y_{n-1})\cdots\bQ(x_1,y_1)|\mu\rangle\;,
\]
where $\bQ(x_i,y_i)=A(x_i,y_i)+\q B(x_i,y_i)$ as defined in Cor \ref{cor:6to5}. The same partition function can also be obtained as the partition function of the layered five-vertex model with $2n$-rows, which we label $1', 1, 2', 2, \ldots, n', n$ from top to bottom:
\begin{equation} \label{eq:ZandQ}Z_{\lambda}^\mu(\mathbf{x}|\mathbf{y})=\langle\lambda|\bQ(x_n,0)\bQ(0,y_n)\bQ(x_{n-1},0)\bQ(0,y_{n-1})\cdots \bQ(x_1,0)\bQ(0,y_1)|\mu\rangle.
\end{equation}
\end{lemma}

\begin{proof}
This is a standard computation within the area of lattice models and we have formally stated the result for the non-expert reader. By definition of the boundary conditions, the weighted summation over the lattice configuration of a single lattice row is given by the matrix elements of the operator $\bQ(x_i,y_i)=A(x_i,y_i)+\q B(x_i,y_i)$, where the $A$-operator corresponds to the case where the left horizontal lattice edge has value 0 and the $B$-operator to case when it has value 1. The summation over the entire lattice, not just a single row, is then recast in terms of matrix multiplication which is possible as the weight of a lattice configuration factorises into vertex weights; see \eqref{probC} and \eqref{Z}. The power of $\q$ on the both sides of \eqref{eq:ZandQ} equals the number of edges on the left boundary that have value 1.

The identity between the partition functions of the six and layered five-vertex model is a direct consequence of Corollary \ref{cor:6to5}.
\end{proof}

We now express the partition function as a weighted sum over tableaux. We need to introduce our weight functions in terms of tableaux first, where we distinguish between two cases:
\begin{itemize}
\item[(1)] For a {\em shifted} tableau $\sT$, define its weight $ \Wt(\sT) = \prod_{b\in S(\lambda/\mu)} \wt_{\sT}(b)$ by setting for each box $b$ in the shifted skew diagram $S(\lambda/\mu)$
 \begin{equation}
 \wt_{\sT}(b) = \begin{cases} x_i, & \text{if $b$ has the same entry as the box to its right} \\ y_i, & \text{if $b$ has the same entry as the box above it} \\ x_i+y_i, & \text{otherwise.}
 \end{cases} \label{weightdef}
 \end{equation}
 In the context of the first (resp. second) condition, if $S(\lambda/\mu)$ contains no box right of (resp. above) $b$, we consider the condition to be not valid.
 Note that the first two conditions are mutually exclusive since the boxes in $T$ with a given entry form a broken rim hook.

\item[(2)] Given a {\em marked shifted} tableau $\sT'$, define its \emph{supersymmetric weight}  $\Wt'(\sT') = \prod_{b\in S(\lambda/\mu)} \wt'_{\sT'}(b)$ by setting
\begin{equation}
 \hspace{20pt} \text{where} \hspace{20pt} 
 \wt'_{\sT'}(b) = \begin{cases} x_i, & \text{if } \sT'(b)=i, \\ y_i, & \text{if } \sT'(b)=i'.
 \end{cases}
 \end{equation}
\end{itemize}

With these definitions, the corresponding {\em supersymmetric} skew Schur $Q$-polynomials are defined as \cite[Eq. (8)]{hamel:king:ejc2015}: 
\begin{equation}\label{HKQ}
Q_{\lambda/\mu}(\mathbf{x};\mathbf{y}) := \sum_{\sT'} \Wt'(\sT')\;,
\end{equation}
where the sum runs over all {\em marked} shifted tableaux of shape $S(\lambda/\mu)$. Setting $x_i=y_i$ we recover the familiar skew Schur $P$ and $Q$-polynomials.

\begin{proposition}\label{prop:partfunQ} Suppose that $m \ge \lambda_1 + \ell(\lambda) - 1$, $m \ge \mu_1 + \ell(\mu) - 1$. Then the partition function of the six-vertex and layered five-vertex model both equal the supersymmetric skew Schur $Q$-polynomial,
\begin{equation}
Z^\mu_\lambda(\mathbf{x};\mathbf{y})=\q^{\ell(\lambda)-\ell(\mu)}Q_{\lambda/\mu}(\mathbf{x};\mathbf{y}), \label{6vertparfun}
\end{equation}
where the five-vertex model description matches the definition \eqref{HKQ} in terms of marked shifted tableaux, while the six-vertex model gives the alternative expression 
\begin{equation}
Q_{\lambda/\mu}(\mathbf{x}; \mathbf{y} ) = \sum_{\sT} \Wt(\sT) \label{eq:shifttab}
\end{equation}
 where the sum is now over all {\em unmarked} shifted tableaux with shape $S(\lambda/\mu)$.
\end{proposition}

\begin{proof}
To prove (\ref{6vertparfun}), we show that the bijection given in the proof of Lemma \ref{lem:HKbij} is weight-preserving in the case of the layered five-vertex model i.e. that the weight of $\sT'$ is the same as the weight of the lattice model configuration $\mathcal{C}$.

A vertex $v$ in (unmarked) row $k$ and column $j$ of $\mathcal{C}$ has weight $x_k$ if its left edge is occupied, and weight 1 if it is empty. If the left edge is occupied by an edge from path i, this corresponds to the box $b=b(i,i+j)$ in $\sT'$, and $\sT'(b)=k$, so that $\wt'_{\sT'}(b) = x_k$, the same as the weight of $v$.

Similarly, if $v$ is in row $k'$ and column $j$ of $\mathcal{C}$, then $v$ has weight $y_k$ if its left edge is occupied, and weight 1 if it is empty. If the left edge is occupied by an edge from path i, this corresponds to the box $b=b(i,i+j)$, and $\sT'(b)=k'$, so that $\wt'_{\sT'}(b) = y_k$ is again the same as the weight of $v$. Therefore, the weights of $\sT'$ and $\mathcal{C}$ are equal, so (\ref{6vertparfun}) holds.

To prove (\ref{eq:shifttab}), we combine (\ref{6vertparfun}) and the first equation in Lemma \ref{lem:5equals6} to say that $Q_{\lambda/\mu}$ is the partition function of the six-vertex model. In the proof of Lemma \ref{lem:HKbij}, we gave a bijection between lattice configurations of this lattice model and shifted tableaux, which we now prove is weight-preserving. Under the bijection, boxes $b$ in a shifted tableau $\sT$ are mapped to horizontal edges in the corresponding lattice model configuration $\mathcal{C}$. Each horizontal edge is the left edge of some vertex, and the three cases in (\ref{weightdef}), correspond to the vertices $\horizontal,\; \fullvertex$, and $\turndown$, respectively. In all cases, the Boltzmann weight for this vertex in the six-vertex model equals $\wt_{\sT}(b)$. All the other vertices in the lattice configuration have weight 1, so $\Wt(\sT) = \wt(\mathcal{C})$.
\end{proof}

\begin{remark}\rm
We end this section with a remark on supersymmetric Schur $Q$-polynomials, defined by Hamel and King \cite[Eq. (8)]{hamel:king:ejc2015}. These polynomials are \emph{not} supersymmetric as it is conventionally understood. A polynomial $f(x_1,\ldots,x_n; y_1,\ldots,y_n)$ is called supersymmetric if it is (independently) symmetric in both the $x$-variables and the $y$-variables, and if it satisfies the substitution property that $f(t,x_2,\ldots,x_n; -t,y_2,\ldots,y_n)$ is independent of $t$.

The polynomials $Q_{\lambda/\mu}(\bs{x};\bs{y})$ are not symmetric in either set of variables, or even in a simultaneous permutation of both sets of variables. This is a consequence of \eqref{eq:A+B}, since for arbitrary (distinct) parameters, the integrability of the lattice model breaks down, and the transfer matrices $\bQ(a,b)$ and $\bQ(c,d)$ do not in general commute. This conclusion also follows from \cite[Theorem~1]{hamel:king:ejc2015}.

On the other hand, these functions do satisfy the substitution property. The operator $\bQ(t,-t)$ is simply the identity operator, since the weight $\omega_5$ of $\turndown$ becomes 0 with this set of parameters (or set $a=-b=t$ in Lemma \ref{lem:AandB}). Therefore, by Proposition \ref{prop:partfunQ},
\begin{align*} Q_{\lambda/\mu}(x_1,\ldots,x_{i-1},&t,x_{i+1},\ldots,x_n; y_1,\ldots,y_{i-1},-t,y_{i+1},\ldots,y_n) \\&= Q_{\lambda/\mu}(x_1,\ldots,x_{i-1},x_{i+1},\ldots,x_n; y_1,\ldots,y_{i-1},y_{i+1},\ldots,y_n).\end{align*}
Due to their lack of symmetry, the supersymmetric Schur $Q$-polynomials are not suitable for the discussion of the boson-fermion correspondence below, which deals only with symmetric functions. However, the above contributes to the combinatorial study of these polynomials by realising them in terms of $R$-matrices and therefore as the partition function of both a layered five-vertex lattice model and a six-vertex model. The former encodes their formula in terms of marked shifted tableaux \cite[Eq. (8)]{hamel:king:ejc2015}, and the latter leads to a new formula \eqref{eq:shifttab} in terms of unmarked shifted tableaux.
Finally, by introducing column parameters to the lattice models above, it is possible through similar methods to obtain $R$-matrix formulas for the factorial supersymmetric Schur $Q$-functions \cite[Eq. (10)]{hamel:king:ejc2015}.
\end{remark}

\section{The infinite lattice and the boson-fermion correspondence}

 The boson-fermion correspondence plays an important role in representation theory and mathematical physics and we have already recalled the bosonic side, the Heisenberg algebra and its module the ring of symmetric functions in the introduction; for further details we refer the reader to \cite[Chapter I]{Macdonald:symmetric}. We now discuss the fermionic side of the correspondence. Our lattice model combinatorics will extend naturally to the fermionic Fock space.

\subsection{The boson-fermion correspondence for type A} 
Denote by $\mc{C}_A$ the Clifford algebra (defined over $\Bbbk$) generated by $\{\psi^+_i,\psi^-_i~:~i\in\Z\}$ subject to the canonical anticommutation relations
\begin{equation}\label{CAR}
\psi^\pm_i\psi^\pm_j+\psi^\pm_j\psi^\pm_i=0\qquad\text{and}\qquad\psi^+_i\psi^-_j+\psi^-_j\psi^+_i=\delta_{ij}\;.
\end{equation}
Set
\begin{equation}\label{Wpm}
 W^-_A=\Bigl(\bigoplus_{i\le 0}\Bbbk\psi^+_i\Bigr)\oplus\Bigl(\bigoplus_{i>0}\Bbbk\psi^-_i\Bigr)\qquad\text{and}\qquad
W^+_A=\Bigl(\bigoplus_{i> 0}\Bbbk\psi^+_i\Bigr)\oplus\Bigl(\bigoplus_{i\le 0}\Bbbk\psi^-_i\Bigr)\;.
\end{equation}
To unburden formulae we will drop the subscript $A$ from the notation if no confusion can arise and simply write $\mc{C}$ for $\mc{C}_A$ and $W^{\pm}$ for $W^{\pm}_A$ etc. The following lemma can for example be found in \cite{jimbo1983solitons}.
\begin{lemma}\label{lem:FA}
    The quotients $\mc{F}=\mc{C}/\mc{C}W^-$ and $\mc{\tilde F}=W^+\mc{C}\backslash\mc{C}$ are cyclic left and right $\mc{C}$-modules generated by the vectors
    \[
    |0\rangle=1+\mc{C}W^-\qquad\text{and}\qquad\langle 0|=1+W^+\mc{C},
    \]
    respectively. 
\end{lemma}
The representation space $\mc{F}$ is called the {\em fermionic Fock space} (of type A) over $\Bbbk$. We sometimes will indicate a specific choice of $\Bbbk$ by using the index notation $\mc{F}_\Bbbk$ instead.

In order to match with the combinatorics arising from the exactly solvable lattice models it is convenient to also consider the following alternative description of the fermionic Fock space. 

\begin{remark}\rm
There is a well-known formulation of the fermionic Fock space as exterior product which is particularly convenient when viewing it as $GL(\infty)$-module; see e.g. \cite[Lecture 5, Remark 5.1]{kac2013bombay}. Set $M=\bigoplus_{i\in\Z}\Bbbk\e_i$ to be the free $\Bbbk$-module on $\Z$, where each integer $i\in\Z$ is identified with a basis vector $e_i$, and denote by $M^*=\bigoplus_{i\in\Z}\Bbbk\e^i$ its restricted dual space with $\e^{i}(\e_j)=\delta_{ij}$. Define $\bigwedge^{\frac{\infty}{2}}M=\bigoplus_{c\in\Z}\bigwedge^{\frac{\infty}{2},c}M$ where $\bigwedge^{\frac{\infty}{2},c}M$ is the linear span of (formal) semi-infinite wedge products of the form
\begin{equation}\label{Abasis}
\ket{\lambda,c}=\e_{i_c}\wedge \e_{i_{c-1}}\wedge \e_{i_{c-2}}\wedge\cdots, 
\end{equation}
where $i_n>i_{n-1}$ for $c\ge n$ and $i_m=m$ for $m\ll0$.
Here $\lambda\in\sP$ is the partition given by $\lambda_1=i_{c}-c\ge \lambda_2=i_{c-1}-c+1\ge\lambda_3=i_{c-2}-c+2\ge \ldots$ and $\lambda_k=i_{c-k+1}-c+k-1=0$ for $k\gg 0$. There exists a $\mc{C}$-module isomorphism $\mc{F} \overset{\sim}{\to}\bigwedge^{\frac{\infty}{2}}M$ that is uniquely fixed by mapping the cyclic vector $\ket{0}\mapsto \ket{\emptyset,0}=\e_0\wedge \e_{-1}\wedge\cdots$ and defining the $\mc{C}$-action on $\bigwedge^{\frac{\infty}{2}}M$ via
\begin{equation}
    \psi^+_iu=\e_i\wedge u\qquad\text{and}\qquad 
    \psi^-_i(\e_{j_0}\wedge \e_{j_1}\wedge\cdots)=\sum_{k\ge 0} (-1)^k \e^i(\e_{j_k})\; \e_{j_0}\wedge\cdots\wedge\e_{j_{k-1}}\wedge\e_{j_{k+1}}\cdots
\end{equation}
where $u\in \bigwedge^{\frac{\infty}{2}}M$. Using this isomorphism we shall henceforth identify both vector spaces, in particular, we denote by $\mc{F}^{(c)}$ the inverse image of $\bigwedge^{\frac{\infty}{2},c}M$, called the {\em fermionic Fock space of charge $c$}. We also introduce a bilinear form $\langle\bullet|\bullet\rangle:\mc{F}\otimes\mc{F}\to\Bbbk$ via
\begin{equation}\label{HallF}
\langle\lambda,c|\mu,c'\rangle=\delta_{\lambda\mu}\delta_{cc'},\qquad\forall\lambda,\mu\in\sP,\; c,c'\in\Z\,.
\end{equation}
If we identify a Maya diagram with its partition $\lambda$ then this bilinear form corresponds to \eqref{typeAbracket} when mapping simple modules $X_\lambda$ to the basis \eqref{Abasis}. We recover the Hall inner product \eqref{Hall2p} under the boson-fermion correspondence provided we set $\Bbbk=\Q$.
\end{remark}

We continue to consider for the moment $\Bbbk=\Q$. Then there is a well-known action of the Heisenberg algebra $\mf{H}_A$ on $\mc{F}_\Q$ which we recall next; see e.g. \cite{jimbo1983solitons,kac2013bombay}. For $n\in\Z$ define the operators
\begin{equation}\label{HA}
H^A_n=\left\{
\begin{array}{ll}
\sum_{i\in\Z}\psi^+_i\psi^-_{i+n}\;,&n\neq 0\\
\sum_{i>0}\psi_i^+\psi_i^--\sum_{i\le 0}\psi_i^-\psi_i^+\;,& n=0
\end{array}
\right.\quad.
\end{equation}
Despite the infinite sum, one verifies that when acting on a basis vector $\ket{\lambda,c}$ only a finite number of terms act non-trivially and, hence, that the $H^A_n$ are well-defined elements in $\End(\mc{F}_\Q)$. The following statement is well-known and can for instance be found in \cite{jimbo1983solitons,kac2013bombay}.

\begin{theorem}
(i) The operators $H^A_n$ define a left $\mf{H}_A$-action on $\mc{F}_\Q$, i.e. we have that
\[[H^A_m,H^A_n]=m\,\delta_{m+n,0}\,\op{id}_{\mc{F}^{(c)}_\Q}\;.\]
This action is reducible, i.e. we have $\mc{F}_\Q=\bigoplus_{c\in\Z}\mc{F}_\Q^{(c)}$ with each charge sector $\mc{F}^{(c)}_\Q$ being an irreducible $\mf{H}_A$-module and $\ket{\emptyset,c}\in\mc{F}_\Q^{(c)}$ being a highest weight vector, i.e. $H^A_n\ket{\emptyset,c}=0$ for all $n>0$ and $H_0^A\ket{\lambda,c}=c\ket{\lambda,c}$ for all $\lambda$.\medskip

\noindent(ii) Let $\Z\alpha$ be the one-dimensional root lattice with $(\alpha|\alpha)=1$ and set $H^A(p)=\sum_{n>0}H^A_n p_n/n$. Then the map 
\begin{equation}\label{sigmaA}
\sigma_A:\mc{F}_\Q\to\bigoplus_{c\in\Z}e^{c\alpha}\otimes\Lambda_\Q,\qquad\ket{\lambda,c}\mapsto e^{c\alpha}\otimes\bra{0,c}e^{H^A(p)}\ket{\lambda,c}=e^{c\alpha}\otimes s_\lambda,
\end{equation}
where $s_\lambda$ is the Schur function and the $e^{c\alpha}$ generate the group algebra $\Q[\Z\alpha]$, is an $\mf{H}_A$-module isomorphism.
\end{theorem}

In the next section we will be working over $\Bbbk=\Z$ instead and state an analogue of the above module isomorphism for the integral Heisenberg algebra $\h_\Z$ using the asymmetric six-vertex model.

\subsection{The asymmetric six-vertex model on the infinite lattice}
In order to make connection with the integral combinatorics of the asymmetric six and five-vertex models, we now work again over a commutative associative and unital ring $\Bbbk$. We shall encode the basis vectors \eqref{Abasis} in terms of Maya diagrams interpreting the latter as elements in an `infinite spin-chain' or tensor product. 

{\em Maya diagrams} are (doubly) infinite binary strings $\m:\Z\to\{0,1\}$ with the condition that $\m_i=0$ for $i\gg1$ and $\m_i=1$ for $i\ll 1$. It is customary to represent Maya diagrams as an infinite sequence of white and black go-stones, where the 1-letters in $\m$ are the black go-stones. Given a basis vector $\ket{\lambda,c}=\e_{i_c}\wedge \e_{i_{c-1}}\wedge\cdots$ of the form \eqref{Abasis}
we associate to it the unique Maya diagram
\begin{equation}\label{Maya}
    \m_i(\lambda,c)=\left\{\begin{array}{cc}
         1, &  \text{if } i=i_k \text{ for } k=c,c-1,\ldots\\
         0, & \text{else}
    \end{array}\right.
\end{equation}
One easily verifies that this defines a bijection between pairs $(\lambda,c)$ and Maya diagrams and we shall henceforth identify a `partition of charge $c$' $(\lambda,c)$ with its corresponding Maya diagram and vice versa. 

In particular, the Maya diagrams of fixed charge $c\in\Z$ are in bijection with Young diagrams by using Dyck paths: for each black go-stone we draw a downward segment and for each white go-stone an upward segment of the Dyck path. This results in the shape of a Young diagram where each box in the diagonal has content $c$, while the boxes with content $\neq c$ are located over the respective go-stones with a $01$-string corresponding to an outward corner and a $10$-string to an inward corner. As usual we shall identify each Young diagram with a partition $\lambda$; see Figure \ref{fig:BFcorrespondence} for an example of this bijection.

The charge $c$ can be obtained directly from the infinite binary string: if $r$ is the number of $i\ge 1$ such that $m_i=1$ and $s$ is the number of $i\le 0$ such that $m_i=0$, then $c=r-s$. It is the eigenvalue of the operator $H_0^A$ defined in \eqref{HA} when acting on a Maya diagram.

We now extend the definition of the six-vertex transfer matrix, the $A$-operator, from the finite to the infinite lattice using the following intuitive picture: each Maya diagram differs from the cyclic vector $\ket{0}=\ket{\emptyset,0}$, i.e. the diagram with all white go-stones located at the positive integers, in only a finite interval $I\subset\Z$. On this finite interval $I$ the definition of the $A$-operator coincides with the one for the finite lattice while outside this interval we use fixed vertex configurations as follows: 
\begin{equation}\label{Abc}
    \vertical\qquad\text{for } i\ll 1\qquad\text{and}\qquad\emptyvertex\qquad\text{for } i\gg 1\;,
\end{equation}
where $i$ refers to the column number of the infinite lattice $\Z$ in which the vertices occur. Note that for the choice of Boltzmann weights \eqref{omegaweights} both vertices have weight 1.

\begin{remark}\rm
The intuitive picture of the infinite-lattice limit can be made precise using the language of inductive or co-limits. Recall that we defined for any $n\in\N$ the Yang-Baxter algebra $\op{YB}_n$ as a subalgebra of $\End V^{\otimes n}$ where $V=\Bbbk v_\circ\oplus\Bbbk v_\bullet\cong\Bbbk^2$. Consider the category of $\Bbbk$-modules. The latter is known to be co-complete, so co-limits do exist. In this category consider the direct system $(V^{\otimes n},\jmath_n)_{n\in 2\N}$ where
\[
\jmath_n:V^{\otimes n}\to V^{\otimes(n+2)},\qquad
w\mapsto v_\bullet\otimes w\otimes v_\circ\;.
\]
Obviously, these maps are monomorphisms and the direct system is injective. We denote by $V^{\infty}$ its co-limit. We claim that as a $\Bbbk$-module $V^{\infty}\cong\mc{F}$, where we identify an element $\m\in V^{\otimes\infty}$ in the obvious manner with a Maya diagram, a sequence of black and white go-stones which stabilises at $\pm\infty$ as described above. This Maya diagram corresponds to a unique charged partition and is sent to the basis vector $\ket{\lambda,c}\in\mc{F}$. One can show, because of the boundary conditions \eqref{Abc}, that the action of the $A$-operator extends to the co-limit. Namely, consider $A(a,b)\in\End\mc{F}[\![a,b]\!]$ as a formal power series in $a$ and $b$, both of degree one, where $\mc{F}[\![a,b]\!]=\mc{F}\otimes_\Bbbk\Bbbk[\![a,b]\!]$. Let $A_r\in\End\mc{F}$ be the coefficient of degree $r$. For two partitions $\lambda$ and $\mu$, arbitrary but fixed, define the matrix element $\bra{\lambda,c}A_r\ket{\mu,c}$ in terms of the matrix element of the $A$-operator for the finite lattice of length $n\gg\lambda_1$ by using the natural embedding $V^{\otimes n}\hookrightarrow V^{\infty}$ and set $\bra{\lambda,c}A_r\ket{\mu,c'}=0$ if $c\neq c'$.
\end{remark}

Let $c\in\Z$ be arbitrary but fixed. Define $A(a,b):\mc{F}^{(c)}\to\mc{F}^{(c)}$ to be the operator whose matrix element $\langle\lambda,c|A(a,b)|\mu,c\rangle$ are given by summing up the weights of all possible six-vertex row configurations subject to the boundary conditions \eqref{Abc} and where the values of the top vertical edges of each vertex are given by the Maya diagram $\m(\mu,c)$ and the ones for the bottom vertical edges by $\m(\lambda,c)$.

The first part of the following lemma generalises the formulae for the transfer matrices of the osculating and vicious walker models found in \cite{Korff-vicious-osculating} from the periodic to the infinite lattice.
\begin{lemma}\label{lem:Aoperators}
(i)  We have the following operator identity $A(a,b)=A(a,0)A(0,b)$, where
    \begin{equation}\label{5vAa}
        A(a,0)=\sum_{r\ge 0}a^rA^>_r,\qquad	A^>_r = \sum_{i_1 < \cdots < i_r}E_{i_1} \cdots E_{i_r}    
        \end{equation}
    and
     \begin{equation}\label{5vAb}
        A(0,b)=\sum_{r\ge 0}b^rA^<_r,\qquad	A^<_r = \sum_{i_1 < \cdots < i_r}E_{i_r} \cdots E_{i_1}
    \end{equation}
    with $ E_i = \psi^+_{i+1}\psi^-_{i} $. Here we interpret $A(a,0)$ and $A(0,b)$ as formal power series in $a$ and $b$, respectively, whose coefficients $A_r^>$ and $A^<_r$ are well-defined elements in $\End\mc{F}^{(c)}$.
\medskip

\noindent (ii) Consider the obvious extension of the operators $E_{ij}(a,b)$ defined in \eqref{Eij} from the finite to the infinite lattice. Then
\begin{equation}
A(a,b)= 1+\sum_{r\ge 1}\;\sum_{ i_1<j_1<\ldots<i_r<j_r}E_{i_1j_1}(a,b)\cdots E_{i_rj_r}(a,b) \label{Aopinf}\;.
\end{equation}
Since each $E_{ij}(a,b)$ maps a Maya diagram to a Maya diagram (only the go-stones at positions $i$ and $j$ are changed) or zero, the operator is well-defined and preserves the charge.
\end{lemma}

As in the case of the finite chain, the expression for the A-operator drastically simplifies if $a=b$: given a Maya diagram $\m$ define for $i\in\Z$ operators $\sigma^\pm_i:\mc{F}^{(c)}\to\mc{F}^{(c\pm 1)}$ via setting $\sigma^\pm_i\m=0$ unless $\m_i=0$ for $\sigma^+_i$ or $\m_i=1$ for $\sigma^-_i$ and in either case we then swap the colour of the go-stone at position $i$, i.e. $(\sigma^\pm_i\m)_i=1-\m_i$ and $(\sigma^\pm_i\m)_j=\m_j$ for $j\neq i$. 
\begin{lemma}
The operators $\sigma^\pm_i$ with $i\in\Z$ satisfy the defining relations \eqref{hcbosons} for hard-core bosons and for $a=b=x$ we have
\begin{equation}\label{A2hcbosons}
    A(x)=1+\sum_{r\ge 1}2^r\sum_{i_1<j_1<\ldots<i_r<j_r}x^{j_1-i_1+\cdots+j_r-i_r}\sigma^-_{i_1}\sigma^+_{j_1}\cdots\sigma^-_{i_r}\sigma^+_{j_r}\;.
\end{equation}
\end{lemma}

One may also take the first part of Lemma \ref{lem:Aoperators} to give an alternative definition of $A(a,b)=A(a,0)A(0,b)$ or for $a=b=x$ of $A(x)$; compare with \eqref{AB6to5} and Lemma \ref{lem:hcbosons}. Finally, the hard-core boson expression \eqref{A2hcbosons} matches the description of the transfer matrix for Hall-Littlewood functions from \cite{korff21} when $t=-1$.

\begin{remark}\rm 
(i) The graphical calculus of the six-vertex model provides a significant computational simplification over the splitting of the operator into two five-vertex models which do have explicit expressions in terms of the Clifford algebra.

(ii) The other important observation from the above lemma is that it makes explicit that the $A$-operator preserves the charge of a Maya diagram. This is particularly important if we extend the combinatorial description in terms of Young diagrams from the finite to the infinite lattice.

(iii) Expressing the transfer matrices $A(a,b)$ and their specialisations for $a=0$ or $b=0$ in terms of the Heisenberg operators \eqref{HA} would involve the exponential map and require working over the rationals. The result would be unwieldy sums which are computationally much harder to deal with.
\end{remark}

\begin{figure} 
\[\begin{array}{c@{\hspace{30pt}}c}
\scalebox{0.5}{
\begin{tikzpicture}
  
  \draw (0,0)--(6,6);
  \draw (-1,1)--(4,6);
  \draw (-2,2)--(2,6);
  \draw (-3,3)--(0,6);
  \draw (-4,4)--(-1,7);
  \draw (-5,5)--(-3,7);
  \draw (0,0)--(-6,6);
  \draw (1,1)--(-4,6);
  \draw (2,2)--(-3,7);
  \draw (3,3)--(-1,7);
  \draw (4,4)--(2,6);
  \draw (5,5)--(4,6);
  
  \draw[red, line width=0.5mm] (-4,4)--(-6,6);
  \draw[red, line width=0.5mm] (-3,5)--(-4,6);
  \draw[red, line width=0.5mm] (-1,5)--(-3,7);
  \draw[red, line width=0.5mm] (1,5)--(-1,7);
  \draw[red, line width=0.5mm] (4,4)--(2,6);
  \draw[red, line width=0.5mm] (5,5)--(4,6);
  \draw[red, line width=0.5mm] (-5,5)--(-3,7);
  \draw[red, line width=0.5mm] (-4,4)--(-1,7);
  \draw[red, line width=0.5mm] (-1,5)--(0,6);
  \draw[red, line width=0.5mm] (1,5)--(2,6);
  \draw[red, line width=0.5mm] (3,5)--(4,6);
  \draw[red, line width=0.5mm] (4,4)--(6,6);
  
  \fill[red, opacity=0.3, rotate around={45:(-4,4)}] (-4,4) rectangle (-4+1.41421,4+1.41421);
  \fill[red, opacity=0.3, rotate around={45:(-3,5)}] (-3,5) rectangle (-3+1.41421,5+1.41421);
  \fill[red, opacity=0.3, rotate around={45:(-1,5)}] (-1,5) rectangle (-1+1.41421,5+1.41421);
  \fill[red, opacity=0.3, rotate around={45:(4,4)}] (4,4) rectangle (4+1.41421,4+1.41421);

  \draw[fill=black] (-6,6) circle (.15);
  \draw[fill=black] (-5,5) circle (.15); 
  \draw[fill=black] (-4,4) circle (.15);
  \draw[fill=white] (-3,5) circle (.15);
  \draw[fill=white] (-2,6) circle (.15);
  \draw[fill=black] (-1,5) circle (.15);  
  \draw[fill=white] (0,6) circle (.15);
  \draw[fill=black] (1,5) circle (.15);
  \draw[fill=white] (2,6) circle (.15);
  \draw[fill=black] (3,5) circle (.15);
  \draw[fill=black] (4,4) circle (.15);
  \draw[fill=white] (5,5) circle (.15);
  \draw[fill=white] (6,6) circle (.15);

  \draw[fill=red] (-6,6) circle (.15);
  \draw[fill=red] (-5,5) circle (.15);
  \draw[fill=white] (-4,6) circle (.15);
  \draw[fill=red, fill opacity=0.3] (-4,6) circle (.15);
  \draw[fill=white] (-3,7) circle (.15);
  \draw[fill=red, fill opacity=0.3] (-3,7) circle (.15);
  \draw[fill=red] (-2,6) circle (.15);
  \draw[fill=white] (-1,7) circle (.15);
  \draw[fill=red, fill opacity=0.3] (-1,7) circle (.15);  
  \draw[fill=red] (0,6) circle (.15);
  \draw[fill=red] (1,5) circle (.15);
  \draw[fill=white] (2,6) circle (.15);
  \draw[fill=red, fill opacity=0.3] (2,6) circle (.15);
  \draw[fill=red] (3,5) circle (.15);
  \draw[fill=white] (4,6) circle (.15);
  \draw[fill=red, fill opacity=0.3] (4,6) circle (.15);
  \draw[fill=red] (5,5) circle (.15);
  \draw[fill=white] (6,6) circle (.15);
  \draw[fill=red, fill opacity=0.3] (6,6) circle (.15);

  \draw (-6,0)--(6,0);
  \draw (-6,-2)--(6,-2);

  \draw[red, line width=0.5mm] (-6,0)--(-6,-2);
  \draw[red, line width=0.5mm] (-5,0)--(-5,-2);
  \draw[red, line width=0.5mm] (-4,0)--(-4,-1)--(-2,-1)--(-2,-2);
  \draw[red, line width=0.5mm] (-1,0)--(-1,-1)--(0,-1)--(0,-2);
  \draw[red, line width=0.5mm] (1,0)--(1,-2);
  \draw[red, line width=0.5mm] (3,0)--(3,-2);
  \draw[red, line width=0.5mm] (4,0)--(4,-1)--(5,-1)--(5,-2);

  \draw[fill=black] (-6,0) circle (.15);
  \draw[fill=black] (-5,0) circle (.15);
  \draw[fill=black] (-4,0) circle (.15);
  \draw[fill=white] (-3,0) circle (.15);
  \draw[fill=white] (-2,0) circle (.15);
  \draw[fill=black] (-1,0) circle (.15);
  \draw[fill=white] (0,0) circle (.15);
  \draw[fill=black] (1,0) circle (.15);
  \draw[fill=white] (2,0) circle (.15);
  \draw[fill=black] (3,0) circle (.15);
  \draw[fill=black] (4,0) circle (.15);
  \draw[fill=white] (5,0) circle (.15);
  \draw[fill=white] (6,0) circle (.15);

  \draw[fill=red] (-6,-2) circle (.15);
  \draw[fill=red] (-5,-2) circle (.15);
  \draw[fill=white] (-4,-2) circle (.15);
  \draw[fill=red, fill opacity=0.3] (-4,-2) circle (.15);
  \draw[fill=white] (-3,-2) circle (.15);
  \draw[fill=red, fill opacity=0.3] (-3,-2) circle (.15);
  \draw[fill=red] (-2,-2) circle (.15);
  \draw[fill=white] (-1,-2) circle (.15);
  \draw[fill=red, fill opacity=0.3] (-1,-2) circle (.15);
  \draw[fill=red] (0,-2) circle (.15);
  \draw[fill=red] (1,-2) circle (.15);
  \draw[fill=white] (2,-2) circle (.15);
  \draw[fill=red, fill opacity=0.3] (2,-2) circle (.15);
  \draw[fill=red] (3,-2) circle (.15);
  \draw[fill=white] (4,-2) circle (.15);
  \draw[fill=red, fill opacity=0.3] (4,-2) circle (.15);
  \draw[fill=red] (5,-2) circle (.15);
  \draw[fill=white] (6,-2) circle (.15);
  \draw[fill=red, fill opacity=0.3] (6,-2) circle (.15);

  \node at (-4,0.5) {{\Large \textcolor{red}{$c-4$}}};
  \node at (0,0.5) {{\Large \textcolor{red}{$c$}}};
  
\end{tikzpicture}}
&
\scalebox{0.5}{
\begin{tikzpicture}
  
  \draw (0,0)--(6,6);
  \draw (-1,1)--(4,6);
  \draw (-2,2)--(3,7);
  \draw (-3,3)--(0,6);
  \draw (-4,4)--(-2,6);
  \draw (-5,5)--(-4,6);
  \draw (0,0)--(-6,6);
  \draw (1,1)--(-4,6);
  \draw (2,2)--(-2,6);
  \draw (3,3)--(-0,6);
  \draw (4,4)--(2,6);
  \draw (5,5)--(3,7);
  
  \draw[blue, line width=0.5mm] (-4,4)--(-6,6);
  \draw[blue, line width=0.5mm] (-3,5)--(-4,6);
  \draw[blue, line width=0.5mm] (-1,5)--(-2,6);
  \draw[blue, line width=0.5mm] (1,5)--(0,6);
  \draw[blue, line width=0.5mm] (4,4)--(2,6);
  \draw[blue, line width=0.5mm] (5,5)--(3,7);
  \draw[blue, line width=0.5mm] (-5,5)--(-4,6);
  \draw[blue, line width=0.5mm] (-4,4)--(-2,6);
  \draw[blue, line width=0.5mm] (-1,5)--(0,6);
  \draw[blue, line width=0.5mm] (1,5)--(3,7);
  \draw[blue, line width=0.5mm] (3,5)--(4,6);
  \draw[blue, line width=0.5mm] (4,4)--(6,6);
  
  \fill[blue, opacity=0.3, rotate around={45:(-4,4)}] (-4,4) rectangle (-4+1.41421,4+1.41421);
  \fill[blue, opacity=0.3, rotate around={45:(3,5)}] (3,5) rectangle (3+1.41421,5+1.41421);
  \fill[blue, opacity=0.3, rotate around={45:(4,4)}] (4,4) rectangle (4+1.41421,4+1.41421);

  \draw[fill=black] (-6,6) circle (.15);
  \draw[fill=black] (-5,5) circle (.15); 
  \draw[fill=black] (-4,4) circle (.15);
  \draw[fill=white] (-3,5) circle (.15);
  \draw[fill=white] (-2,6) circle (.15);
  \draw[fill=black] (-1,5) circle (.15);  
  \draw[fill=white] (0,6) circle (.15);
  \draw[fill=black] (1,5) circle (.15);
  \draw[fill=white] (2,6) circle (.15);
  \draw[fill=black] (3,5) circle (.15);
  \draw[fill=black] (4,4) circle (.15);
  \draw[fill=white] (5,5) circle (.15);
  \draw[fill=white] (6,6) circle (.15);

  \draw[fill=blue] (-6,6) circle (.15);
  \draw[fill=blue] (-5,5) circle (.15);
  \draw[fill=white] (-4,6) circle (.15);
  \draw[fill=blue, fill opacity=0.3] (-4,6) circle (.15);
  \draw[fill=blue] (-3,5) circle (.15);
  \draw[fill=white] (-2,6) circle (.15);
  \draw[fill=blue, fill opacity=0.3] (-2,6) circle (.15);
  \draw[fill=blue] (-1,5) circle (.15);  
  \draw[fill=white] (0,6) circle (.15);
  \draw[fill=blue, fill opacity=0.3] (0,6) circle (.15);
  \draw[fill=blue] (1,5) circle (.15);
  \draw[fill=white] (2,6) circle (.15);
  \draw[fill=blue, fill opacity=0.3] (2,6) circle (.15);
  \draw[fill=white] (3,7) circle (.15);
  \draw[fill=blue, fill opacity=0.3] (3,7) circle (.15);
  \draw[fill=blue] (4,6) circle (.15);
  \draw[fill=blue] (5,5) circle (.15);
  \draw[fill=white] (6,6) circle (.15);
  \draw[fill=blue, fill opacity=0.3] (6,6) circle (.15);

  \draw (-6,0)--(6,0);
  \draw (-6,-2)--(6,-2);

  \draw[blue, line width=0.5mm] (-6,0)--(-6,-2);
  \draw[blue, line width=0.5mm] (-5,0)--(-5,-2);
  \draw[blue, line width=0.5mm] (-4,0)--(-4,-1)--(-3,-1)--(-3,-2);
  \draw[blue, line width=0.5mm] (-1,0)--(-1,-2);
  \draw[blue, line width=0.5mm] (1,0)--(1,-2);
  \draw[blue, line width=0.5mm] (3,0)--(3,-1)--(4,-1)--(4,-2);
  \draw[blue, line width=0.5mm] (4,0)--(4,-1)--(5,-1)--(5,-2);

  \draw[fill=black] (-6,0) circle (.15);
  \draw[fill=black] (-5,0) circle (.15);
  \draw[fill=black] (-4,0) circle (.15);
  \draw[fill=white] (-3,0) circle (.15);
  \draw[fill=white] (-2,0) circle (.15);
  \draw[fill=black] (-1,0) circle (.15);
  \draw[fill=white] (0,0) circle (.15);
  \draw[fill=black] (1,0) circle (.15);
  \draw[fill=white] (2,0) circle (.15);
  \draw[fill=black] (3,0) circle (.15);
  \draw[fill=black] (4,0) circle (.15);
  \draw[fill=white] (5,0) circle (.15);
  \draw[fill=white] (6,0) circle (.15);

  \draw[fill=blue] (-6,-2) circle (.15);
  \draw[fill=blue] (-5,-2) circle (.15);
  \draw[fill=white] (-4,-2) circle (.15);
  \draw[fill=blue, fill opacity=0.3] (-4,-2) circle (.15);
  \draw[fill=blue] (-3,-2) circle (.15);
  \draw[fill=white] (-2,-2) circle (.15);
  \draw[fill=blue, fill opacity=0.3] (-2,-2) circle (.15);
  \draw[fill=blue] (-1,-2) circle (.15);
  \draw[fill=white] (0,-2) circle (.15);
  \draw[fill=blue, fill opacity=0.3] (0,-2) circle (.15);
  \draw[fill=blue] (1,-2) circle (.15);
  \draw[fill=white] (2,-2) circle (.15);
  \draw[fill=blue, fill opacity=0.3] (2,-2) circle (.15);
  \draw[fill=white] (3,-2) circle (.15);
  \draw[fill=blue, fill opacity=0.3] (3,-2) circle (.15);
  \draw[fill=blue] (4,-2) circle (.15);
  \draw[fill=blue] (5,-2) circle (.15);
  \draw[fill=white] (6,-2) circle (.15);
  \draw[fill=blue, fill opacity=0.3] (6,-2) circle (.15);

  \node at (-4,0.5) {{\Large \textcolor{blue}{$c-4$}}};
  \node at (0,0.5) {{\Large \textcolor{blue}{$c$}}};
  
\end{tikzpicture}}
\end{array}\]
\caption{Examples of lattice row configurations for the A-operator of the two five-vertex models. Left: vicious; right: osculating.}
\label{fig:5vConfigurations}
\end{figure}
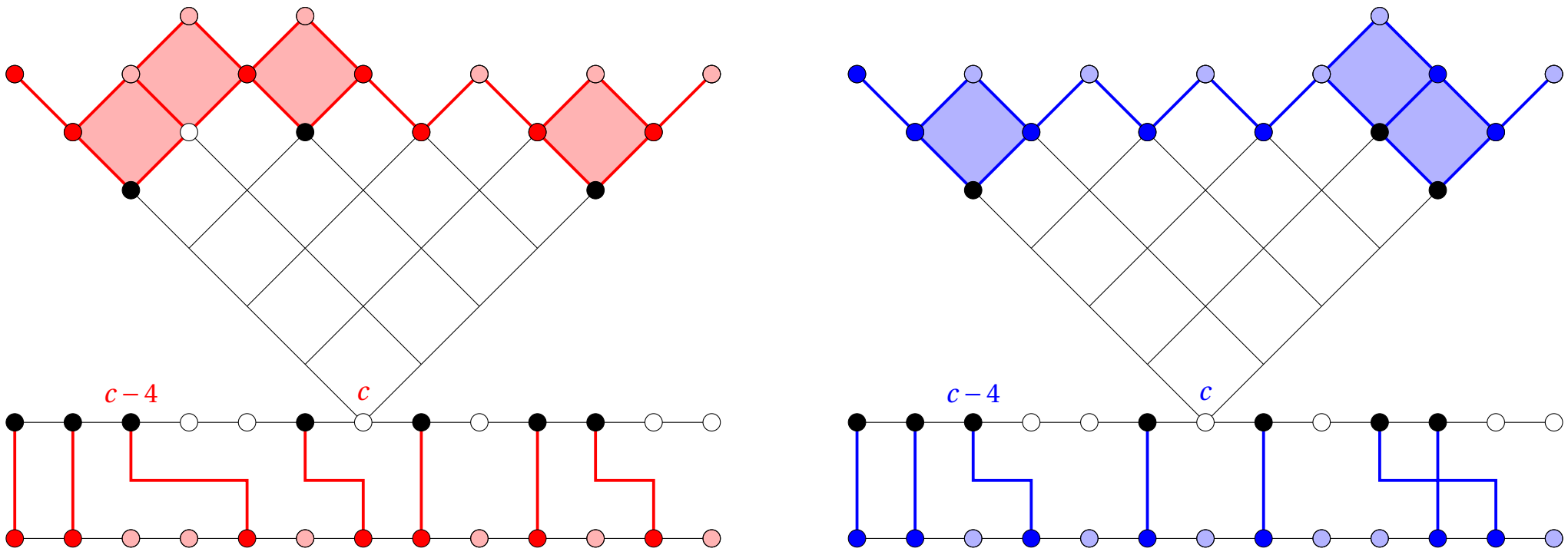

\begin{lemma}
    We have the following combinatorial action of the six-vertex $A$-operator with Boltzmann weights \eqref{omegaweights} in terms of (charged) Young diagrams,
    \begin{equation}\label{bfA}
        A(a,b)|\mu,c\rangle=\sum_{\lambda}(a+b)^{\#\lambda/\mu}\prod_{s\in\lambda/\mu}a^{\wid(s)-1}b^{\het(s)-1}\;|\lambda,c\rangle
    \end{equation}
    where the sum is over all (nonstrict) partitions $\lambda$ such that the skew diagram $\lambda/\mu$ is a disjoint union of connected border strips. Again, we interpret the $A$-operator as a formal power series in $a,b$ with coefficients in $\End\mc{F}^{(c)}$.
\end{lemma}

N.B. in contrast to Lemma \ref{lem:AandB} we here deal with non-strict partitions because of the nature of the bijection between (doubly) infinite Maya diagrams, Dyck paths and Young diagrams. Below we will consider half-infinite Maya diagrams in which case we obtain strict partitions.

\begin{proof}
The action is a direct consequence of our earlier result for the finite lattice, Lemma \ref{lem:AandB} (i), and the imposed boundary conditions \eqref{Abc} on the infinite lattice. The latter ensure that for $\lambda,\mu$ arbitrary but fixed there always exists $n=n(\lambda,\mu)\gg 1$ such that the matrix element $\bra{\lambda,c}A(a,b)\ket{\mu,c}$ coincides with the matrix element of the $A$-operator for the finite lattice of size $n$.
\end{proof}

As already commented on in the definitions \eqref{5vAa}, \eqref{5vAb}, \eqref{bfA} of the $A$-operators on the infinite lattice, we now treat the quantities $a,b$ entering the Boltzmann weights \ref{omegaweights} as commuting indeterminates. That is, we choose as base ring
$$\Bbbk=\Z[a_1,a_2,\ldots,b_1,b_2,\ldots]$$ 
with the $a_i$ and $b_i$ being sets of mutually pairwise commuting indeterminates, where $i\in\N$ is the row index of our lattice model, and  make the following choice of Boltzmann weights in lattice row $i$,
\begin{equation}\label{susyBoltzmann}
    \underset{1}{\emptyvertex}\qquad\underset{b_i}{\fullvertex}\qquad
    \underset{1}{\vertical}\qquad\underset{a_i}{\horizontal}\qquad
    \underset{a_i+b_i}{\turndown}\qquad\underset{1}{\turnup}
    \end{equation}
where (as before) all remaining vertex configurations that are not shown have weight zero. N.B. this choice of weights still means that we are at the free fermion point of the six-vertex model. Denote the corresponding $A$-operator in lattice row $i$, the row-to-row transfer matrix for the infinite lattice, by $A(a_i,b_i)$.

Similarly, we introduce the $A^\perp$-operator as the infinite lattice version of the operator from Lemma \ref{perplemma} with Boltzmann weights \eqref{Rperp} and the same boundary conditions \eqref{Abc} at $\pm \infty$.
\begin{proposition}
    The partition function of the six-vertex model for the infinite lattice with weights \eqref{susyBoltzmann} and boundary conditions \eqref{Abc} at $\pm\infty$ is given by the supersymmetric skew Schur function,
    \begin{equation}\label{ZA}
        \langle\lambda,c'|\prod_{i>0}A(a_i,b_i)|\mu,c\rangle=\delta_{cc'}s_{\lambda/\mu}(a|b)\;.
    \end{equation}
Moreover, $A^\perp(a,b)$ is the adjoint of $A(a,b)$ with respect to the inner product \eqref{HallF}.
\end{proposition}

\begin{remark}\rm
    As already commented on in the introduction the case of the six-vertex model at the free fermion point has attracted a lot of attention and recently there have been several works relating it to Schur functions, their supersymmetric counterparts and generalisations thereof; see e.g. \cite{brubaker2011schur,aggarwal2023free,naprienko2024free}. 
    
    The formula \eqref{ZA} is a special case of these more general results. However, the latter works proceed either by Wick's Theorem, branching arguments or the Lindstr\"om-Gessel-Viennot formula for non-intersecting lattice paths leading to determinant formulae. Our proof is combinatorial in nature based on explicit bijections between lattice configurations and tableaux drawing on the earlier results in \cite{korff21}.
\end{remark}

\begin{proof}
By definition of the $A$-operator, it follows that it preserves the charge. Thus, the matrix elements must vanish if $c\neq c'$ and we only need to discuss the case $c=c'$. Let $c$ be arbitrary but fixed and $\mu\subset\lambda$. It follows from \eqref{bfA} that each lattice row adds a disjoint union of border strips. Hence, the matrix element can be written as 
\[
\langle\lambda,c|\prod_{i>0}A(a_i,b_i)|\mu,c\rangle=\sum_{T}\;\Wt'(T)\;,
\]
where the sum runs over all {\em non-shifted} marked tableaux of skew shape $\lambda/\mu$. The assertion now follows from the known tableau-formula for supersymmetric Schur functions; see \cite[I.5]{Macdonald:symmetric} and references therein.

To prove that $A^\perp$ is the adjoint of $A$, we can follow a similar line of argument as before. First we note that by the choice of weights \eqref{Rperp} it follows that $A^\perp$ also preserves the charge sector. For each arbitrary but fixed choice of $\lambda,\mu$ a valid lattice configuration will be identical with a lattice configuration of a sufficiently large but finite lattice where $A^\perp$ removes a disjoint union of border strips according to Lemma \ref{perplemma}.
\end{proof}

\begin{remark}\label{rmk:dualSchur}\rm
    (i) When specialising $a_i=b_i=x_i$ for all $i\in\N$ we recover the image  $\pi(s_{\lambda/\mu}(x))=S_{\lambda/\mu}(x)$ under the epimorphism $\Lambda\twoheadrightarrow\Gamma$ from \eqref{BFcd}. The latter can also be defined explicitly as the determinant \cite[III.8,Ex.7]{Macdonald:symmetric}
    \[
    S_{\lambda/\mu}(x):=s_{\lambda/\mu}(x|x)=\det(q_{\lambda_i-\mu_i-i+j}(x))_{i,j},\qquad q_n(x)=Q_{(n)}(x)\;.
    \]
    Our presentation gives the combinatorial definition in terms of marked tableaux. 
    
    (ii) The representation theoretic significance of $S_\mu=\pi(s_\mu)$ has been worked out by Stembridge \cite[Section 9]{Stembridge89}: the coefficients $g_{\lambda\mu}\in\N$ in the expansion
    \[
    S_{\mu}=\sum_{\lambda}g_{\lambda\mu}Q_\lambda
    \]
    count the multiplicities of an irreducible spin character $\varphi^\lambda$ in the (inner or Kronecker) product $\varphi^n\chi^\mu$, where $\chi^\mu$ is an irreducible character of the symmetric group $S_n$ with $\lambda,\mu\vdash n$.
\end{remark}


\subsection{The six-vertex model and the boson-fermion correspondence over the integers}

Recall the definition \eqref{sigmaA} of the boson-fermion correspondence $\sigma_A:\mc{F}_\Q\to\bigoplus_{m\in\Z}e^{m\alpha}\otimes\Lambda_\Q$ and denote by $\sigma_A^{(c)}=\sigma_A|\mc{F}^{(c)}$ its restriction to the subspace of charge $c\in\Z$. 

Using the integral combinatorics of the asymmetric six-vertex model, we now state the analogue of the correspondence \eqref{sigmaA} for $\Bbbk=\Z$. To this end we recall that the Schur functions form a $\Z$-basis of $\Lambda_\Bbbk$ and, hence, the map $\sigma^{(c)}_A:\ket{\lambda,c}\mapsto e^{c\alpha}\otimes s_\lambda$ defines an isomorphism $\mc{F}^{(c)}_{\Bbbk}\to e^{c\alpha}\otimes\Lambda_\Bbbk$ of $\Bbbk$-modules. The main difference from  \eqref{sigmaA} is that we now regard this map as an isomorphism of $\h_A$-modules.
\begin{theorem}\label{thm:BFAint}
(i) The boson-fermion correspondence over the integers $\sigma_A:\mc{F}_\Z\to\bigoplus_{c\in\Z}e^{c\alpha}\otimes\Lambda$ is an isomorphism of $\Z$-modules and is given explicitly by
\begin{equation}\label{sigmaAZ}
    \ket{\lambda,c}\mapsto e^{c\alpha}\otimes\bra{\lambda,c}\prod_{i>0}A(x_i,0)\ket{\emptyset,c}=e^{c\alpha}\otimes s_\lambda(x)\;,
\end{equation}
where $A(x,0)$ is the five-vertex transfer matrix with Boltzmann weights \eqref{R1} on the infinite lattice; compare with \eqref{sigmaA}.\medskip

\noindent(ii) Moreover, the map from (i) is an isomorphism of $\h_A$-modules: we have the following identities for the five-vertex $A$-operators \eqref{5vAa}, \eqref{5vAb},
\begin{equation}\label{5vA2p}
\sigma_A^{(c)}\circ A(a,0)=H(a)\circ\sigma_A^{(c)}
\qquad\text{ and }\qquad
\sigma_A^{(c)}\circ A(0,b)=E(b)\circ\sigma_A^{(c)}\;.
\end{equation}
where $H(a)$ and $E(b)$ denote the half-vertex operators defined in the introduction; c.f. \eqref{H&Hperp}. The analogous identities hold for the adjoint operators $H^\perp$ and $E^\perp$ when using the respective five-vertex specialisation of the adjoint operator $A^\perp$ with Boltzmann weights \eqref{Rperp} instead. \medskip

\noindent (iii) For the six-vertex operator \eqref{bfA} with Boltzmann weights \eqref{susyBoltzmann} it then follows from (ii) that
\begin{equation}\label{6vA2p}
\sigma_A^{(c)}\circ A(a,b)=
H(a)E(b)\circ\sigma_A^{(c)}\;.
\end{equation}
In particular, the operator $A_{(r,s)}$ from the expansion \eqref{A2hooks} corresponds to multiplication by the hook Schur function $s_{(r+1,1^s)}$ in $\Lambda$.
\end{theorem}

\begin{proof}
Let us define $\sigma_A:\ket{\lambda,c}\mapsto e^{c\alpha}\otimes s_\lambda$. Since the Schur functions form a $\Z$-basis of $\Lambda$ this map clearly defines an isomorphism of $\Z$-modules. We postpone the proof of the identity in \eqref{sigmaAZ} until we have proven the second statement.

(ii) Specialising either $a=0$ or $b=0$ in \eqref{bfA} one easily finds that $A(a,0)$ adds horizontal strips, while $A(0,b)$ adds vertical strips to the Young diagram $\mu$ when acting on the basis vector $\ket{\mu,c}$. The length of the strips is determined by the power of respectively $a$ and $b$ when expanding the five-vertex $A$-operators as formal power series in these indeterminates. Under the boson-fermion correspondence $\ket{\mu,c}$ is then mapped to the Schur function $e^{c\alpha}\otimes s_\mu$ where the analogous actions of adding horizontal or vertical strips are the well-known Pieri rules describing the expansion of the products $s_{(r)}s_\mu$ and $s_{(1^r)}s_\mu$, respectively. The assertion then follows from the well-known identities \cite[Chapter I]{Macdonald:symmetric},
\[
H(a)=\prod_{i>0}\frac{1}{1- a x_i}
=\sum_{r\ge 0}a^rs_{(r)}\qquad\text{and}
\qquad E(b)=\prod_{i>0}(1+bx_i)
=\sum_{r\ge0}b^rs_{(1^r)}\;.
\]
Combining these results for the five-vertex $A$-operators, the result (iii) for the six-vertex operator then follows from the factorisation formula $A(a,b)=A(a,0)A(0,b)$ in \eqref{AB6to5} which extends from the finite to the infinite lattice, because due to the boundary conditions \eqref{Abc} every lattice configuration is `locally finite'.

(i) We now prove the identity in \eqref{sigmaAZ}. The latter is a direct consequence of the first equality in \eqref{5vA2p}. Namely, upon using the well-known Cauchy identity \cite[I.4, Eq (4.3)]{Macdonald:symmetric}
\[
\prod_{i>0}H(x_i)=\prod_{i,j>0}(1-x_iy_j)^{-1}=\sum_{\lambda}s_\lambda(x)s_\lambda(y)
\]
we have for any finite set of indeterminates $x_1,\ldots,x_n$ that $\bra{\lambda,c}\prod_{i=1}^nA(x_i,0)\ket{\emptyset,c}=s_\lambda(x_1,\ldots,x_n)$. But Schur polynomials are stable and, hence, the infinite product is well-defined in the projective limit. 
\end{proof}
As a direct consequence of the last result we now obtain Theorem \ref{thm:Aringiso} as a corollary. Namely, endow the fermionic Fock space $\mc{F}^{(c)}_A$ with a product by setting $\ket{\lambda}*\ket{\mu}=\mathbf{S}_\lambda\ket{\mu}$, where
    \begin{equation}\label{bigS}\mathbf{S}_\lambda=\det(A_{(\alpha_i|\beta_j)})_{1\le i,j\le \ell},\qquad \lambda=(\alpha_1,\ldots,\alpha_\ell|\beta_1,\ldots,\beta_\ell),
    \end{equation}
    and $A_{(r,s)}\in\End\mc{F}^{(c)}_A$ is the operator defined via the expansion \eqref{A2hooks}.
\begin{corollary}\label{cor:Aringiso}
    The pair $(\mc{F}_A^{(c)},*)$ is a  commutative associative unital graded ring isomorphic to $\mc{R}_A$, where the ring isomorphism $\op{ch}'_A:\cR_A\to\mc{F}_A^{(c)}$ is given by mapping simple modules $X_\lambda\in\cR_A$ to Maya diagrams, i.e.  $X_\lambda\mapsto\ket{\lambda,c}$ for all $\lambda\in\sP$. 
\end{corollary}

\begin{proof}
    The proof is immediate from Theorem \ref{thm:BFAint} (iii) and observing that the Giambelli formula holds for Schur functions (see e.g. \cite[Chapter I]{Macdonald:symmetric}), $s_\lambda=\det(s_{(\alpha_i|\beta_j)})$ for $\lambda=(\alpha|\beta)$. 
    
    Namely, by Theorem \ref{thm:BFAint} (iii) it follows that $\sigma_A^{(c)}$ maps $A_{(r,s)}\ket{\emptyset,c}=\ket{(r+1,1^s)}$ to the hook Schur function $s_{(r+1,1^s)}$. The latter generate $\Lambda$ (as a ring over $\Z$) and, therefore, by construction, $\sigma_A^{(c)}$ is a graded ring isomorphism. Since the characteristic map $\op{ch}_A:\cR_A\to\Lambda$ is also a graded ring isomorphism, we have that $\op{ch}'_A=(\sigma_A^{(c)})^{-1}\circ\op{ch}_A$ is a graded ring isomorphism as well; c.f. the diagram \eqref{BFcdA} and the left side of the diagram \eqref{BFcd}.
\end{proof}
\begin{example}\label{ex:LRrule}\rm
We demonstrate the computation of the product in $\mc{F}_A^{(0)}$ from the last corollary (c.f. Theorem \ref{thm:Aringiso} in the introduction) on a simple example. 
Let $\lambda = (2,1)$, which in Frobenius notation is $(1|1)$. Thus, the matrix appearing in \eqref{bigS} has just a single entry, $\mathbf{S}_{(2,1)}=A_{1,1}$, and, hence,
\[
\ket{\lambda}*\ket{\lambda} = A_{1,1}\ket{\lambda}\;.
\]
Applying the expansion~\eqref{A2hooks}, the coefficient of $ab(a+b)$ in the matrix element $\bra{\mu}A_{1,1}\ket{\lambda}$ for an arbitrary partition $\mu$ will give the Littlewood-Richardson coefficient $c_{\lambda,\lambda}^\mu$. In terms of the lattice model, the matrix element is a single-row partition function with $\lambda$ fixing the top boundary and $\mu$ the bottom boundary. This results in at most one admissible row configuration of vertices from \eqref{RQ}. For such a row configuration to exist, it must satisfy the following constraints (1) the skew diagram $\mu/\lambda$ must be a union of rim hooks and (2) we must have $|\mu|-|\lambda|=3$ in order for its weight to contribute to the coefficient of the term $ab(a+b)$. If both constraints are met, then the row configuration must contain exactly three vertices of the following types: $\turndown\;$, $\fullvertex\;$ or $\horizontal$. Furthermore, for the weight to be nonzero, we can have at most one $\fullvertex$ vertex and at most one $\horizontal$ vertex. Therefore, we end up with the possible row configurations depicted in Figure~\ref{fig:schur-product}. From their weights one can now easily extract the Littlewood-Richardson coefficients as follows, 
\[
c_{\lambda,\lambda}^\mu =
\begin{cases} 2, & \text{if the row  contains three $\turndown$ vertices.}\\
0, & \text{if the row contains $\leq 1$ vertices from $\left\{\turndown, \fullvertex\right\}$ or $\leq 1$ vertices from $\left\{\turndown, \horizontal\right\}$.}\\
1, & \text{otherwise}.\end{cases}
\]
We therefore obtain the Schur function expansion
\[
s_{(2,1)}^2 = s_{(4,2)}+ s_{(3,3)} +s_{(4,1,1)} +2s_{(3,2,1)}+ s_{(2,2,2)} +   s_{(3,1,1,1)}  + s_{(2,2,1,1)}.
\]
The latter result can be verified using one of the familiar combinatorial versions of the Littlewood-Richardson rule; see e.g. \cite{fulton1997young}.

\begin{figure} 
\[\begin{array}{c@{\hspace{30pt}}c}
\scalebox{0.5}{
\begin{tikzpicture}

  \draw (0,0)--(5,5);
  \draw (-1,1)--(1,3);
  \draw (-2,2)--(-1,3);
  \draw (0,0)--(-5,5);
  \draw (1,1)--(-1,3);
  \draw (2,2)--(1,3);
  
  \draw[red, line width=0.5mm] (-5,5)--(-3,3);
  \draw[red, line width=0.5mm] (-3,3)--(-2,4);
  \draw[red, line width=0.5mm] (-1,3)--(0,4);
  \draw[red, line width=0.5mm] (1,3)--(2,4);
  \draw[red, line width=0.5mm] (-1,3)--(-2,4);
  \draw[red, line width=0.5mm] (1,3)--(0,4);
  \draw[red, line width=0.5mm] (3,3)--(2,4);
  \draw[red, line width=0.5mm] (3,3)--(5,5);
  
  \fill[red, opacity=0.3, rotate around={45:(-2,2)}] (-2,2) rectangle (-2+1.41421,2+1.41421);
  \fill[red, opacity=0.3, rotate around={45:(0,2)}] (0,2) rectangle (0+1.41421,2+1.41421);
  \fill[red, opacity=0.3, rotate around={45:(2,2)}] (2,2) rectangle (2+1.41421,2+1.41421);

  \draw[fill=black] (-5,5) circle (.15); 
  \draw[fill=black] (-4,4) circle (.15);
  \draw[fill=black] (-3,3) circle (.15);
  \draw[fill=black] (-2,2) circle (.15);
  \draw[fill=white] (-1,3) circle (.15);  
  \draw[fill=black] (0,2) circle (.15);
  \draw[fill=white] (1,3) circle (.15);
  \draw[fill=black] (2,2) circle (.15);
  \draw[fill=white] (3,3) circle (.15);
  \draw[fill=white] (4,4) circle (.15);
  \draw[fill=white] (5,5) circle (.15);
  
  \draw[fill=red] (-5,5) circle (.15);
  \draw[fill=red] (-4,4) circle (.15);
  \draw[fill=red] (-3,3) circle (.15);
  \draw[fill=red, fill opacity=0.3] (-2,4) circle (.15);
  \draw[fill=red] (-1,3) circle (.15);
  \draw[fill=red, fill opacity=0.3] (0,4) circle (.15);
  \draw[fill=red] (1,3) circle (.15);
  \draw[fill=red, fill opacity=0.3] (2,4) circle (.15);
  \draw[fill=red] (3,3) circle (.15);
  \draw[fill=red, fill opacity=0.3] (4,4) circle (.15);
  \draw[fill=red, fill opacity=0.3] (5,5) circle (.15);

  \draw (-5,0)--(5,0);
  \draw (-5,-2)--(5,-2);
  
  \draw[red, line width=0.5mm] (-5,0)--(-5,-2);
  \draw[red, line width=0.5mm] (-4,0)--(-4,-2);
  \draw[red, line width=0.5mm] (-3,0)--(-3,-2);
  \draw[red, line width=0.5mm] (-2,0)--(-2,-1)--(-1,-1)--(-1,-2);
  \draw[red, line width=0.5mm] (0,0)--(0,-1)--(1,-1)--(1,-2);
  \draw[red, line width=0.5mm] (2,0)--(2,-1)--(3,-1)--(3,-2);
    
  \draw[fill=black] (-5,0) circle (.15);
  \draw[fill=black] (-4,0) circle (.15);
  \draw[fill=black] (-3,0) circle (.15);
  \draw[fill=black] (-2,0) circle (.15);
  \draw[fill=white] (-1,0) circle (.15);
  \draw[fill=black] (0,0) circle (.15);
  \draw[fill=white] (1,0) circle (.15);
  \draw[fill=black] (2,0) circle (.15);
  \draw[fill=white] (3,0) circle (.15);
  \draw[fill=white] (4,0) circle (.15);
  \draw[fill=white] (5,0) circle (.15);
  
  \draw[fill=red] (-5,-2) circle (.15);
  \draw[fill=red] (-4,-2) circle (.15);
  \draw[fill=red] (-3,-2) circle (.15);
  \draw[fill=red, fill opacity=0.3] (-2,-2) circle (.15);
  \draw[fill=red] (-1,-2) circle (.15);
  \draw[fill=red, fill opacity=0.3] (0,-2) circle (.15);
  \draw[fill=red] (1,-2) circle (.15);
  \draw[fill=red, fill opacity=0.3] (2,-2) circle (.15);
  \draw[fill=red] (3,-2) circle (.15);
  \draw[fill=red, fill opacity=0.3] (4,-2) circle (.15);
  \draw[fill=red, fill opacity=0.3] (5,-2) circle (.15);

  \node at (0,-3.5) {{\huge $c_{\lambda,\lambda}^{(3,2,1)} = 2$}};

\end{tikzpicture}}
&
\scalebox{0.5}{
\begin{tikzpicture}
  
  \draw (0,0)--(5,5);
  \draw (-1,1)--(1,3);
  \draw (-2,2)--(-1,3);
  \draw (0,0)--(-5,5);
  \draw (1,1)--(-1,3);
  \draw (2,2)--(1,3);
  
  \draw[red, line width=0.5mm] (-5,5)--(-2,2);
  \draw[red, line width=0.5mm] (-2,2)--(-1,3);
  \draw[red, line width=0.5mm] (-1,3)--(0,4);
  \draw[red, line width=0.5mm] (0,4)--(1,3);
  \draw[red, line width=0.5mm] (1,3)--(3,5);
  \draw[red, line width=0.5mm] (3,5)--(4,4);
  \draw[red, line width=0.5mm] (4,4)--(5,5);
  \draw[red, line width=0.5mm] (2,4)--(3,3);
  
  \fill[red, opacity=0.3, rotate around={45:(0,2)}] (0,2) rectangle (0+1.41421,2+1.41421);
  \fill[red, opacity=0.3, rotate around={45:(2,2)}] (2,2) rectangle (2+1.41421,2+1.41421);
  \fill[red, opacity=0.3, rotate around={45:(3,3)}] (3,3) rectangle (3+1.41421,3+1.41421);

  \draw[fill=black] (-5,5) circle (.15); 
  \draw[fill=black] (-4,4) circle (.15);
  \draw[fill=black] (-3,3) circle (.15);
  \draw[fill=black] (-2,2) circle (.15);
  \draw[fill=white] (-1,3) circle (.15);  
  \draw[fill=black] (0,2) circle (.15);
  \draw[fill=white] (1,3) circle (.15);
  \draw[fill=black] (2,2) circle (.15);
  \draw[fill=white] (3,3) circle (.15);
  \draw[fill=white] (4,4) circle (.15);
  \draw[fill=white] (5,5) circle (.15);
  
  \draw[fill=red] (-5,5) circle (.15);
  \draw[fill=red] (-4,4) circle (.15);
  \draw[fill=red] (-3,3) circle (.15);
  \draw[fill=red] (-2,2) circle (.15);
  \draw[fill=red] (-1,3) circle (.15);
  \draw[fill=red, fill opacity=0.3] (0,4) circle (.15);
  \draw[fill=red] (1,3) circle (.15);
  \draw[fill=red, fill opacity=0.3] (2,4) circle (.15);
  \draw[fill=red, fill opacity=0.3] (3,5) circle (.15);
  \draw[fill=red] (4,4) circle (.15);
  \draw[fill=red, fill opacity=0.3] (5,5) circle (.15);

  \draw (-5,0)--(5,0);
  \draw (-5,-2)--(5,-2);
  
  \draw[red, line width=0.5mm] (-5,0)--(-5,-2);
  \draw[red, line width=0.5mm] (-4,0)--(-4,-2);
  \draw[red, line width=0.5mm] (-3,0)--(-3,-2);
  \draw[red, line width=0.5mm] (-2,0)--(-2,-2);
  \draw[red, line width=0.5mm] (0,0)--(0,-1)--(1,-1)--(1,-2);
  \draw[red, line width=0.5mm] (2,0)--(2,-1)--(4,-1)--(4,-2);
    
  \draw[fill=black] (-5,0) circle (.15);
  \draw[fill=black] (-4,0) circle (.15);
  \draw[fill=black] (-3,0) circle (.15);
  \draw[fill=black] (-2,0) circle (.15);
  \draw[fill=white] (-1,0) circle (.15);
  \draw[fill=black] (0,0) circle (.15);
  \draw[fill=white] (1,0) circle (.15);
  \draw[fill=black] (2,0) circle (.15);
  \draw[fill=white] (3,0) circle (.15);
  \draw[fill=white] (4,0) circle (.15);
  \draw[fill=white] (5,0) circle (.15);
  
  \draw[fill=red] (-5,-2) circle (.15);
  \draw[fill=red] (-4,-2) circle (.15);
  \draw[fill=red] (-3,-2) circle (.15);
  \draw[fill=red] (-2,-2) circle (.15);
  \draw[fill=red, fill opacity=0.3] (-1,-2) circle (.15);
  \draw[fill=red, fill opacity=0.3] (0,-2) circle (.15);
  \draw[fill=red] (1,-2) circle (.15);
  \draw[fill=red, fill opacity=0.3] (2,-2) circle (.15);
  \draw[fill=red, fill opacity=0.3] (3,-2) circle (.15);
  \draw[fill=red] (4,-2) circle (.15);
  \draw[fill=red, fill opacity=0.3] (5,-2) circle (.15);

  \node at (0,-3.5) {{\huge $c_{\lambda,\lambda}^{(4,2)} = 1$}};

\end{tikzpicture}}
\\
\scalebox{0.5}{
\begin{tikzpicture}
  
  \draw (0,0)--(5,5);
  \draw (-1,1)--(1,3);
  \draw (-2,2)--(-1,3);
  \draw (0,0)--(-5,5);
  \draw (1,1)--(-1,3);
  \draw (2,2)--(1,3);
  
  \draw[red, line width=0.5mm] (-5,5)--(-3,3);
  \draw[red, line width=0.5mm] (-3,3)--(-2,4);
  \draw[red, line width=0.5mm] (-2,4)--(0,2);
  \draw[red, line width=0.5mm] (0,2)--(3,5);
  \draw[red, line width=0.5mm] (3,5)--(4,4);
  \draw[red, line width=0.5mm] (4,4)--(5,5);
  \draw[red, line width=0.5mm] (2,4)--(3,3);
  
  \fill[red, opacity=0.3, rotate around={45:(-2,2)}] (-2,2) rectangle (-2+1.41421,2+1.41421);
  \fill[red, opacity=0.3, rotate around={45:(2,2)}] (2,2) rectangle (2+1.41421,2+1.41421);
  \fill[red, opacity=0.3, rotate around={45:(3,3)}] (3,3) rectangle (3+1.41421,3+1.41421);

  \draw[fill=black] (-5,5) circle (.15); 
  \draw[fill=black] (-4,4) circle (.15);
  \draw[fill=black] (-3,3) circle (.15);
  \draw[fill=black] (-2,2) circle (.15);
  \draw[fill=white] (-1,3) circle (.15);  
  \draw[fill=black] (0,2) circle (.15);
  \draw[fill=white] (1,3) circle (.15);
  \draw[fill=black] (2,2) circle (.15);
  \draw[fill=white] (3,3) circle (.15);
  \draw[fill=white] (4,4) circle (.15);
  \draw[fill=white] (5,5) circle (.15);
  
  \draw[fill=red] (-5,5) circle (.15);
  \draw[fill=red] (-4,4) circle (.15);
  \draw[fill=red] (-3,3) circle (.15);
  \draw[fill=red, fill opacity=0.3] (-2,4) circle (.15);
  \draw[fill=red] (-1,3) circle (.15);
  \draw[fill=red] (0,2) circle (.15);
  \draw[fill=red, fill opacity=0.3] (1,3) circle (.15);
  \draw[fill=red, fill opacity=0.3] (2,4) circle (.15);
  \draw[fill=red, fill opacity=0.3] (3,5) circle (.15);
  \draw[fill=red] (4,4) circle (.15);
  \draw[fill=red, fill opacity=0.3] (5,5) circle (.15);

  \draw (-5,0)--(5,0);
  \draw (-5,-2)--(5,-2);
  
  \draw[red, line width=0.5mm] (-5,0)--(-5,-2);
  \draw[red, line width=0.5mm] (-4,0)--(-4,-2);
  \draw[red, line width=0.5mm] (-3,0)--(-3,-2);
  \draw[red, line width=0.5mm] (-2,0)--(-2,-1)--(-1,-1)--(-1,-2);
  \draw[red, line width=0.5mm] (0,0)--(0,-2);
  \draw[red, line width=0.5mm] (2,0)--(2,-1)--(4,-1)--(4,-2);
    
  \draw[fill=black] (-5,0) circle (.15);
  \draw[fill=black] (-4,0) circle (.15);
  \draw[fill=black] (-3,0) circle (.15);
  \draw[fill=black] (-2,0) circle (.15);
  \draw[fill=white] (-1,0) circle (.15);
  \draw[fill=black] (0,0) circle (.15);
  \draw[fill=white] (1,0) circle (.15);
  \draw[fill=black] (2,0) circle (.15);
  \draw[fill=white] (3,0) circle (.15);
  \draw[fill=white] (4,0) circle (.15);
  \draw[fill=white] (5,0) circle (.15);
  
  \draw[fill=red] (-5,-2) circle (.15);
  \draw[fill=red] (-4,-2) circle (.15);
  \draw[fill=red] (-3,-2) circle (.15);
  \draw[fill=red, fill opacity=0.3] (-2,-2) circle (.15);
  \draw[fill=red] (-1,-2) circle (.15);
  \draw[fill=red] (0,-2) circle (.15);
  \draw[fill=red, fill opacity=0.3] (1,-2) circle (.15);
  \draw[fill=red, fill opacity=0.3] (2,-2) circle (.15);
  \draw[fill=red, fill opacity=0.3] (3,-2) circle (.15);
  \draw[fill=red] (4,-2) circle (.15);
  \draw[fill=red, fill opacity=0.3] (5,-2) circle (.15);
  \node at (0,-3.5) {{\huge $c_{\lambda,\lambda}^{(4,1,1)} = 1$}};

\end{tikzpicture}}
&
\scalebox{0.5}{
\begin{tikzpicture}
  
  \draw (0,0)--(5,5);
  \draw (-1,1)--(1,3);
  \draw (-2,2)--(-1,3);
  \draw (0,0)--(-5,5);
  \draw (1,1)--(-1,3);
  \draw (2,2)--(1,3);
  
  \draw[red, line width=0.5mm] (-5,5)--(-4,4);
  \draw[red, line width=0.5mm] (-4,4)--(-3,5);
  \draw[red, line width=0.5mm] (-3,5)--(0,2);
  \draw[red, line width=0.5mm] (0,2)--(2,4);
  \draw[red, line width=0.5mm] (2,4)--(3,3);
  \draw[red, line width=0.5mm] (3,3)--(4,4);
  \draw[red, line width=0.5mm] (4,4)--(5,5);
  \draw[red, line width=0.5mm] (-3,3)--(-2,4);
  
  \fill[red, opacity=0.3, rotate around={45:(-3,3)}] (-3,3) rectangle (-3+1.41421,3+1.41421);
  \fill[red, opacity=0.3, rotate around={45:(-2,2)}] (-2,2) rectangle (-2+1.41421,2+1.41421);
  \fill[red, opacity=0.3, rotate around={45:(2,2)}] (2,2) rectangle (2+1.41421,2+1.41421);

  \draw[fill=black] (-5,5) circle (.15); 
  \draw[fill=black] (-4,4) circle (.15);
  \draw[fill=black] (-3,3) circle (.15);
  \draw[fill=black] (-2,2) circle (.15);
  \draw[fill=white] (-1,3) circle (.15);  
  \draw[fill=black] (0,2) circle (.15);
  \draw[fill=white] (1,3) circle (.15);
  \draw[fill=black] (2,2) circle (.15);
  \draw[fill=white] (3,3) circle (.15);
  \draw[fill=white] (4,4) circle (.15);
  \draw[fill=white] (5,5) circle (.15);
  
  \draw[fill=red] (-5,5) circle (.15);
  \draw[fill=red] (-4,4) circle (.15);
  \draw[fill=red, fill opacity=0.3] (-3,5) circle (.15);
  \draw[fill=red] (-2,4) circle (.15);
  \draw[fill=red] (-1,3) circle (.15);
  \draw[fill=red] (0,2) circle (.15);
  \draw[fill=red, fill opacity=0.3] (1,3) circle (.15);
  \draw[fill=red, fill opacity=0.3] (2,4) circle (.15);
  \draw[fill=red] (3,3) circle (.15);
  \draw[fill=red, fill opacity=0.3] (4,4) circle (.15);
  \draw[fill=red, fill opacity=0.3] (5,5) circle (.15);

  \draw (-5,0)--(5,0);
  \draw (-5,-2)--(5,-2);
  
  \draw[red, line width=0.5mm] (-5,0)--(-5,-2);
  \draw[red, line width=0.5mm] (-4,0)--(-4,-2);
  \draw[red, line width=0.5mm] (-3,0)--(-3,-1)--(-2,-1)--(-2,-2);
  \draw[red, line width=0.5mm] (-2,0)--(-2,-1)--(-1,-1)--(-1,-2);
  \draw[red, line width=0.5mm] (0,0)--(0,-2);
  \draw[red, line width=0.5mm] (2,0)--(2,-1)--(3,-1)--(3,-2);
    
  \draw[fill=black] (-5,0) circle (.15);
  \draw[fill=black] (-4,0) circle (.15);
  \draw[fill=black] (-3,0) circle (.15);
  \draw[fill=black] (-2,0) circle (.15);
  \draw[fill=white] (-1,0) circle (.15);
  \draw[fill=black] (0,0) circle (.15);
  \draw[fill=white] (1,0) circle (.15);
  \draw[fill=black] (2,0) circle (.15);
  \draw[fill=white] (3,0) circle (.15);
  \draw[fill=white] (4,0) circle (.15);
  \draw[fill=white] (5,0) circle (.15);
  
  \draw[fill=red] (-5,-2) circle (.15);
  \draw[fill=red] (-4,-2) circle (.15);
  \draw[fill=red, fill opacity=0.3] (-3,-2) circle (.15);
  \draw[fill=red] (-2,-2) circle (.15);
  \draw[fill=red] (-1,-2) circle (.15);
  \draw[fill=red] (0,-2) circle (.15);
  \draw[fill=red, fill opacity=0.3] (1,-2) circle (.15);
  \draw[fill=red, fill opacity=0.3] (2,-2) circle (.15);
  \draw[fill=red] (3,-2) circle (.15);
  \draw[fill=red, fill opacity=0.3] (4,-2) circle (.15);
  \draw[fill=red, fill opacity=0.3] (5,-2) circle (.15);

  \node at (0,-3.5) {{\huge $c_{\lambda,\lambda}^{(3,1,1,1)} = 1$}};

\end{tikzpicture}}
\\
\scalebox{0.5}{
\begin{tikzpicture}
  
  \draw (0,0)--(5,5);
  \draw (-1,1)--(1,3);
  \draw (-2,2)--(-1,3);
  \draw (0,0)--(-5,5);
  \draw (1,1)--(-1,3);
  \draw (2,2)--(1,3);
  
  \draw[red, line width=0.5mm] (-5,5)--(-3,3);
  \draw[red, line width=0.5mm] (-3,3)--(-1,5);
  \draw[red, line width=0.5mm] (-1,5)--(2,2);
  \draw[red, line width=0.5mm] (2,2)--(5,5);
  \draw[red, line width=0.5mm] (-2,4)--(-1,3);
  \draw[red, line width=0.5mm] (-1,3)--(0,4);
  
  \fill[red, opacity=0.3, rotate around={45:(-2,2)}] (-2,2) rectangle (-2+1.41421,2+1.41421);
  \fill[red, opacity=0.3, rotate around={45:(-1,3)}] (-1,3) rectangle (-1+1.41421,3+1.41421);
  \fill[red, opacity=0.3, rotate around={45:(0,2)}] (0,2) rectangle (0+1.41421,2+1.41421);

  \draw[fill=black] (-5,5) circle (.15); 
  \draw[fill=black] (-4,4) circle (.15);
  \draw[fill=black] (-3,3) circle (.15);
  \draw[fill=black] (-2,2) circle (.15);
  \draw[fill=white] (-1,3) circle (.15);  
  \draw[fill=black] (0,2) circle (.15);
  \draw[fill=white] (1,3) circle (.15);
  \draw[fill=black] (2,2) circle (.15);
  \draw[fill=white] (3,3) circle (.15);
  \draw[fill=white] (4,4) circle (.15);
  \draw[fill=white] (5,5) circle (.15);
  
  \draw[fill=red] (-5,5) circle (.15);
  \draw[fill=red] (-4,4) circle (.15);
  \draw[fill=red] (-3,3) circle (.15);
  \draw[fill=red, fill opacity=0.3] (-2,4) circle (.15);
  \draw[fill=red, fill opacity=0.3] (-1,5) circle (.15);
  \draw[fill=red] (0,4) circle (.15);
  \draw[fill=red] (1,3) circle (.15);
  \draw[fill=red] (2,2) circle (.15);
  \draw[fill=red, fill opacity=0.3] (3,3) circle (.15);
  \draw[fill=red, fill opacity=0.3] (4,4) circle (.15);
  \draw[fill=red, fill opacity=0.3] (5,5) circle (.15);

  \draw (-5,0)--(5,0);
  \draw (-5,-2)--(5,-2);
  
  \draw[red, line width=0.5mm] (-5,0)--(-5,-2);
  \draw[red, line width=0.5mm] (-4,0)--(-4,-2);
  \draw[red, line width=0.5mm] (-3,0)--(-3,-2);
  \draw[red, line width=0.5mm] (-2,0)--(-2,-1)--(0,-1)--(0,-2);
  \draw[red, line width=0.5mm] (0,0)--(0,-1)--(1,-1)--(1,-2);
  \draw[red, line width=0.5mm] (2,0)--(2,-2);
    
  \draw[fill=black] (-5,0) circle (.15);
  \draw[fill=black] (-4,0) circle (.15);
  \draw[fill=black] (-3,0) circle (.15);
  \draw[fill=black] (-2,0) circle (.15);
  \draw[fill=white] (-1,0) circle (.15);
  \draw[fill=black] (0,0) circle (.15);
  \draw[fill=white] (1,0) circle (.15);
  \draw[fill=black] (2,0) circle (.15);
  \draw[fill=white] (3,0) circle (.15);
  \draw[fill=white] (4,0) circle (.15);
  \draw[fill=white] (5,0) circle (.15);
  
  \draw[fill=red] (-5,-2) circle (.15);
  \draw[fill=red] (-4,-2) circle (.15);
  \draw[fill=red] (-3,-2) circle (.15);
  \draw[fill=red, fill opacity=0.3] (-2,-2) circle (.15);
  \draw[fill=red, fill opacity=0.3] (-1,-2) circle (.15);
  \draw[fill=red] (0,-2) circle (.15);
  \draw[fill=red] (1,-2) circle (.15);
  \draw[fill=red] (2,-2) circle (.15);
  \draw[fill=red, fill opacity=0.3] (3,-2) circle (.15);
  \draw[fill=red, fill opacity=0.3] (4,-2) circle (.15);
  \draw[fill=red, fill opacity=0.3] (5,-2) circle (.15);

  \node at (0,-3.5) {{\huge $c_{\lambda,\lambda}^{(2,2,2)} = 1$}};

\end{tikzpicture}}
&
\scalebox{0.5}{
\begin{tikzpicture}
  
  \draw (0,0)--(5,5);
  \draw (-1,1)--(1,3);
  \draw (-2,2)--(-1,3);
  \draw (0,0)--(-5,5);
  \draw (1,1)--(-1,3);
  \draw (2,2)--(1,3);
  
  \draw[red, line width=0.5mm] (-5,5)--(-2,2);
  \draw[red, line width=0.5mm] (-2,2)--(1,5);
  \draw[red, line width=0.5mm] (1,5)--(3,3);
  \draw[red, line width=0.5mm] (3,3)--(5,5);
  \draw[red, line width=0.5mm] (0,4)--(1,3);
  \draw[red, line width=0.5mm] (1,3)--(2,4);
  
  \fill[red, opacity=0.3, rotate around={45:(0,2)}] (0,2) rectangle (0+1.41421,2+1.41421);
  \fill[red, opacity=0.3, rotate around={45:(1,3)}] (1,3) rectangle (1+1.41421,3+1.41421);
  \fill[red, opacity=0.3, rotate around={45:(2,2)}] (2,2) rectangle (2+1.41421,2+1.41421);

  \draw[fill=black] (-5,5) circle (.15); 
  \draw[fill=black] (-4,4) circle (.15);
  \draw[fill=black] (-3,3) circle (.15);
  \draw[fill=black] (-2,2) circle (.15);
  \draw[fill=white] (-1,3) circle (.15);  
  \draw[fill=black] (0,2) circle (.15);
  \draw[fill=white] (1,3) circle (.15);
  \draw[fill=black] (2,2) circle (.15);
  \draw[fill=white] (3,3) circle (.15);
  \draw[fill=white] (4,4) circle (.15);
  \draw[fill=white] (5,5) circle (.15);
  
  \draw[fill=red] (-5,5) circle (.15);
  \draw[fill=red] (-4,4) circle (.15);
  \draw[fill=red] (-3,3) circle (.15);
  \draw[fill=red] (-2,2) circle (.15);
  \draw[fill=red, fill opacity=0.3] (-1,3) circle (.15);
  \draw[fill=red, fill opacity=0.3] (0,4) circle (.15);
  \draw[fill=red, fill opacity=0.3] (1,5) circle (.15);
  \draw[fill=red] (2,4) circle (.15);
  \draw[fill=red] (3,3) circle (.15);
  \draw[fill=red, fill opacity=0.3] (4,4) circle (.15);
  \draw[fill=red, fill opacity=0.3] (5,5) circle (.15);

  \draw (-5,0)--(5,0);
  \draw (-5,-2)--(5,-2);
  
  \draw[red, line width=0.5mm] (-5,0)--(-5,-2);
  \draw[red, line width=0.5mm] (-4,0)--(-4,-2);
  \draw[red, line width=0.5mm] (-3,0)--(-3,-2);
  \draw[red, line width=0.5mm] (-2,0)--(-2,-2);
  \draw[red, line width=0.5mm] (0,0)--(0,-1)--(2,-1)--(2,-2);
  \draw[red, line width=0.5mm] (2,0)--(2,-1)--(3,-1)--(3,-2);
    
  \draw[fill=black] (-5,0) circle (.15);
  \draw[fill=black] (-4,0) circle (.15);
  \draw[fill=black] (-3,0) circle (.15);
  \draw[fill=black] (-2,0) circle (.15);
  \draw[fill=white] (-1,0) circle (.15);
  \draw[fill=black] (0,0) circle (.15);
  \draw[fill=white] (1,0) circle (.15);
  \draw[fill=black] (2,0) circle (.15);
  \draw[fill=white] (3,0) circle (.15);
  \draw[fill=white] (4,0) circle (.15);
  \draw[fill=white] (5,0) circle (.15);
  
  \draw[fill=red] (-5,-2) circle (.15);
  \draw[fill=red] (-4,-2) circle (.15);
  \draw[fill=red] (-3,-2) circle (.15);
  \draw[fill=red] (-2,-2) circle (.15);
  \draw[fill=red, fill opacity=0.3] (-1,-2) circle (.15);
  \draw[fill=red, fill opacity=0.3] (0,-2) circle (.15);
  \draw[fill=red, fill opacity=0.3] (1,-2) circle (.15);
  \draw[fill=red] (2,-2) circle (.15);
  \draw[fill=red] (3,-2) circle (.15);
  \draw[fill=red, fill opacity=0.3] (4,-2) circle (.15);
  \draw[fill=red, fill opacity=0.3] (5,-2) circle (.15);

  \node at (0,-3.5) {{\huge $c_{\lambda,\lambda}^{(3,3)} = 1$}};

\end{tikzpicture}}
\\
\scalebox{0.5}{
\begin{tikzpicture}
  
  \draw (0,0)--(5,5);
  \draw (-1,1)--(1,3);
  \draw (-2,2)--(-1,3);
  \draw (0,0)--(-5,5);
  \draw (1,1)--(-1,3);
  \draw (2,2)--(1,3);
  
  \draw[red, line width=0.5mm] (-5,5)--(-4,4);
  \draw[red, line width=0.5mm] (-4,4)--(-3,5);
  \draw[red, line width=0.5mm] (-3,5)--(-1,3);
  \draw[red, line width=0.5mm] (-1,3)--(0,4);
  \draw[red, line width=0.5mm] (0,4)--(2,2);
  \draw[red, line width=0.5mm] (2,2)--(5,5);
  \draw[red, line width=0.5mm] (-3,3)--(-2,4);
  
  \fill[red, opacity=0.3, rotate around={45:(-3,3)}] (-3,3) rectangle (-3+1.41421,3+1.41421);
  \fill[red, opacity=0.3, rotate around={45:(-2,2)}] (-2,2) rectangle (-2+1.41421,2+1.41421);
  \fill[red, opacity=0.3, rotate around={45:(0,2)}] (0,2) rectangle (0+1.41421,2+1.41421);

  \draw[fill=black] (-5,5) circle (.15); 
  \draw[fill=black] (-4,4) circle (.15);
  \draw[fill=black] (-3,3) circle (.15);
  \draw[fill=black] (-2,2) circle (.15);
  \draw[fill=white] (-1,3) circle (.15);  
  \draw[fill=black] (0,2) circle (.15);
  \draw[fill=white] (1,3) circle (.15);
  \draw[fill=black] (2,2) circle (.15);
  \draw[fill=white] (3,3) circle (.15);
  \draw[fill=white] (4,4) circle (.15);
  \draw[fill=white] (5,5) circle (.15);
  
  \draw[fill=red] (-5,5) circle (.15);
  \draw[fill=red] (-4,4) circle (.15);
  \draw[fill=red, fill opacity=0.3] (-3,5) circle (.15);
  \draw[fill=red] (-2,4) circle (.15);
  \draw[fill=red] (-1,3) circle (.15);
  \draw[fill=red, fill opacity=0.3] (0,4) circle (.15);
  \draw[fill=red] (1,3) circle (.15);
  \draw[fill=red] (2,2) circle (.15);
  \draw[fill=red, fill opacity=0.3] (3,3) circle (.15);
  \draw[fill=red, fill opacity=0.3] (4,4) circle (.15);
  \draw[fill=red, fill opacity=0.3] (5,5) circle (.15);

  \draw (-5,0)--(5,0);
  \draw (-5,-2)--(5,-2);
  
  \draw[red, line width=0.5mm] (-5,0)--(-5,-2);
  \draw[red, line width=0.5mm] (-4,0)--(-4,-2);
  \draw[red, line width=0.5mm] (-3,0)--(-3,-1)--(-2,-1)--(-2,-2);
  \draw[red, line width=0.5mm] (-2,0)--(-2,-1)--(-1,-1)--(-1,-2);
  \draw[red, line width=0.5mm] (0,0)--(0,-1)--(1,-1)--(1,-2);
  \draw[red, line width=0.5mm] (2,0)--(2,-2);
    
  \draw[fill=black] (-5,0) circle (.15);
  \draw[fill=black] (-4,0) circle (.15);
  \draw[fill=black] (-3,0) circle (.15);
  \draw[fill=black] (-2,0) circle (.15);
  \draw[fill=white] (-1,0) circle (.15);
  \draw[fill=black] (0,0) circle (.15);
  \draw[fill=white] (1,0) circle (.15);
  \draw[fill=black] (2,0) circle (.15);
  \draw[fill=white] (3,0) circle (.15);
  \draw[fill=white] (4,0) circle (.15);
  \draw[fill=white] (5,0) circle (.15);
  
  \draw[fill=red] (-5,-2) circle (.15);
  \draw[fill=red] (-4,-2) circle (.15);
  \draw[fill=red, fill opacity=0.3] (-3,-2) circle (.15);
  \draw[fill=red] (-2,-2) circle (.15);
  \draw[fill=red] (-1,-2) circle (.15);
  \draw[fill=red, fill opacity=0.3] (0,-2) circle (.15);
  \draw[fill=red] (1,-2) circle (.15);
  \draw[fill=red] (2,-2) circle (.15);
  \draw[fill=red, fill opacity=0.3] (3,-2) circle (.15);
  \draw[fill=red, fill opacity=0.3] (4,-2) circle (.15);
  \draw[fill=red, fill opacity=0.3] (5,-2) circle (.15);

  \node at (0,-3.5) {{\huge $c_{\lambda,\lambda}^{(2,2,1,1)} = 1$}};

\end{tikzpicture}}
\end{array}\]
\caption{Computation of the Littlewood-Richardson coefficients $c_{\lambda,\lambda}^\mu$ from Example \ref{ex:LRrule} with $\lambda=(2,1)$ and $|\mu|=6$ via the asymmetric six-vertex model; see Theorem~\ref{thm:Aringiso} or Corollary~ \ref{cor:Aringiso}.}
\label{fig:schur-product}
\end{figure}
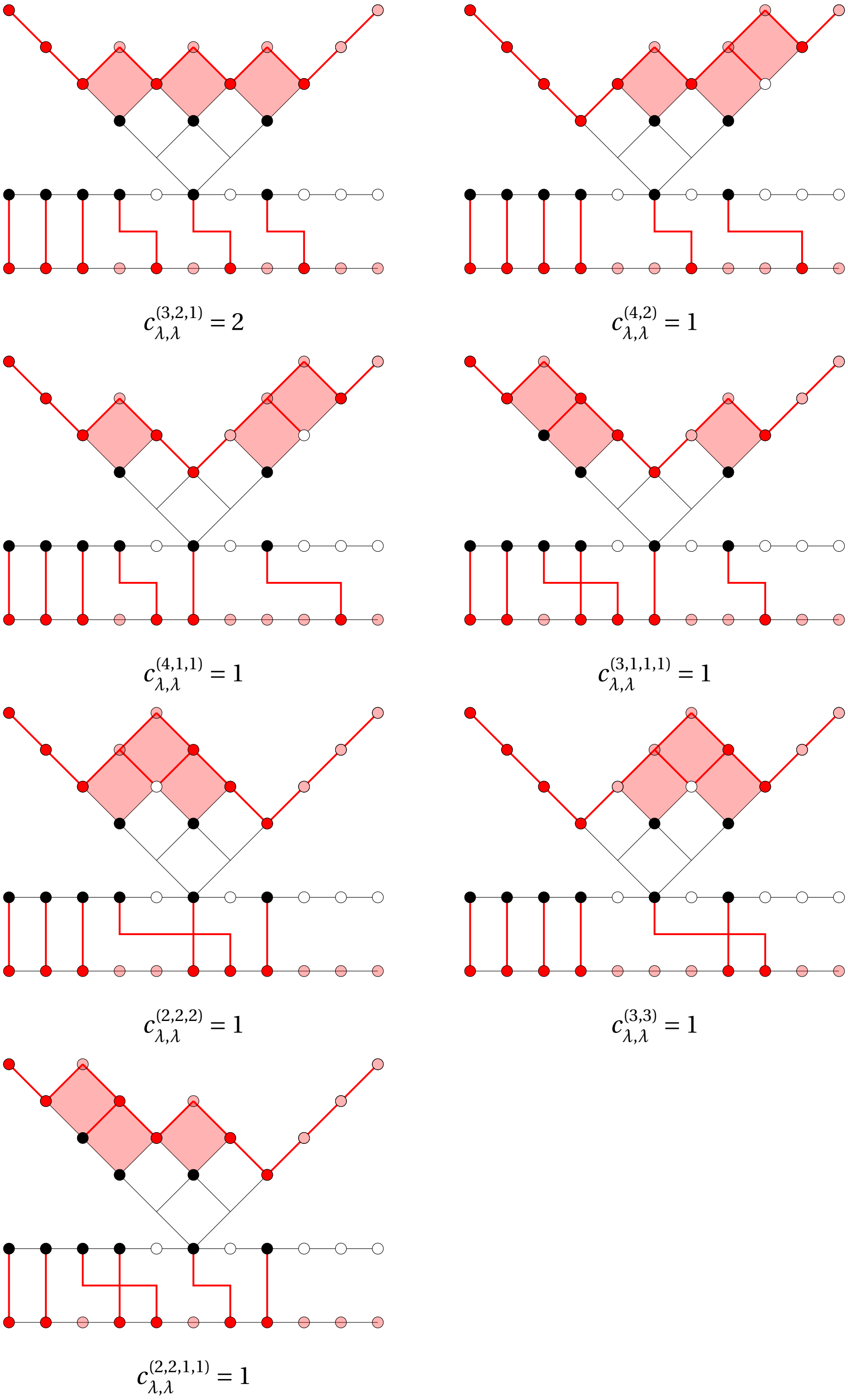
\end{example}
Recall the ring epimorphism $\Pi:\cR_A\twoheadrightarrow\cR_B$ from the introduction, which maps a (linear) $S_n$-module to the induced module $\op{ind}_{\C S_n}^{\mc{H}_n}M$; see the paragraph after Equation \eqref{SchursQ}. The corresponding ring epimorphism $\pi:\Lambda\twoheadrightarrow\Gamma$ in the diagram \eqref{BFcd} maps a Schur function $s_\lambda(x)$ to the specialisation $S_\lambda(x)=s_{\lambda}(x|x)$ of the supersymmetric Schur function from Remark \ref{rmk:dualSchur}. We now state a combinatorial version of these ring epimorphisms in terms of the asymmetric six-vertex model.
\begin{corollary}\label{cor:BFepi}
For any $c\in\Z$ the map
\[
\pi':\mc{F}_A^{(c)}\to\Gamma,\qquad\ket{\lambda,c}_A\mapsto\bra{\lambda,c}\prod_{i>0}A(x_i,x_i)\ket{\emptyset,c}_A=s_{\lambda}(x|x)=S_\lambda(x)
\]
is a well-defined ring epimorphism and, moreover, the following diagram commutes,
\begin{equation}
\begin{tikzcd}[column sep=large]
\cR_A\arrow[r,"\Pi",two heads]\arrow[d,swap,"\op{ch}'_A"]  & \cR_B  \arrow[d,"\op{ch}_B"]\\
 \mc{F}^{(c)}_A\arrow[r,swap,"\pi'",two heads]& \Gamma
\end{tikzcd}\;.
\end{equation}
In particular, we have the identities
\[
\pi'\circ A(z,0)=\pi'\circ A(0,z)=Q(z)\circ\pi'\;,
\]
where the $A$-operators on the left are the five-vertex operators \eqref{5vAa} and \eqref{5vAb} and $Q$ is the half-vertex operator \eqref{Q}.
\end{corollary}

\begin{proof} 
This is an immediate consequence of the identities \eqref{ZA}, \eqref{5vA2p} and \eqref{6vA2p} for the asymmetric six-vertex model we proved earlier as well as the equalities $\pi(e_r)=\pi(h_r)=q_r$; see e.g. \cite[III.8,Ex.10]{Macdonald:symmetric}. Finally we recall from \cite[III.8,Ex.7b]{Macdonald:symmetric} that $\{S_\lambda~:~\lambda\in\SP\}$ form a $\Z$-basis of $\Gamma$ and, thus, surjectivity follows.
\end{proof}

\subsection{Vertex operator construction via transfer matrices for type A}
The operators appearing on the right hand side in \eqref{5vA2p} are called `half-vertex operators' as they are the building blocks for the full (bosonic) vertex operators for Schur functions; see e.g. \cite[Chapter I]{Macdonald:symmetric} and references therein. An expression which originates in quantum field theory, where these operators appear, for example, in the conformal field theory of the free boson; see e.g. \cite{kac2013bombay}. We now make the connection between our lattice model and these vertex operators.

Let $\psi^\pm(z)=\sum_{n\in\Z}\psi^\pm_nz^n$ be the fermionic vertex operators which are formal Laurent series in $z$ with coefficients in $\End\mc{F}$. Define $z^\partial$ to be the operator which acts on the group algebra $\Q[\Z\alpha]$ via $z^\partial e^{m\alpha}=z^me^{m\alpha}$. The following identity between the fermionic fields and the bosonic vertex operators over the rationals $\Q$ is well-known (see e.g. \cite[Lecture 5]{kac2013bombay}),
\begin{equation}
\sigma_A\circ\psi^\pm(z)=e^{\pm\alpha}z^{\pm\partial}\otimes e^{\pm\sum_{n>0}z^np_n/n}e^{\mp\sum_{n>0}z^{-n}\partial/\partial p_n}\circ\sigma_A\;.
\end{equation}
We note that the additional terms involving the one-dimensional lattice are inserted by hand to account for the shift in charge when applying the vertex operators $\psi^{\pm}(z)$ on the fermionic side of the correspondence. 

The following corollary now states that our $A$-operators are the image of the bosonic vertex operators \eqref{VOA} under the inverse correspondence {\em without} the charge shift and over the integers.

\begin{corollary}
Let $c\in\Z$ be arbitrary but fixed. We have the following identities over $\Z$,
\begin{equation}
\sigma_A^{(c)}\circ A(z,0)A^\perp(0,-z^{-1})=
H(z)E^\perp(-z^{-1})\circ\sigma_A^{(c)}
\end{equation}
and
\begin{equation}
\sigma_A^{(c)}\circ A(0,-z)A^\perp(z^{-1},0)=
E(-z)H^\perp(z^{-1})\circ\sigma_A^{(c)}\;.
\end{equation}
Here the $A^\perp$-operators are the infinite lattice versions of the operators from Lemma \ref{perplemma} with Boltzmann weights \eqref{Rperp} and $V(z)=H(z)E^{\perp}(-z^{-1})$, $V^\perp(z)=E(-z)H^\perp(z^{-1})$ are the bosonic versions of the vertex operators \eqref{VOA}.
\end{corollary}
\begin{proof}
This is a direct consequence of \eqref{5vA2p}. Recall that we had explicit expressions for the $A$-operators in terms of the Clifford algebra, see \eqref{5vAa} and \eqref{5vAb}, so the adjoint operators $A^\perp(a,0)$ and $A^\perp(0,b)$ are defined by using that $(\psi_n^+)^\perp=\psi^-_n$ and $a^\perp=a$, $b^\perp=b$ and the assertion then follows from the fact that the boson-fermion correspondence is an isometry with respect to the bilinear form $\langle s_\lambda,s_\mu\rangle=\delta_{\lambda\mu}$ which coincides with \eqref{typeAbracket} over the base $\Z$.
\end{proof}

\subsection{The Murnaghan-Nakayama rule from the six-vertex model}
If we extend our base to the rationals $\Q$ we can relate our lattice model construction of the Heisenberg algebra to the known expression \eqref{HA} in terms of free fermions. The following corollary states explicitly this connection which results in highly non-trivial identities on the fermionic side when applying the expressions \eqref{5vAa} and \eqref{5vAb}. It is a direct consequence of our result \eqref{6vA2p} and we therefore omit the proof.

\begin{corollary}
    Suppose that $a,b$ are invertible. Then we have over $\Q$ the following relations between the fermionic expression \eqref{HA} of the Heisenberg generators $H_{-n}^A$ and the six-vertex operator \eqref{bfA},
    \begin{equation}\label{A2HA}
        \lim_{b\to -a}\frac{A(a,b)-1}{a+b}=\sum_{n>0}a^nH^A_{-n}
    \end{equation}
    and
    \begin{equation}\label{A2exp}
        A(a,b)=\exp\left(\sum_{n>0}\frac{a^n-(-b)^n}{n}\,H^A_{-n}\right)\;.
    \end{equation}
    The analogous identities hold for the adjoint operator $A^\perp$ and $H^A_n$ with $n>0$.
\end{corollary}

\begin{remark}\rm
  The identity \eqref{A2HA} gives a direct relation between the asymmetric six-vertex model and linear irreducible characters of the symmetric group via the Frobenius formula \eqref{Frobenius} and recovers the Murgnahan-Nakayama rule; see the next corollary. It is a special case of the more general result relating the asymmetric six-vertex model to Hecke characters \cite[Prop. 1.2]{korff21}. Recall that from our previous discussion of the bijection between six-vertex lattice configurations and broken rim hook tableaux, that each connected component of a broken rim hook (corresponding to  pair of vertices $\turnup$ and $\turndown$) gives rise to a factor $a+b$. Formula \eqref{A2HA} states that if we restrict ourselves to configurations that have exactly one such pair in each lattice row we recover the matrix elements of the Heisenberg operators \eqref{HA} and, hence, the irreducible characters $\chi^\lambda$ of the symmetric group.  
\end{remark}

\begin{corollary}[Murnaghan-Nakayama]
    The irreducible (linear) characters of the symmetric group $\chi^\lambda(\mu)$ obey the recurrence formula
    \begin{equation}
    \chi^\lambda(\mu,n)=
    \sum_{\nu}(-1)^{\op{ht}(\lambda/\nu)-1}\chi^\nu(\mu)
    \end{equation}
    where the sum runs over all partition $\nu$ such that $\lambda/\nu$ is a connected rim hook of length $n$ and $\op{ht}(\lambda/\nu)$ is the number of rows the hook occupies.
\end{corollary}

\begin{proof}
Recall the Frobenius formula \eqref{Frobenius} relating power sums and Schur functions; see e.g. \cite[Chapter I]{Macdonald:symmetric}. From the boson-fermion correspondence it then follows that
\[
\chi^\lambda(\mu,n)=\langle 0|H_{\mu}^AH^A_{-n}|\lambda\rangle=\sum_{\nu}\langle 0|H^A_\mu|\nu\rangle
\bra{\nu}H^A_{-n}\ket{\lambda}=
\sum_{\nu}\chi^{\nu}(\mu)
\bra{\nu}H^A_{-n}\ket{\lambda}
\;.
\]
Applying the expression \eqref{A2HA} we see that when computing the matrix elements $\bra{\lambda}A(a,b)\ket{\nu}$ only those six-vertex row configuration survive the limit in $\eqref{A2HA}$ which contain precisely one vertex of type $\turndown$ as the latter has Boltzmann weight $a+b$. According to our combinatorial formula \eqref{bfA} this amounts to restricting to configurations where a single connected rim hook is added to $\nu$.
\end{proof}
\subsection{The boson-fermion correspondence for type B}
We now recall the boson-fermion correspondence for type B; for details see e.g. \cite{jimbo1983solitons,You:Kacvolume,You:SchurQ,kac1990infinite,jing1991vertex} as well as references therein. In this section we shall set temporarily $\Bbbk=\Q(\sqrt{2})$, the simple field extension of the rationals by $\sqrt{2}$, but below we shall work instead over a  commutative unital and associative ring $\Bbbk$ which is localised at $2$.   

Denote by $W_B$ the free $\Bbbk$-module spanned by $\{\phi_i\}_{i \in \Z}$ and let $\mc{C}_B=\mc{C}(W_B)$ be the Cartan type B Clifford algebra with the defining relations\footnote{These defining relations are the same as in \cite{jimbo1983solitons,kac1990infinite} but differ from the ones used in \cite[III.8]{Macdonald:symmetric}.}
\begin{equation}\label{Majorana}
\phi_i\phi_j+\phi_j\phi_i=(-1)^i\delta_{i+j,0}\;.
\end{equation}
We note that the involution $\omega:\mc{C}_B\to\mc{C}_B$ given by $\phi_i\mapsto\phi_{-i}$ is an algebra automorphism, since
\[
\omega(\phi_i \phi_j + \phi_j \phi_i)=\phi_{-i} \phi_{-j} + \phi_{-j} \phi_{-i}=(-1)^{i}\delta_{-i,j}=(-1)^{i}\delta_{i,-j}\;.
\]
In analogy with the type A case we set 
$W^\pm_B=\Bigl(\bigoplus_{\pm i > 0}\Bbbk\phi_i\Bigr)$,
and define the type B Fock space and its dual as
\begin{equation}
    \mc{F}_B:= \mc{C}_B/\mc{C}_B W^-_B\qquad\text{and}\qquad
    \mc{\tilde F}_B:= W^+_B\mc{C}_B\backslash\mc{C}_B\;.
\end{equation}
Let $\ket{0}_B$ and ${}_B\!\bra{0}$ denote the trivial cosets $W^\pm_B$ in $\mc{F}_B$ and $\mc{\tilde F}_B$, respectively. (If it is clear from the context which Fock spaces, type A or B, we mean, then we will often drop the index B to unburden formulae).

For $\lambda\in\SP$ a {\em strict} partition with entries $\lambda_{1}> \cdots> \lambda_{r}\ge 0$, denote 
\begin{equation}\label{Bketbra}
\ket{\lambda}_B := \phi_{\lambda_1} \cdots \phi_{\lambda_r} \ket{0}_B\qquad\text{and}\qquad
{}_B\!\bra{\lambda}:={}_B\!\bra{0}\phi_{-\lambda_r}\cdots\phi_{-\lambda_1}\;.
\end{equation}
The vectors $\{\ket{\lambda}_B: \,\, \lambda_{1}> \cdots> \lambda_{r}\ge 0 \}$ and $\{{}_B\!\bra{\lambda}: \,\, \lambda_{1}> \cdots> \lambda_{r}\ge 0 \}$ form dual bases in $\mc{F}_B$ and $\mc{\tilde F}_B$, respectively. 
Note that we have allowed the last part of $\lambda$ to be zero. In fact, this leads to the decomposition $\mc{F}_B = \mc{F}_B^{(0)} \oplus \mc{F}_B^{(1)}$, where $\mc{F}_B^{(0)}$ is spanned by those $\ket{\lambda}$ with all $\lambda_i>0$ and $\mc{F}_B^{(1)}$ is spanned by $\ket{\lambda}$ with $\lambda_r=0$. 

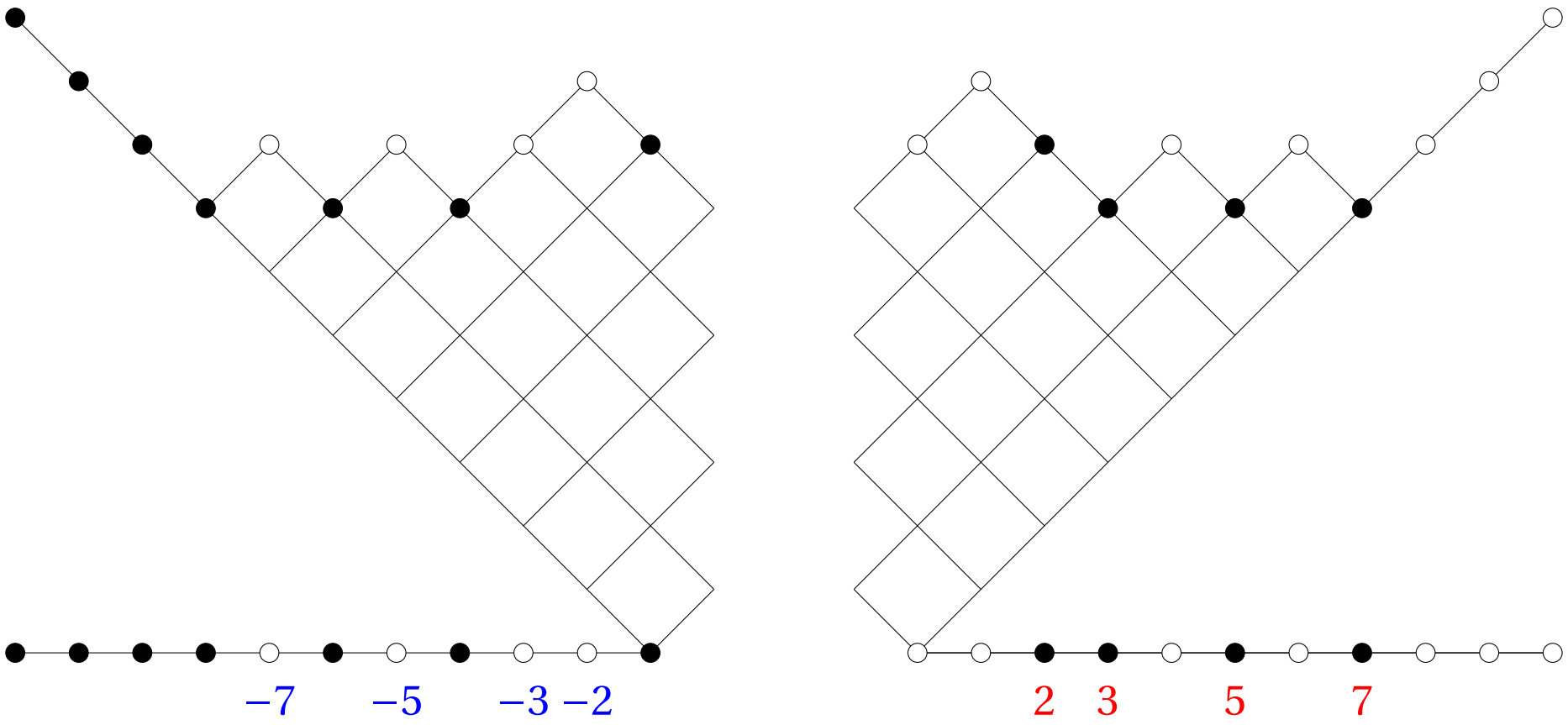
\begin{figure}
\begin{center}
\[\begin{array}{c@{\hspace{30pt}}c}
\scalebox{0.5}{
\begin{tikzpicture}
  
  \draw (0,0)--(-10,10);
  \draw (1,1)--(-6,8);
  \draw (1,3)--(-4,8);
  \draw (1,5)--(-2,8);
  \draw (1,7)--(-1,9);

  \draw (0,0)--(1,1);
  \draw (-1,1)--(1,3);
  \draw (-2,2)--(1,5);
  \draw (-3,3)--(1,7);
  \draw (-4,4)--(0,8);
  \draw (-5,5)--(-1,9);
  \draw (-6,6)--(-4,8);
  \draw (-7,7)--(-6,8);
  
  \draw[fill=black] (0,8) circle (.15);
  \draw[fill=white] (-1,9) circle (.15);
  \draw[fill=white] (-2,8) circle (.15);
  \draw[fill=black] (-3,7) circle (.15);
  \draw[fill=white] (-4,8) circle (.15);
  \draw[fill=black] (-5,7) circle (.15);
  \draw[fill=white] (-6,8) circle (.15);
  \draw[fill=black] (-7,7) circle (.15);
  \draw[fill=black] (-8,8) circle (.15);
  \draw[fill=black] (-9,9) circle (.15);
  \draw[fill=black] (-10,10) circle (.15);

  \draw (0,0)--(-10,0);

  \draw[fill=black] (0,0) circle (.15);
  \draw[fill=white] (-1,0) circle (.15);
  \draw[fill=white] (-2,0) circle (.15);
  \draw[fill=black] (-3,0) circle (.15);
  \draw[fill=white] (-4,0) circle (.15);
  \draw[fill=black] (-5,0) circle (.15);
  \draw[fill=white] (-6,0) circle (.15);
  \draw[fill=black] (-7,0) circle (.15);
  \draw[fill=black] (-8,0) circle (.15);
  \draw[fill=black] (-9,0) circle (.15);
  \draw[fill=black] (-10,0) circle (.15);

  \node[blue] at (-1,-.75) {{\huge $-2$}};
  \node[blue] at (-2,-.75) {{\huge $-3$}};
  \node[blue] at (-4,-.75) {{\huge $-5$}};
  \node[blue] at (-6,-.75) {{\huge $-7$}};
\end{tikzpicture}}
&
\scalebox{0.5}{
\begin{tikzpicture}
  
  \draw (0,0)--(10,10);
  \draw (-1,1)--(6,8);
  \draw (-1,3)--(4,8);
  \draw (-1,5)--(2,8);
  \draw (-1,7)--(1,9);

  \draw (0,0)--(-1,1);
  \draw (1,1)--(-1,3);
  \draw (2,2)--(-1,5);
  \draw (3,3)--(-1,7);
  \draw (4,4)--(0,8);
  \draw (5,5)--(1,9);
  \draw (6,6)--(4,8);
  \draw (7,7)--(6,8);

  \draw (0,0)--(10,0);

  \draw[fill=white] (0,8) circle (.15);
  \draw[fill=white] (1,9) circle (.15);
  \draw[fill=black] (2,8) circle (.15);
  \draw[fill=black] (3,7) circle (.15);
  \draw[fill=white] (4,8) circle (.15);
  \draw[fill=black] (5,7) circle (.15);
  \draw[fill=white] (6,8) circle (.15);
  \draw[fill=black] (7,7) circle (.15);
  \draw[fill=white] (8,8) circle (.15);
  \draw[fill=white] (9,9) circle (.15);
  \draw[fill=white] (10,10) circle (.15);

  \draw (0,0)--(10,0);
    
  \draw[fill=white] (0,0) circle (.15);
  \draw[fill=white] (1,0) circle (.15);
  \draw[fill=black] (2,0) circle (.15);
  \draw[fill=black] (3,0) circle (.15);
  \draw[fill=white] (4,0) circle (.15);
  \draw[fill=black] (5,0) circle (.15);
  \draw[fill=white] (6,0) circle (.15);
  \draw[fill=black] (7,0) circle (.15);
  \draw[fill=white] (8,0) circle (.15);
  \draw[fill=white] (9,0) circle (.15);
  \draw[fill=white] (10,0) circle (.15);

  \node[red] at (2,-.75) {{\huge $2$}};
  \node[red] at (3,-.75) {{\huge $3$}};
  \node[red] at (5,-.75) {{\huge $5$}};
  \node[red] at (7,-.75) {{\huge $7$}};
\end{tikzpicture}}
\end{array}\]
\end{center}
	\caption{Left: identification of an element ${}_B\bra{\lambda} \in \mc{\tilde F}_B$ with a Maya diagram on the left half line. Right: identification of an element $\ket{\lambda}_B \in \mc{F}_B$ with a Maya diagram on the right half line.}
    \label{fig:FB:Mayadiagram}
\end{figure}

We now give a combinatorial description of the basis elements $\ket\lambda_B$ and $\bra\lambda_B$ that is directly inspired by our lattice model approach: we shall identify $\ket{\lambda}_B \in \mc{F}^{(0)}_B$ with a `half-Maya diagram', a half-infinite sequence $(g_i)_{i\ge 0}$ of go-stones, $g_i=\circ$ or $g_i=\bullet$, with the positions of the {\em black} go-stones fixed by $\lambda_i$, the positive parts of $\lambda$. Similarly, we shall encode the dual vector ${}_B\!\bra{\lambda}$ by the half-infinite Maya diagram $(g_i)_{i\le 0}$ where the positions of the {\em white} go-stones are now fixed by the negative parts $-\lambda_i$, that is, $g_i=\circ$ if $i=-\lambda_j$ for some $j$; see  Figure~\ref{fig:FB:Mayadiagram}. If $\lambda_r=0$ in $\ket\lambda_B$ then we prepend a {\em white} go-stone at position 0 of the (right) Maya diagram and otherwise a {\em black} go-stone.

Define in $\End\mc{F}_B$ the operators
\begin{equation}\label{HB}
    H^B_{n}=\frac{1}{2}\sum_{i\in\Z}(-1)^{i-1}\phi_i\phi_{-n-i},\qquad n\in 2\Z+1\;.
\end{equation}
As in the type A case \eqref{HA} only finitely many terms are non-zero when acting on elements in $\mc{F}_B$ and, hence, these operators are well-defined.
\begin{theorem}[boson-fermion correspondence of type B]
(i) Over the rational numbers $\Q$ the map
\begin{equation} \label{BFtypeB}
    \pi^B_n\mapsto H^B_{n}\;,
    \qquad n\in 2\Z_{\ge 0}+1
\end{equation}
defines an algebra morphism $\mf{H}_B\to\mc{C}_B$ and, thus, a $\mf{H}_B$-module structure on $\mc{F}_B$. 
\medskip

\noindent (ii) Let $H^B(p)=\sum_{n\text{ odd}}2H^B_n\frac{p_n}{n}$ and consider the simple field extension $\Q(\sqrt{2})$. Then the map 
\begin{equation}\label{sigmaB}
\sigma_B:\mc{F}^{(0)}_B\oplus\mc{F}^{(1)}_B\to \Gamma_\Q\oplus\tfrac{1}{\sqrt{2}}\Gamma_\Q,
\qquad \ket{\lambda}_B\mapsto\bra 0 e^{H^B(p)}\ket{\lambda}_B+\tfrac{1}{\sqrt{2}}\bra 1e^{H^B(p)}\ket{\lambda}_B,
\end{equation}
where we canonically identify $\Gamma_\Q\oplus\frac{1}{\sqrt{2}}\Gamma_\Q\cong \Gamma_\Q\otimes_\Q\Q(\sqrt{2})$, defines an $\mf{H}_B$-module isomorphism. In particular, $\sigma_B:\ket 0_B\mapsto1$ and $\sigma_B:\ket 1_B\mapsto1/\sqrt{2}$.
\medskip

\noindent (iii) Define the {\em neutral fermion field} as  $\phi(z)=\sum_{n\in\Z}\phi_nz^n\in\End\mc{F}_B[\![z,z^{-1}]\!]$. Then 
\begin{equation}\label{Phi2B}
\sigma_B\circ\phi(z)=\tfrac{1}{\sqrt{2}}\,\B(z)\circ\sigma_B,
\end{equation}
where $\B(z)=Q(z)Q^\Perp(-z^{-1})$ and $Q,Q^\Perp$ are the bosonic half-vertex operators defined in \eqref{Q&Qperp2p}. 
\end{theorem}

Note that it is implicit in the last theorem that for $\lambda=(\lambda_1>\ldots>\lambda_\ell>0)\in\SP$ the basis vectors in \eqref{Bketbra} are mapped under the boson-fermion correspondence \eqref{sigmaB} to
\begin{equation}\label{sigmaBQ}
\sigma_B:\quad\ket\lambda_B\mapsto2^{-\ell(\lambda)/2}Q_\lambda=2^{\ell(\lambda)/2}P_\lambda\;.
\end{equation}
In particular, the map is an isometry with respect to the pairing $\langle\lambda|\mu\rangle_B=\delta_{\lambda\mu}$ and the inner product \eqref{Bform2p}.

\begin{remark}\rm
Note that the subspaces $\mc{F}_B^{(0)}$ and $\mc{F}^{(1)}_B$ are not invariant under the action of $\mf{H}_B$ defined via \eqref{HB}. For example, consider the vector $\phi_1\ket{0}_B\in\mc{F}_B^{(0)}$, then
\[
H_1^B\phi_1\ket{0}_B=\frac{1}{2}\left(\phi_{-1}\phi_0-\phi_0\phi_{-1}\right)\phi_1\ket{0}_B=\phi_0\ket{0}_B=\ket{1}_B\in\mc{F}^{(1)}_B\;.
\]
On the bosonic side of the correspondence we have according to \eqref{sigmaB} that
\[
\phi_1\ket{0}_B\mapsto \bra 0 e^{H^B(p)}\phi_1\ket{0}_B+\tfrac{1}{\sqrt{2}}\bra 1e^{H^B(p)}\phi_1\ket{0}_B=\frac{2p_1}{\sqrt{2}}\bra 1 H^B_1\phi_1\ket{0}_B=2p_1/\sqrt{2}\;.
\]
Hence, employing \eqref{BFtypeB} and \eqref{heisB2p} we arrive at $\frac{1}{2}\frac{\partial}{\partial p_1}(2p_1/\sqrt{2})=1/\sqrt{2}=\sigma_B(\ket{1}_B)$.
\end{remark}

\subsection{The asymmetric six-vertex model on the half-infinite lattice}\label{subsec:half6v}
We now briefly discuss the asymmetric six-vertex model on the half-infinite lattice. This will prepare our discussion of the boson-fermion correspondence for type B in terms of the combinatorics of lattice models. 

\begin{figure}
\[\begin{array}{c@{\hspace{30pt}}c}
\scalebox{0.5}{
\begin{tikzpicture}
  
  \draw (0,0)--(7,7);
  \draw (-1,1)--(6,8);
  \draw (-1,3)--(4,8);
  \draw (-1,5)--(2,8);
  \draw (-1,7)--(1,9);

  \draw (0,0)--(-1,1);
  \draw (1,1)--(-1,3);
  \draw (2,2)--(-1,5);
  \draw (3,3)--(-1,7);
  \draw (4,4)--(0,8);
  \draw (5,5)--(1,9);
  \draw (6,6)--(4,8);
  \draw (7,7)--(6,8);

  \draw[red, line width=0.5mm] (7,7)--(10,10);
  \draw[red, line width=0.5mm] (6,8)--(9,11);
  \draw[red, line width=0.5mm] (4,8)--(5,9);
  \draw[red, line width=0.5mm] (2,8)--(4,10);
  \draw[red, line width=0.5mm] (1,9)--(2,10);

  \draw[red, line width=0.5mm] (4,8)--(2,10);
  \draw[red, line width=0.5mm] (6,8)--(4,10);
  \draw[red, line width=0.5mm] (8,8)--(7,9);
  \draw[red, line width=0.5mm] (9,9)--(8,10);
  \draw[red, line width=0.5mm] (10,10)--(9,11);
  
  \fill[red, opacity=0.3, rotate around={45:(2,8)}] (2,8) rectangle (2+1.41421,8+1.41421);
  \fill[red, opacity=0.3, rotate around={45:(3,7)}] (3,7) rectangle (3+1.41421,7+1.41421);
  \fill[red, opacity=0.3, rotate around={45:(4,8)}] (4,8) rectangle (4+1.41421,8+1.41421);
  \fill[red, opacity=0.3, rotate around={45:(5,7)}] (5,7) rectangle (5+1.41421,7+1.41421);
  \fill[red, opacity=0.3, rotate around={45:(7,7)}] (7,7) rectangle (7+1.41421,7+1.41421);
  \fill[red, opacity=0.3, rotate around={45:(8,8)}] (8,8) rectangle (8+1.41421,8+1.41421);
  \fill[red, opacity=0.3, rotate around={45:(9,9)}] (9,9) rectangle (9+1.41421,9+1.41421);
  
  \draw[fill=white] (0,8) circle (.15);
  \draw[fill=white] (1,9) circle (.15);
  \draw[fill=black] (2,8) circle (.15);
  \draw[fill=black] (3,7) circle (.15);
  \draw[fill=white] (4,8) circle (.15);
  \draw[fill=black] (5,7) circle (.15);
  \draw[fill=white] (6,8) circle (.15);
  \draw[fill=black] (7,7) circle (.15);
  \draw[fill=white] (8,8) circle (.15);
  \draw[fill=white] (9,9) circle (.15);
  \draw[fill=white] (10,10) circle (.15);
  
  \draw[fill=white] (0,8) circle (.15);
  \draw[fill=white] (1,9) circle (.15);
  \draw[fill=white] (2,10) circle (.15);
  \draw[fill=red] (3,9) circle (.15);
  \draw[fill=white] (4,10) circle (.15);
  \draw[fill=red] (5,9) circle (.15);
  \draw[fill=red] (6,8) circle (.15);
  \draw[fill=white] (7,9) circle (.15);
  \draw[fill=white] (8,10) circle (.15);
  \draw[fill=white] (9,11) circle (.15);
  \draw[fill=red] (10,10) circle (.15);

  \draw (0,0)--(10,0);
  \draw (0,-2)--(10,-2);
  
  \draw[red, line width=0.5mm] (2,0)--(2,-1)--(3,-1)--(3,-2);
  \draw[red, line width=0.5mm] (3,0)--(3,-1)--(5,-1)--(5,-2);
  \draw[red, line width=0.5mm] (5,0)--(5,-1)--(6,-1)--(6,-2);
  \draw[red, line width=0.5mm] (7,0)--(7,-1)--(10,-1)--(10,-2);
  
  \draw[fill=white] (0,0) circle (.15);
  \draw[fill=white] (1,0) circle (.15);
  \draw[fill=black] (2,0) circle (.15);
  \draw[fill=black] (3,0) circle (.15);
  \draw[fill=white] (4,0) circle (.15);
  \draw[fill=black] (5,0) circle (.15);
  \draw[fill=white] (6,0) circle (.15);
  \draw[fill=black] (7,0) circle (.15);
  \draw[fill=white] (8,0) circle (.15);
  \draw[fill=white] (9,0) circle (.15);
  \draw[fill=white] (10,0) circle (.15);

  \draw[fill=white] (0,-2) circle (.15);
  \draw[fill=white] (1,-2) circle (.15);
  \draw[fill=white] (2,-2) circle (.15);
  \draw[fill=red] (3,-2) circle (.15);
  \draw[fill=white] (4,-2) circle (.15);
  \draw[fill=red] (5,-2) circle (.15);
  \draw[fill=red] (6,-2) circle (.15);
  \draw[fill=white] (7,-2) circle (.15);
  \draw[fill=white] (8,-2) circle (.15);
  \draw[fill=white] (9,-2) circle (.15);
  \draw[fill=red] (10,-2) circle (.15);
\end{tikzpicture}}
&
\scalebox{0.5}{
\begin{tikzpicture}
  
  \draw (0,0)--(7,7);
  \draw (-1,1)--(6,8);
  \draw (-1,3)--(4,8);
  \draw (-1,5)--(2,8);
  \draw (-1,7)--(1,9);

  \draw (0,0)--(-1,1);
  \draw (1,1)--(-1,3);
  \draw (2,2)--(-1,5);
  \draw (3,3)--(-1,7);
  \draw (4,4)--(0,8);
  \draw (5,5)--(1,9);
  \draw (6,6)--(4,8);
  \draw (7,7)--(6,8);

  \draw[red, line width=0.5mm] (7,7)--(9,9);
  \draw[red, line width=0.5mm] (6,8)--(8,10);
  \draw[red, line width=0.5mm] (2,8)--(3,9);
  \draw[red, line width=0.5mm] (1,9)--(2,10);
  \draw[red, line width=0.5mm] (-1,9)--(1,11);
  
  \draw[red, line width=0.5mm] (0,8)--(-1,9);
  \draw[red, line width=0.5mm] (1,9)--(0,10);
  \draw[red, line width=0.5mm] (4,8)--(1,11);
  \draw[red, line width=0.5mm] (8,8)--(7,9);
  \draw[red, line width=0.5mm] (9,9)--(8,10);
  
  \fill[red, opacity=0.3, rotate around={45:(0,8)}] (0,8) rectangle (0+1.41421,8+1.41421);
  \fill[red, opacity=0.3, rotate around={45:(1,9)}] (1,9) rectangle (1+1.41421,9+1.41421);
  \fill[red, opacity=0.3, rotate around={45:(2,8)}] (2,8) rectangle (2+1.41421,8+1.41421);
  \fill[red, opacity=0.3, rotate around={45:(3,7)}] (3,7) rectangle (3+1.41421,7+1.41421);
  \fill[red, opacity=0.3, rotate around={45:(7,7)}] (7,7) rectangle (7+1.41421,7+1.41421);
  \fill[red, opacity=0.3, rotate around={45:(8,8)}] (8,8) rectangle (8+1.41421,8+1.41421);
  
  \draw[fill=lightgray] (0,8) circle (.15);
  \draw[fill=white] (1,9) circle (.15);
  \draw[fill=black] (2,8) circle (.15);
  \draw[fill=black] (3,7) circle (.15);
  \draw[fill=white] (4,8) circle (.15);
  \draw[fill=black] (5,7) circle (.15);
  \draw[fill=white] (6,8) circle (.15);
  \draw[fill=black] (7,7) circle (.15);
  \draw[fill=white] (8,8) circle (.15);
  \draw[fill=white] (9,9) circle (.15);
  
  \draw[fill=lightgray] (0,10) circle (.15);
  \draw[fill=white] (1,11) circle (.15);
  \draw[fill=red] (2,10) circle (.15);
  \draw[fill=red] (3,9) circle (.15);
  \draw[fill=red] (4,8) circle (.15);
  \draw[fill=red] (5,7) circle (.15);
  \draw[fill=white] (6,8) circle (.15);
  \draw[fill=white] (7,9) circle (.15);
  \draw[fill=white] (8,10) circle (.15);
  \draw[fill=red] (9,9) circle (.15);

  \draw (0,0)--(10,0);
  \draw (0,-2)--(10,-2);
  
  \draw[red, line width=0.5mm] (-1,-1)--(2,-1)--(2,-2);
  \draw[red, line width=0.5mm] (2,0)--(2,-1)--(3,-1)--(3,-2);
  \draw[red, line width=0.5mm] (3,0)--(3,-1)--(4,-1)--(4,-2);
  \draw[red, line width=0.5mm] (5,0)--(5,-1)--(5,-1)--(5,-2);
  \draw[red, line width=0.5mm] (7,0)--(7,-1)--(9,-1)--(9,-2);
  
  \draw[fill=lightgray] (0,0) circle (.15);
  \draw[fill=white] (1,0) circle (.15);
  \draw[fill=black] (2,0) circle (.15);
  \draw[fill=black] (3,0) circle (.15);
  \draw[fill=white] (4,0) circle (.15);
  \draw[fill=black] (5,0) circle (.15);
  \draw[fill=white] (6,0) circle (.15);
  \draw[fill=black] (7,0) circle (.15);
  \draw[fill=white] (8,0) circle (.15);
  \draw[fill=white] (9,0) circle (.15);
  \draw[fill=white] (10,0) circle (.15);

  \draw[fill=lightgray] (0,-2) circle (.15);
  \draw[fill=white] (1,-2) circle (.15);
  \draw[fill=red] (2,-2) circle (.15);
  \draw[fill=red] (3,-2) circle (.15);
  \draw[fill=red] (4,-2) circle (.15);
  \draw[fill=red] (5,-2) circle (.15);
  \draw[fill=white] (6,-2) circle (.15);
  \draw[fill=white] (7,-2) circle (.15);
  \draw[fill=white] (8,-2) circle (.15);
  \draw[fill=red] (9,-2) circle (.15);
  \draw[fill=white] (10,-2) circle (.15);
\end{tikzpicture}}
\end{array}\]
\caption{Lattice row configurations on the (positive) half-infinite lattice for the A and B-operator.}
\end{figure}
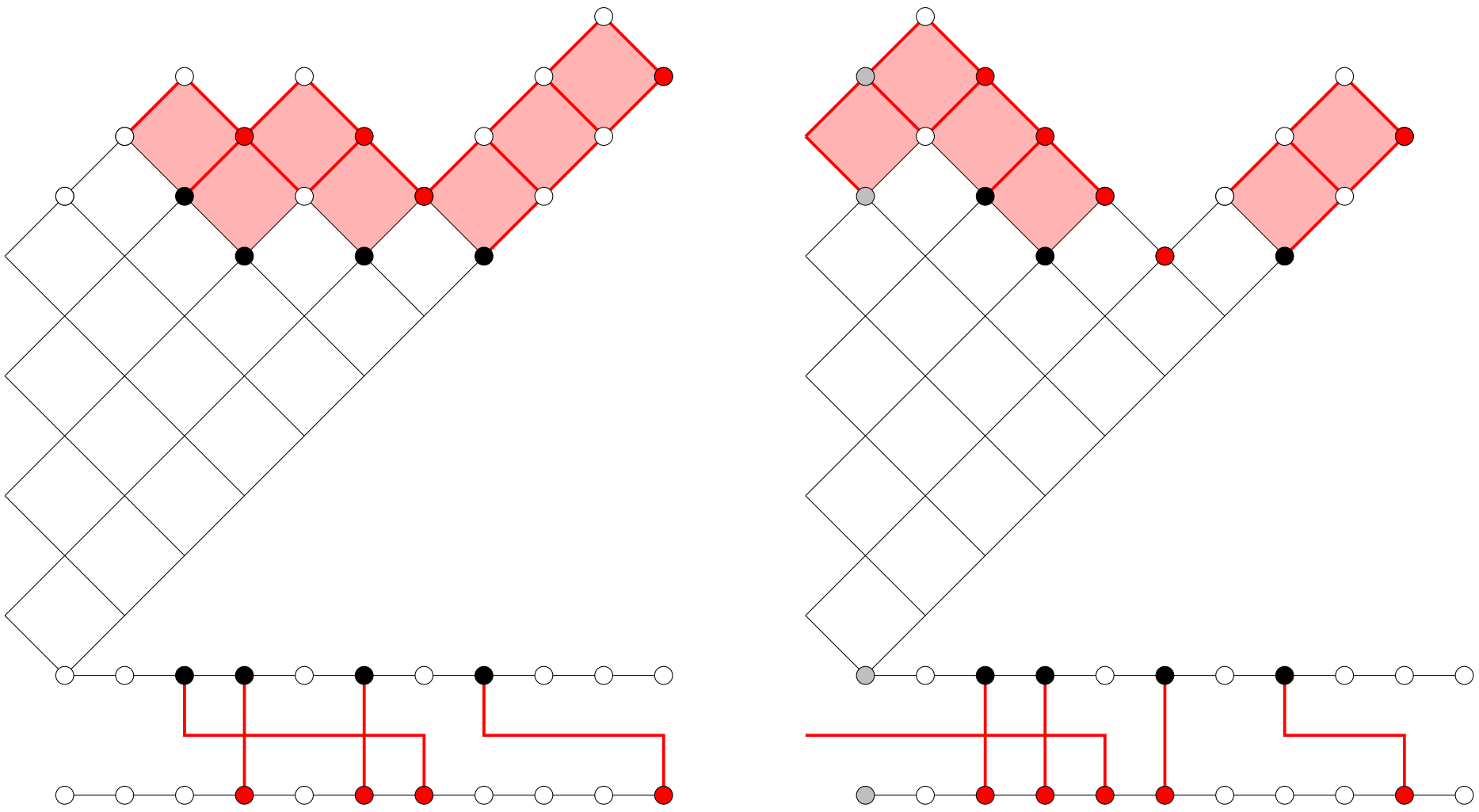

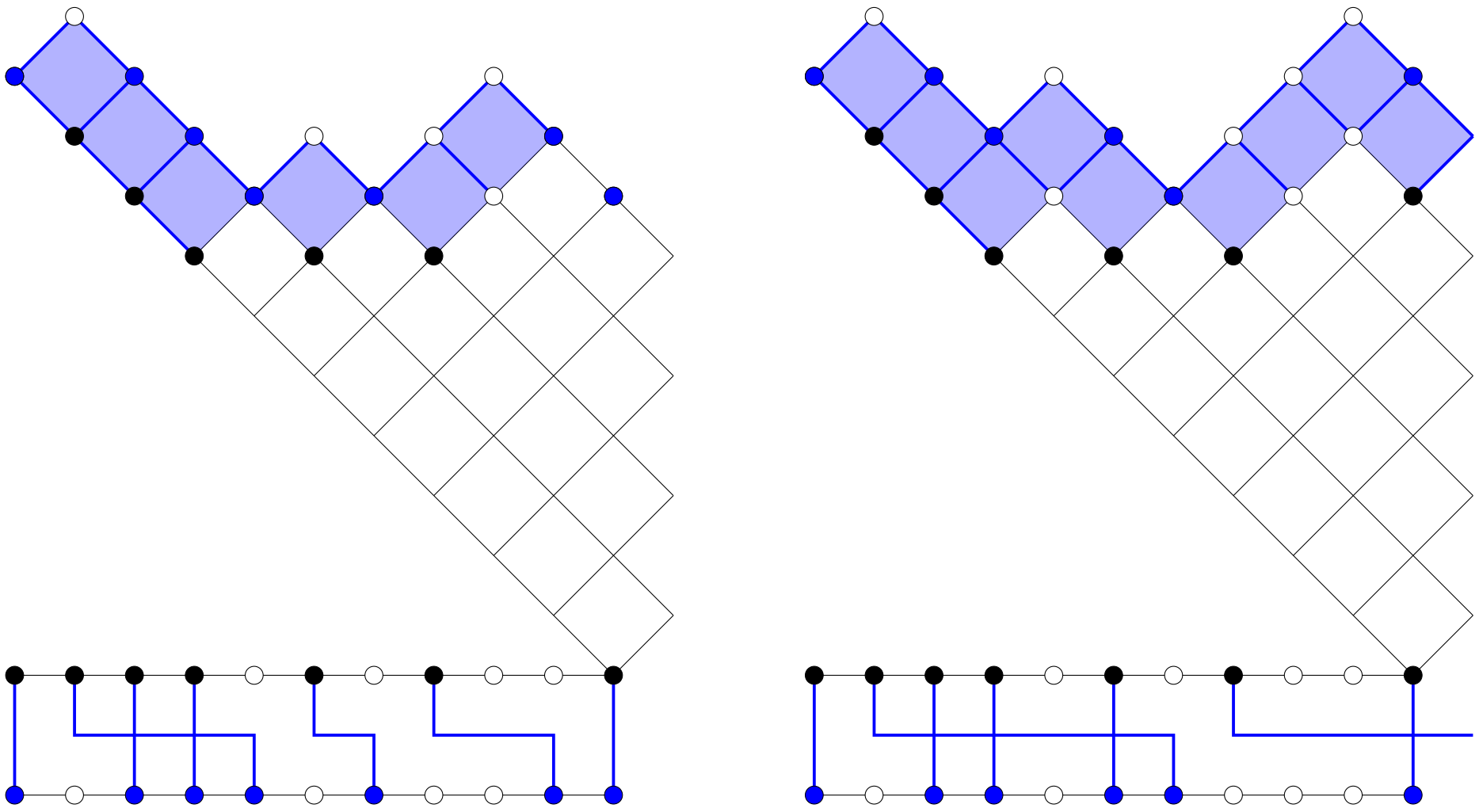
\begin{figure}
\[\begin{array}{c@{\hspace{30pt}}c}
\scalebox{0.5}{
\begin{tikzpicture}
  
  \draw (0,0)--(-7,7);
  \draw (1,1)--(-6,8);
  \draw (1,3)--(-4,8);
  \draw (1,5)--(-2,8);
  \draw (1,7)--(-1,9);

  \draw (0,0)--(1,1);
  \draw (-1,1)--(1,3);
  \draw (-2,2)--(1,5);
  \draw (-3,3)--(1,7);
  \draw (-4,4)--(0,8);
  \draw (-5,5)--(-1,9);
  \draw (-6,6)--(-4,8);
  \draw (-7,7)--(-6,8);

  \draw[blue, line width=0.5mm] (-7,7)--(-10,10);
  \draw[blue, line width=0.5mm] (-6,8)--(-9,11);
  \draw[blue, line width=0.5mm] (-4,8)--(-5,9);
  \draw[blue, line width=0.5mm] (-2,8)--(-3,9);
  \draw[blue, line width=0.5mm] (-1,9)--(-2,10);

  \draw[blue, line width=0.5mm] (-4,8)--(-2,10);
  \draw[blue, line width=0.5mm] (-6,8)--(-5,9);
  \draw[blue, line width=0.5mm] (-8,8)--(-7,9);
  \draw[blue, line width=0.5mm] (-9,9)--(-8,10);
  \draw[blue, line width=0.5mm] (-10,10)--(-9,11);
  
  \fill[blue, opacity=0.3, rotate around={45:(-2,8)}] (-2,8) rectangle (-2+1.41421,8+1.41421);
  \fill[blue, opacity=0.3, rotate around={45:(-3,7)}] (-3,7) rectangle (-3+1.41421,7+1.41421);
  \fill[blue, opacity=0.3, rotate around={45:(-5,7)}] (-5,7) rectangle (-5+1.41421,7+1.41421);
  \fill[blue, opacity=0.3, rotate around={45:(-7,7)}] (-7,7) rectangle (-7+1.41421,7+1.41421);
  \fill[blue, opacity=0.3, rotate around={45:(-8,8)}] (-8,8) rectangle (-8+1.41421,8+1.41421);
  \fill[blue, opacity=0.3, rotate around={45:(-9,9)}] (-9,9) rectangle (-9+1.41421,9+1.41421);
  
  \draw[fill=black] (0,8) circle (.15);
  \draw[fill=white] (-1,9) circle (.15);
  \draw[fill=white] (-2,8) circle (.15);
  \draw[fill=black] (-3,7) circle (.15);
  \draw[fill=white] (-4,8) circle (.15);
  \draw[fill=black] (-5,7) circle (.15);
  \draw[fill=white] (-6,8) circle (.15);
  \draw[fill=black] (-7,7) circle (.15);
  \draw[fill=black] (-8,8) circle (.15);
  \draw[fill=black] (-9,9) circle (.15);
  \draw[fill=black] (-10,10) circle (.15);
  
  \draw[fill=blue] (0,8) circle (.15);
  \draw[fill=blue] (-1,9) circle (.15);
  \draw[fill=white] (-2,10) circle (.15);
  \draw[fill=white] (-3,9) circle (.15);
  \draw[fill=blue] (-4,8) circle (.15);
  \draw[fill=white] (-5,9) circle (.15);
  \draw[fill=blue] (-6,8) circle (.15);
  \draw[fill=blue] (-7,9) circle (.15);
  \draw[fill=blue] (-8,10) circle (.15);
  \draw[fill=white] (-9,11) circle (.15);
  \draw[fill=blue] (-10,10) circle (.15);

  \draw (0,0)--(-10,0);
  \draw (0,-2)--(-10,-2);
  
  \draw[blue, line width=0.5mm] (0,0)--(0,-2);
  \draw[blue, line width=0.5mm] (-3,0)--(-3,-1)--(-1,-1)--(-1,-2);
  \draw[blue, line width=0.5mm] (-5,0)--(-5,-1)--(-4,-1)--(-4,-2);
  \draw[blue, line width=0.5mm] (-7,0)--(-7,-1)--(-6,-1)--(-6,-2);
  \draw[blue, line width=0.5mm] (-8,0)--(-8,-1)--(-7,-1)--(-7,-2);
  \draw[blue, line width=0.5mm] (-9,0)--(-9,-1)--(-8,-1)--(-8,-2);
  \draw[blue, line width=0.5mm] (-10,0)--(-10,-2);
  
  \draw[fill=black] (0,0) circle (.15);
  \draw[fill=white] (-1,0) circle (.15);
  \draw[fill=white] (-2,0) circle (.15);
  \draw[fill=black] (-3,0) circle (.15);
  \draw[fill=white] (-4,0) circle (.15);
  \draw[fill=black] (-5,0) circle (.15);
  \draw[fill=white] (-6,0) circle (.15);
  \draw[fill=black] (-7,0) circle (.15);
  \draw[fill=black] (-8,0) circle (.15);
  \draw[fill=black] (-9,0) circle (.15);
  \draw[fill=black] (-10,0) circle (.15);

  \draw[fill=blue] (0,-2) circle (.15);
  \draw[fill=blue] (-1,-2) circle (.15);
  \draw[fill=white] (-2,-2) circle (.15);
  \draw[fill=white] (-3,-2) circle (.15);
  \draw[fill=blue] (-4,-2) circle (.15);
  \draw[fill=white] (-5,-2) circle (.15);
  \draw[fill=blue] (-6,-2) circle (.15);
  \draw[fill=blue] (-7,-2) circle (.15);
  \draw[fill=blue] (-8,-2) circle (.15);
  \draw[fill=white] (-9,-2) circle (.15);
  \draw[fill=blue] (-10,-2) circle (.15);
\end{tikzpicture}}
&
\scalebox{0.5}{
\begin{tikzpicture}
  
  \draw (0,0)--(-7,7);
  \draw (1,1)--(-6,8);
  \draw (1,3)--(-4,8);
  \draw (1,5)--(-2,8);
  \draw (1,7)--(-1,9);

  \draw (0,0)--(1,1);
  \draw (-1,1)--(1,3);
  \draw (-2,2)--(1,5);
  \draw (-3,3)--(1,7);
  \draw (-4,4)--(0,8);
  \draw (-5,5)--(-1,9);
  \draw (-6,6)--(-4,8);
  \draw (-7,7)--(-6,8);

  \draw[blue, line width=0.5mm] (-7,7)--(-10,10);
  \draw[blue, line width=0.5mm] (-6,8)--(-9,11);
  \draw[blue, line width=0.5mm] (-4,8)--(-6,10);
  \draw[blue, line width=0.5mm] (-2,8)--(-3,9);
  \draw[blue, line width=0.5mm] (-1,9)--(-2,10);
  \draw[blue, line width=0.5mm] (1,9)--(-1,11);
  
  \draw[blue, line width=0.5mm] (0,8)--(1,9);
  \draw[blue, line width=0.5mm] (-1,9)--(0,10);
  \draw[blue, line width=0.5mm] (-4,8)--(-1,11);
  \draw[blue, line width=0.5mm] (-6,8)--(-5,9);
  \draw[blue, line width=0.5mm] (-8,8)--(-6,10);
  \draw[blue, line width=0.5mm] (-9,9)--(-8,10);
  \draw[blue, line width=0.5mm] (-10,10)--(-9,11);
  
  \fill[blue, opacity=0.3, rotate around={45:(0,8)}] (0,8) rectangle (0+1.41421,8+1.41421);
  \fill[blue, opacity=0.3, rotate around={45:(-1,9)}] (-1,9) rectangle (-1+1.41421,9+1.41421);
  \fill[blue, opacity=0.3, rotate around={45:(-2,8)}] (-2,8) rectangle (-2+1.41421,8+1.41421);
  \fill[blue, opacity=0.3, rotate around={45:(-3,7)}] (-3,7) rectangle (-3+1.41421,7+1.41421);
  \fill[blue, opacity=0.3, rotate around={45:(-5,7)}] (-5,7) rectangle (-5+1.41421,7+1.41421);
  \fill[blue, opacity=0.3, rotate around={45:(-6,8)}] (-6,8) rectangle (-6+1.41421,8+1.41421);
  \fill[blue, opacity=0.3, rotate around={45:(-7,7)}] (-7,7) rectangle (-7+1.41421,7+1.41421);
  \fill[blue, opacity=0.3, rotate around={45:(-8,8)}] (-8,8) rectangle (-8+1.41421,8+1.41421);
  \fill[blue, opacity=0.3, rotate around={45:(-9,9)}] (-9,9) rectangle (-9+1.41421,9+1.41421);
  
  \draw[fill=black] (0,8) circle (.15);
  \draw[fill=white] (-1,9) circle (.15);
  \draw[fill=white] (-2,8) circle (.15);
  \draw[fill=black] (-3,7) circle (.15);
  \draw[fill=white] (-4,8) circle (.15);
  \draw[fill=black] (-5,7) circle (.15);
  \draw[fill=white] (-6,8) circle (.15);
  \draw[fill=black] (-7,7) circle (.15);
  \draw[fill=black] (-8,8) circle (.15);
  \draw[fill=black] (-9,9) circle (.15);
  \draw[fill=black] (-10,10) circle (.15);
  
  \draw[fill=blue] (0,10) circle (.15);
  \draw[fill=white] (-1,11) circle (.15);
  \draw[fill=white] (-2,10) circle (.15);
  \draw[fill=white] (-3,9) circle (.15);
  \draw[fill=blue] (-4,8) circle (.15);
  \draw[fill=blue] (-5,9) circle (.15);
  \draw[fill=white] (-6,10) circle (.15);
  \draw[fill=blue] (-7,9) circle (.15);
  \draw[fill=blue] (-8,10) circle (.15);
  \draw[fill=white] (-9,11) circle (.15);
  \draw[fill=blue] (-10,10) circle (.15);

  \draw (0,0)--(-10,0);
  \draw (0,-2)--(-10,-2);
  
  \draw[blue, line width=0.5mm] (0,0)--(0,-1)--(1,-1);
  \draw[blue, line width=0.5mm] (-3,0)--(-3,-1)--(0,-1)--(0,-2);
  \draw[blue, line width=0.5mm] (-5,0)--(-5,-1)--(-4,-1)--(-4,-2);
  \draw[blue, line width=0.5mm] (-7,0)--(-7,-1)--(-5,-1)--(-5,-2);
  \draw[blue, line width=0.5mm] (-8,0)--(-8,-1)--(-7,-1)--(-7,-2);
  \draw[blue, line width=0.5mm] (-9,0)--(-9,-1)--(-8,-1)--(-8,-2);
  \draw[blue, line width=0.5mm] (-10,0)--(-10,-2);

  \draw[fill=black] (0,0) circle (.15);
  \draw[fill=white] (-1,0) circle (.15);
  \draw[fill=white] (-2,0) circle (.15);
  \draw[fill=black] (-3,0) circle (.15);
  \draw[fill=white] (-4,0) circle (.15);
  \draw[fill=black] (-5,0) circle (.15);
  \draw[fill=white] (-6,0) circle (.15);
  \draw[fill=black] (-7,0) circle (.15);
  \draw[fill=black] (-8,0) circle (.15);
  \draw[fill=black] (-9,0) circle (.15);
  \draw[fill=black] (-10,0) circle (.15);

  \draw[fill=blue] (0,-2) circle (.15);
  \draw[fill=white] (-1,-2) circle (.15);
  \draw[fill=white] (-2,-2) circle (.15);
  \draw[fill=white] (-3,-2) circle (.15);
  \draw[fill=blue] (-4,-2) circle (.15);
  \draw[fill=blue] (-5,-2) circle (.15);
  \draw[fill=white] (-6,-2) circle (.15);
  \draw[fill=blue] (-7,-2) circle (.15);
  \draw[fill=blue] (-8,-2) circle (.15);
  \draw[fill=white] (-9,-2) circle (.15);
  \draw[fill=blue] (-10,-2) circle (.15);
\end{tikzpicture}}
\end{array}\]
\caption{Lattice row configurations on the (negative) half-infinite lattice for the A and C-operator.}
\end{figure}


Denote by $R(z)$ the specialisation of the R-matrix $R(\omega)$ introduced in \eqref{6vconfig} and \eqref{Rmatrix} with Boltzmann weights \eqref{omegaweights} where we now set $a=b=z$ for $z$ an indeterminate.  Let $A(z)$ and $B(z)$, $C(z)$ be the corresponding specialisation of the entries $A$ and $B,C$ introduced in \eqref{ABCD} for the finite lattice. We extend these operators to the positive (and negative) half-infinite lattice similarly to the case of type A where we considered doubly infinite Maya diagrams. Namely, given a strict partition $\lambda$ use the corresponding half-infinite Maya diagram where the black go-stones are at positions $\lambda_i>0$. We use the go-stones of this Maya diagram as in type A to fix the values on the top edges of individual vertex configurations, where we label the lattice columns by positive integers from left to right. For lattice columns $i\in\N$ with $i\gg 1$ we again fix the vertex configuration to be $\emptyvertex$ which has Boltzmann weight 1. The difference with the type A correspondence discussed previously is that as we can now have two possible boundary conditions on the left horizontal edge giving rise to lattice row configurations corresponding to the $A$ or the $B$-operator.

Therefore, we define in $\End\mc{F}^{(0)}_B\otimes\Bbbk[\![z]\!]$ the operators
\begin{equation}\label{ABplus}
    A^+(z)\ket{\lambda}_B=\sum_{\mu}\;\ket{\mu}_B\,\langle\mu|A(z)|\lambda\rangle\qquad\text{and}\qquad
    B^+(z)\ket{\lambda}_B=\sum_{\mu}\;\ket{\mu}_B\,\langle\mu|B(z)|\lambda\rangle\;,
\end{equation}
where the sums run respectively over all strict partitions $\mu\in\SP$ such that  $\langle\mu|A(z)|\lambda\rangle$ and $\langle\mu|B(z)|\lambda\rangle$ are nonzero 
on a finite lattice with sufficiently large $n\gg1$. Here we use the standard convention again to denote by $\bra{\lambda}$ the dual basis vectors with respect to the vectors $\ket{\lambda}$ for all $\lambda\in\SP$. 

In words, both matrix elements, $\langle\mu|A(z)|\lambda\rangle$ and $\langle\mu|B(z)|\lambda\rangle$, are sums over all allowed single row six-vertex configurations where the boundary conditions on the top are fixed by the half-Maya diagram associated with $\lambda$ and at the bottom by the one associated with $\mu$. The horizontal boundary condition on the left edge is a white go-stone for $A$ and a black go-stone for $B$.

Due to the chosen boundary conditions at $+\infty$ the matrix elements do not depend on the choice of $n$ as long as it is large enough. Note that both sums in \eqref{ABplus} are infinite, but using the formal power series expansions
\[
A^+(z)=\sum_{r\ge 0}z^rA^+_r\qquad\text{and}\qquad
B^+(z)=\sum_{r\ge 0}z^rB^+_r
\]
each coefficient $A^+_r$ or $B^+_r$ is a well-defined operator in $\End\mc{F}^{(0)}_B$ involving only finite sums.

\begin{remark}\rm
As in type A we can formulate the definition using the language of co-limits: in the category of vector spaces consider the direct system $(V^{\otimes n},\jmath'_n)_{n\in\N}$ where
\[
\jmath'_n:V^{\otimes n}\to V^{\otimes(n+1)},\qquad w\mapsto w\otimes v_\circ\;.
\]
Denote by $V^{\frac{\infty}{2}}$ its co-limit. We claim that  $V^{\frac{\infty}{2}}\cong\mc{F}_B^{(0)}$ as vector spaces, where we identify elements in $V^{\frac{\infty}{2}}$ with (positive) half-Maya diagrams in the obvious manner and map them to the basis vectors $\ket{\lambda}_B$ defined in \eqref{Bketbra} with the parts $\lambda_i$ being the position of the black go-stones in the half-Maya diagram. Fix $r>0$ and two strict partitions $\mu,\lambda$. We have seen for the finite lattice that the matrix element $\bra{\lambda}A_r\ket{\mu}$ vanishes unless $\lambda/\mu$ is a broken rim hook of length $r$. Thus, setting $n\gg\mu_1+r$ we will only encounter lattice row configurations for the $A$-operator which have the vertex $\emptyvertex$ occurring in columns $i>\mu_1+r$. Using the natural embedding $V^{\otimes n}\hookrightarrow V^{\frac{\infty}{2}}$ we then define the matrix element $\langle\mu|A_r|\lambda\rangle$ to coincide with the matrix element from the finite lattice where $\lambda_1\le\mu_1+r$. The discussion for the $B$-operator is along similar lines.
\end{remark}

For the negative lattice $\Z_{<0}$ we define analogously the operators $A^-(z)$ and $C^-(z)$ in $\End\mc{F}^{(0)}_B\otimes\Bbbk[\![z]\!]$, the difference being that given a strict partition $\lambda_1>\ldots>\lambda_r>0 $ we now identify $\bra\lambda_B$ with the negative half-infinite Maya diagram which has white go-stones at positions $-\lambda_i$.  For lattice columns with position $\ll-1$ we fix the vertex configuration to be $\vertical$ which has Boltzmann weight 1 in \eqref{omegaweights}.

The chosen boundary conditions ensure that any allowed lattice is `locally finite', i.e. that we can always find $n\in\N$ large enough to embed the configuration into one for a finite lattice. Thus, we can employ Lemma \ref{lem:hcbosons} to obtain the following explicit expressions in terms of hard-core bosons \eqref{hcbosons}. 
\begin{lemma}
    Denote by $A^+,B^+$ and $A^-,C^-$ the operators on the (strictly) positive and negative lattice, respectively. Then we have in terms of hard-core bosons
\begin{gather}\label{A+2hcbosons}
    A^+(z)=1+\sum_{r\ge 1}2^r\sum_{0<i_1<j_1<\ldots<i_r<j_r}z^{j_1-i_1+\cdots+j_r-i_r}\sigma^-_{i_1}\sigma^+_{j_1}\cdots\sigma^-_{i_r}\sigma^+_{j_r}\\
    B^+(z)=\sum_{r\ge 1}2^r\sum_{0< j_1<\ldots<i_r<j_r}z^{j_1+j_2-i_2+\cdots+j_r-i_r}\sigma^+_{j_1}\sigma^-_{i_2}\sigma^+_{j_2}\cdots\sigma^-_{i_r}\sigma^+_{j_r}
\end{gather}
and
\begin{gather}\label{A-2hcbosons}
    A^-(z)=1+\sum_{r\ge 1}2^r\sum_{i_1<j_1<\ldots<i_r<j_r<0}z^{j_1-i_1+\cdots+j_r-i_r}\sigma^-_{i_1}\sigma^+_{j_1}\cdots\sigma^-_{i_r}\sigma^+_{j_r}\\
    C^-(z)= \sum_{r\ge 1}2^r\sum_{i_1<j_1<\ldots<i_r<0}z^{j_1-i_1+\cdots+j_{r-1}-i_{r-1}+n-i_r}\sigma^-_{i_1}\sigma^+_{j_1}\cdots\sigma^{+}_{j_{r-1}}\sigma^-_{i_r}\;.
\end{gather}
\end{lemma}

Finally, we will require also the `adjoint vertex models' with Boltzmann weights \eqref{Rperp_a=b} from Remark \ref{rmk:perp}. The latter will be used (as in the type A case) to describe the action of the differential operators $q^\Perp_n\in\End\Gamma$ and enter the definition of the second half-vertex operator in \eqref{Q&Qperp2p}. We shall denote the extension of the operators $A^\perp,B^\perp$ from the finite lattice to the positive half-infinite lattice by $\tilde A^{+}$, $\tilde B^{+}$ and the extension of $A^\perp,C^\perp$ to the negative half-infinite lattice by $\tilde A^{-}$, $\tilde C^{-}$. In all four cases we keep the same boundary conditions at $+\infty$ and $-\infty$ as described previously: in lattice columns labelled with $i\gg 1$ we only allow vertices of type $\emptyvertex$ to occur, while for columns with $i\ll -1$ we restrict to vertices of type $\vertical$. This ensures as in the previous case, that these operators are well-defined elements of $\End\mc{F}_B^{(0)}$.

\subsection{The type-B correspondence via the asymmetric six-vertex model}
We now restate the boson-fermion correspondence of type B \eqref{sigmaB} discussed in the previous section in terms of the six-vertex model. 

Recall from our discussion for the finite lattice that it was possible to introduce some arbitrary central element (a `twist parameter') in front of the $B$-operator and $C$-operator; see \eqref{eq:A+B} and \eqref{eq:A+C}. Let $\X_0:\mc{F}_B\to\mc{F}_B$ be the operator defined via
\[
\X_0(a\phi_{\lambda_1}\cdots\phi_{\lambda_r}\ket{0}_B\oplus b\phi_{\mu_1}\cdots\phi_{\mu_s}\ket{1}_B)=
b\phi_{\mu_1}\cdots\phi_{\mu_s}\ket{0}_B\oplus a\phi_{\lambda_1}\cdots\phi_{\lambda_r}\ket{1}_B
\]
for all $\lambda,\mu\in\SP$ with $\lambda_r,\mu_s>0$ and $a,b\in\Q$. In other words, $\X_0$ acts on a basis vector $\ket{\lambda}_B$ as $\X_0\ket{\lambda}_B=(-1)^{\ell(\lambda)}\phi_0\ket{\lambda}_B$ where we recall that $\ell(\lambda)$ is the number of nonzero parts in $\lambda$.
\begin{proposition}\label{prop:BFQrational}
Consider the morphism of $\mf{H}_B$-modules $\sigma_B:\mc{F}_B^{(0)}\oplus\mc{F}^{(1)}_B\to\Gamma_\Q\oplus\frac{1}{\sqrt{2}}\Gamma_\Q$ from \eqref{sigmaB}. Then
\begin{equation}\label{A+B2Q}
    \sigma_B\circ(A^{+}(z)+\X_0B^+(z))= Q(z)\circ\sigma_B
\quad\text{and}\quad
\sigma_B\circ(\tilde A^{+}(z)+\X_0\tilde B^+(z))= Q^\Perp(z)\circ\sigma_B\;.
\end{equation}
Here $Q(z),Q^\Perp(z)$ are the half-vertex operators defined in \eqref{Q&Qperp2p}. 
\end{proposition}
Note that unlike in type A the transfer matrices on the left hand side of \eqref{A+B2Q} cannot be expressed in a straightforward manner as a single exponential operator involving the neutral fermion operators from \eqref{HB} due to the presence of the `twist operator' $\X_0$ which changes charge sectors.

\begin{proof} Let $\q$ be a central element, which commutes with the $A$ and $B$-operators as in \eqref{eq:A+B}. Using the bijection between a row configuration of the six-vertex model and a disconnected ribbon diagram from the finite lattice, it follows that for each fixed $r>0$ we have
\[
(A^+_r+\q B^+_r)\ket{\mu}_B=\sum_{\lambda}2^{\#\lambda/\mu}\q^{\ell(\lambda)-\ell(\mu)}\ket{\lambda}_B
\]
where the sums run over all strict partitions $\lambda\in\SP$ such that $\lambda/\mu$ is a broken rim hook of length $r$. Recalling the known expansion \cite[III.8, Eq (8.15)]{Macdonald:symmetric}
\begin{equation}\label{PPieri}
q_rP_\mu=\sum_\lambda 2^{\#\lambda/\mu}P_\lambda
\end{equation}
in $\Gamma_\Q$ the assertion now follows when applying the boson-fermion correspondence $\sigma_B$ which maps $\ket{\lambda}_B$ to $2^{\ell(\lambda)/2}P_\lambda=2^{-\ell(\lambda)/2}Q_\lambda$ if we set $\q=\X_0$. Namely, the sum in the product expansion \eqref{PPieri} splits into two parts, one with $\ell(\lambda)=\ell(\mu)$ corresponding to the row configurations of the $A$-operator and another with $\ell(\lambda)=\ell(\mu)+1$ corresponding to the row configurations of the $B$-operator. Since in the latter case the length of the partition $\lambda$ increases by one compared to the length of $\mu$, we obtain an extra factor of $1/\sqrt{2}$. Under the boson-fermion correspondence this amounts to a change of charge sectors, either from $\mc{F}_B^{(0)}$ to $\mc{F}^{(1)}_B$ or vice versa depending on whether $\ell(\mu)$ is even or odd.

For the adjoint operator $\tilde A^+(z)+\tilde\q\tilde B^+(z)$ we use the Boltzmann weights from \eqref{Rperp_a=b} and recall that $A^\perp,B^\perp$ remove broken rim hooks from a given shifted Young diagram to find that
\[
(\tilde A^+_r+\tilde\q\tilde B^+_r)\ket{\lambda}_B=\sum_{\mu}2^{\#\lambda/\mu}\tilde\q^{\ell(\lambda)-\ell(\mu)}\ket{\mu}_B\;,
\]
where the sum now runs over all $\mu\in\SP$ such that $\lambda/\mu$ is a broken rim hook of length $r$. We compare this expansion with the action of the differential operator $q^\Perp_r$ on the bosonic side. It follows from $\langle P_\lambda,Q_\mu\rangle_B=\delta_{\lambda\mu}$ that we have 
\begin{equation}\label{QPieri}
q^\Perp_r(Q_\lambda)=\sum_\mu 2^{\#\lambda/\mu}Q_\mu,
\end{equation}
where the sum again runs over all $\mu\in\SP$ such that $\lambda/\mu$ is a broken rim hook of length $r$. Both expansions match if we again set $\tilde\q=\X_0$ as a row configuration of the $\tilde B^+$-operator corresponds to removing a part of the partition $\lambda$, i.e. precisely when $\ell(\lambda)-\ell(\mu)=1$.
\end{proof}

\subsection{The type B boson-fermion correspondence over the integers}
We now state an `integral' version of the type B correspondence for the algebra $\h_B\subset\End\cR_B$ from Lemma \ref{lem:heisB} using the characteristic map $\op{ch}_B:\cR_B\to\Gamma$ defined in the introduction; see the paragraph before Equation \eqref{Q}. To this end we need to introduce a different basis in the fermionic Fock space to match the different conventions from \cite{jing1991vertex} and \cite[III.8]{Macdonald:symmetric} when defining neutral (Majorana) fermions. When working over the base $\Q(\sqrt{2})$ this new basis is just a different normalisation of the basis vectors \eqref{Bketbra} but involves powers of $\sqrt{2}$. The somewhat subtle technical point is that the `fermionic' vertex operator $\phi(z)=\sum_{n\in\Z}z^n\phi_n$ for the Clifford algebra $\mc{C}_B$ with relations \eqref{Majorana} changes charge sectors in $\mc{F}^{(0)}_B\oplus\mc{F}^{(1)}_B\cong\Gamma_\Q\oplus\frac{1}{\sqrt{2}}\Gamma_\Q$, while the `bosonic' vertex operator $\Phi(z)=Q(z)Q^\Perp(-z^{-1})$ with the half-vertex operators $Q,Q^\Perp$ as defined in \eqref{Q&Qperp2p}  following \cite{Macdonald:symmetric} does not. In particular, note that $\Phi_0^2=1$ and that in the bosonic representation we have $\Phi_0.1=\sum_{n\ge 0}(-1)^nq_nq^\Perp_n.1=q_0q_0^\Perp .1=1$. Thus, we can restrict ourselves to the charge sector $\mc{F}_B^{(0)}$ in what follows.

That is, we now consider instead the Clifford algebra with the `renormalised' relations (c.f. \eqref{Majorana})
\begin{equation}\label{Majorana2}
\Phi_i\Phi_j+\Phi_j\Phi_i=(-1)^i2\delta_{i+j,0}\;.
\end{equation}
Along analogous lines as before define the corresponding Fock space and its dual which, by abuse of notation, we denote by the same symbols $\mc{F}^{(0)}_B$ and $\mc{\tilde F}^{(0)}_B$ as used previously, but now consider them as free $\Bbbk$-modules where $\Bbbk$ is a commutative  unital and associative ring localised at the powers of $2$. (The main example we have in mind is $\Bbbk=\Z\left[\frac{1}{2}\right]$, the integers localised at 2.) For $\lambda\in\SP$ we now set
\begin{equation}\label{Bketbra2}\ket{\lambda}_B=\Phi_{\lambda_1}\cdots\Phi_{\lambda_r}\ket{0}\in\mc{F}^{(0)}_B
\end{equation}
and denote by ${}_B\bra{\lambda}$ its dual basis in $\mc{\tilde F}^{(0)}_B$ with the canonical pairing $\mc{\tilde F}^{(0)}_B\otimes\mc{F}^{(0)}_B\to\Bbbk$ defined as $\langle \lambda|\mu\rangle_B=\delta_{\lambda\mu}$ for all $\lambda,\mu\in\SP$. 

As before we identify the basis vectors $\ket{\lambda}_B$ with half-Maya diagrams, where the positions of the black go-stones are given by the parts $\lambda_i$. For the negative half-lattice we instead consider half-Maya diagrams where the positions of the white go-stones are given by $-\lambda_i$. %

\begin{theorem}\label{thm:BFQint}
Set $\Gamma_\Bbbk=\Gamma\otimes_\Z\Bbbk$, where $\Bbbk=\Z\left[\frac{1}{2}\right]$. The following maps $\sigma^{(0)}_B:\mc{F}_B^{(0)}\to\Gamma_\Bbbk$ and 
$\tilde\sigma^{(0)}_B:\mc{\tilde F}^{(0)}_B\to\Gamma_\Bbbk$ given by 
\begin{equation}
\ket{\lambda}_B\mapsto \bra{0}\prod_{i>0}(\tilde A^{+}(x_i)+\tfrac{1}{2}\tilde B^+(x_i))\ket{\lambda}_B=P_\lambda(x)
\end{equation}
and
\begin{equation}
{}_B\bra{\lambda}\mapsto \bra{\lambda}\prod_{i>0}(A^{+}(x_i)+ B^+(x_i))\ket{0}_B=Q_\lambda(x)
\;
\end{equation} 
define isomorphisms of $\h_B$-modules, respectively. That is, we have the identities
\begin{equation}\label{6v2Q}
    \sigma^{(0)}_B\circ(A^{+}(z)+ B^+(z))= Q(z)\circ\sigma^{(0)}_B
    \quad\text{and}\quad
  \sigma^{(0)}_B \circ(\tilde A^+(z)+\tfrac{1}{2}\,\tilde B^+(z))= Q^\Perp(z)\circ\sigma^{(0)}_B\;.   
\end{equation}
Alternatively, using the operators on the negative half-line we have that 
\begin{gather}
\ket{\lambda}_B\mapsto \bra{\lambda}\prod_{i>0}(A^{-}(x_i)+2x_i C^-(x_i))\ket{0}_B=P_{\lambda}(x)\\
{}_B\bra{\lambda}\mapsto 
\bra{0}\prod_{i>0}(\tilde A^{-}(x_i)+x_i\tilde C^-(x_i))\ket{\lambda}_B
=Q_{\lambda}(x)
\end{gather}
and
\begin{gather}
\sigma^{(0)}_B\circ(A^{-}(z)+ 2zC^-(z))= Q(z)\circ\sigma^{(0)}_B\;,\qquad
  \sigma^{(0)}_B \circ(\tilde A^-(z)+z\tilde C^-(z))= Q^\Perp(z)\circ\sigma^{(0)}_B\;. 
\end{gather}
\end{theorem}

\begin{remark}\rm
    Note that in contrast to the $\mf{H}_B$ action defined via \eqref{HB} on $\mc{F}_B$, the action of the integral twisted Heisenberg algebra $\h_B$ via the asymmetric six-vertex model leaves the charge 0 sector $\mc{F}_B^{(0)}$ invariant.
\end{remark}

\begin{proof}
Define the following isomorphisms of $\Bbbk$-modules $\sigma^{(0)}_B:\mc{F}_B^{(0)}\to\Gamma_\Bbbk$ and 
$\tilde\sigma^{(0)}_B:\mc{\tilde F}^{(0)}_B\to\Gamma_\Bbbk$, 
\begin{equation}\label{sigmaBk}
\ket{\lambda}_B\mapsto P_\lambda=2^{-\ell(\lambda)}Q_\lambda
\qquad\text{and}\qquad
{}_B\bra{\lambda}\mapsto Q_\lambda
\;,
\end{equation} 
respectively. By construction both maps are $\Bbbk$-module isomorphisms, since the sets $\{\ket\lambda~:~\lambda\in\SP\}$ and $\{P_\lambda~:~\lambda\in\SP\}$ are respectively a basis in $\mc{F}^{(0)}_B$ and $\Gamma_\Bbbk$ (provided we localise at the powers of $2$) and are obviously in bijection. Similarly, the sets $\{\bra\lambda~:~\lambda\in\SP\}$ and $\{Q_\lambda~:~\lambda\in\SP\}$ are respectively a basis in $\mc{\tilde F}^{(0)}_B$ and $\Gamma_\Bbbk$. 

Comparing the Pieri rules \eqref{PPieri} and \eqref{QPieri} with the combinatorial action of the Yang-Baxter operators from Lemma \ref{lem:AandB} along lines completely analogous to those discussed previously when proving Proposition \ref{prop:BFQrational}, one arrives at \eqref{6v2Q}.

The operator identities in \eqref{6v2Q} imply that both maps are $\h_B$-module isomorphisms. 

It remains to show that the maps can be written as the stated partition functions of the asymmetric six-vertex model. To this end recall the generalised Cauchy identity \cite[III.8, Eq (3.18)]{Macdonald:symmetric},
\[
\prod_{i>0}Q(x_i)=\prod_{i,j>0}\frac{1+x_iy_j}{1-x_iy_j}=\sum_{\lambda\in\SP}P_\lambda(x)Q_\lambda(y)\;.
\]
Using the identities \eqref{6v2Q} then completes the proof.
\end{proof}

Both operators, $\bQ^+(z)=A^+(z)+B^+(z)$ and $\bQ^-(z)=A^-(z)+2zC^-(z)$, are related by a simple transformation in the vertex configurations when using the graphical calculus; see Lemma \ref{lem:AandC}. Namely, if we swap white and black go-stones on the top and at the bottom of the vertex configurations and reverse the direction of the lattice,
\begin{equation}\label{vertex_reversal}
\emptyvertex\;\leftrightarrow\;\vertical\;,\qquad 
\fullvertex\;\leftrightarrow\;\horizontal\;,\qquad
\turndown\;\leftrightarrow\;\turnup\;,
\end{equation}
then we find that the row configurations of $\bQ^+$ are mapped onto those of $\bQ^-$. Hence, we shall restrict ourselves for the remainder of this section to discussing $\bQ=\bQ^+$.

\begin{corollary}
Let $\lambda,\mu$ be strict partitions (with all parts nonzero) then we have that
	\begin{equation}
\bra{\lambda} \prod_{i>0}\bQ(z_i) \ket{\mu}_B 
:=\bra{0}\Phi_{-\lambda_\ell}\cdots\Phi_{-\lambda_1}\prod_{i>0}\bQ(z_i)\,\Phi_{\mu_1}\cdots\Phi_{\mu_k}\ket{0}
=Q_{\lambda/\mu}(z)\;.
	\end{equation}
\end{corollary}

\begin{proof}
Let $n>0$ be arbitrary but fixed. Then it follows from Theorem \ref{thm:BFQint} that (for notational simplicity we denote $\sigma^{(0)}_B$ simply by $\sigma_B$ and abbreviate $\Phi_{\mu_1}\cdots\Phi_{\mu_k}\ket{0}=\ket{\mu}_B$)
\begin{multline*}
\bQ(z_1)\cdots\bQ(z_n)\ket{\mu}_B=\sigma_B^{-1}\left(\sum_{\nu}Q_\nu(z)P_\nu P_\mu\right)
=\sum_{\lambda}\sigma_B^{-1}\left(\sum_{\nu}Q_\nu(z)f_{\mu\nu}^\lambda P_\lambda\right)
=\sum_\lambda Q_{\lambda/\mu}(z)\ket{\lambda}_B\;.
\end{multline*}
Here we have used the known Cauchy identity \cite[III.8]{Macdonald:symmetric}
\[
Q(z_1)\cdots Q(z_n)=\sum_\nu Q_\nu(z)P_\nu,
\]
where the sum runs over all strict partitions, as well as the identities 
\[
P_\nu P_\mu=\sum_\lambda f^\lambda_{\mu\nu}P_\lambda
\qquad\text{ and }\qquad
Q_{\lambda/\mu}(z)=\sum_{\nu}f_{\mu\nu}^\lambda Q_\nu(z) \;.
\]
The latter equalities can both be found in \cite[III.8]{Macdonald:symmetric}. As the skew Schur $Q$-polynomials are stable we can take the (projective) limit of the identity and the assertion then follows.
\end{proof}

\begin{remark}\rm
We note that an alternative combinatorial proof is possible by employing the bijection between the six-vertex lattice configurations and shifted skew tableaux discussed for the finite lattice. Because of the boundary conditions imposed at $\infty$ we have that for each fixed $\lambda$ and $\mu$ there exists an $n\gg1$ such that in columns (of the infinite lattice) greater than $n$ only the vertices $\emptyvertex$ occur. Thus, the discussion reduces to the previous case of the finite lattice.
\end{remark}
Similar to our earlier discussion for type A, we can also turn  $\sigma^{(0)}_B$ from Theorem \ref{thm:BFQint} into a ring isomorphism provided we define the product on $\mc{F}_B^{(0)}$ as follows:
    \begin{equation}\label{Bstar}
    \ket{\alpha}_B*\ket{\beta}_B:=2^{-\ell(\alpha)}\op{Pf}(\mathbf{Q}_{(\alpha_i,\alpha_j)})\ket{\beta}_B,\qquad\forall\alpha,\beta\in\SP\;,
    \end{equation}
    where for $m>n\ge 0$ we set    $$\mathbf{Q}_{(m,n)}=\mathbf{Q}_m\mathbf{Q}_n+2\sum_{i=1}^n(-1)^i\mathbf{Q}_{m+i}\mathbf{Q}_{n-i},\qquad\mathbf{Q}(z)=A^+(z)+B^+(z)=\sum_{n\ge 0}z^n\mathbf{Q}_n\;$$
    and the operators $A^+,B^+$ are defined in \eqref{ABplus}. For $m\le n$ we define $\mathbf{Q}_{(m,n)}=-\mathbf{Q}_{(n,m)}$. This mimicks the definition on the bosonic side; compare with \cite[III.8, Eq. (8.10)]{Macdonald:symmetric}.
\begin{corollary}\label{cor:ringB}
    The ring $(\mc{F}_B^{(0)},*)$ is isomorphic to $\cR_B\otimes_\Z\Bbbk$.
\end{corollary}

\begin{proof}
Recall from the introduction that the characteristic map $\op{ch}_B:\cR_B\to\Gamma$ maps the module \eqref{qmodule} to $q_\mu\in\Gamma$. The latter functions generate the ring $\Gamma$ and, in particular, Schur's Q-functions defined in \eqref{SchursQ} have an expression as Pfaffian, see \cite[III.8, Eq. 8.10]{Macdonald:symmetric} and references therein, which is precisely the one we used for defining the operator $\mathbf{Q}_\alpha=\op{Pf}(\mathbf{Q}_{(\alpha_i,\alpha_j)})$. Therefore, it follows by construction and from Theorem \ref{thm:BFQint} that $\sigma^{(0)}_B\circ\mathbf{Q}_\alpha=Q_\alpha\circ\sigma^{(0)}_B$ for all $\alpha\in\SP$. Since Schur's Q-functions form a basis this proves that $\sigma^{(0)}_B$ is a ring isomorphism $\mc{F}_B^{(0)}\to\Gamma_\Bbbk$ with respect to the product \eqref{Bstar}. Thus, if we define $\op{ch}'_B:\cR_B\otimes_\Z\Bbbk\to\Gamma_\Bbbk$ by
\[
\op{ch}'_B:\;M^\mu\mapsto 2^{-\ell(\mu)}\;\ket{\mu_1}_B*\cdots*\ket{\mu_\ell}_B\;,
\]
with $M^\mu$ being the module \eqref{qmodule}, then the diagram
\begin{equation}\label{BFcdB}
\begin{tikzcd}[sep=large]
\mc{R}_B\otimes_\Z\Bbbk \arrow[d,"\op{ch}_B'",swap] \arrow[dr,"\op{ch}_B"]&\\
\mc{F}_B^{(0)}\arrow[r,"\sigma^{(0)}_B",swap] & \Gamma_\Bbbk
\end{tikzcd}
\end{equation}
commutes. Hence, $\op{ch}'_B$ is a ring isomorphism.
\end{proof}

\begin{example}\label{ex:SchurQproduct}\rm
Let $\alpha = (2,1)$. Then matrix appearing in~\eqref{Bstar} reads
\[
(\mathbf{Q}_{(\alpha_i,\alpha_j)})_{1\le i,j\le 2}
= \begin{bmatrix} \mathbf{Q}_{(2,2)} & \mathbf{Q}_{(2,1)} \\ \mathbf{Q}_{(1,2)} & \mathbf{Q}_{(1,1)}\end{bmatrix}
= \begin{bmatrix} 0 & \mathbf{Q}_2\mathbf{Q}_1 - 2\mathbf{Q}_3\mathbf{Q}_0
\\ -\mathbf{Q}_2\mathbf{Q}_1 + 2\mathbf{Q}_3\mathbf{Q}_0 & 0\end{bmatrix}\;.
\]
This is a skew-symmetric matrix whose Pfaffian is $\mathbf{Q}_2\mathbf{Q}_1 - 2\mathbf{Q}_3\mathbf{Q}_0$. Hence,
\[
\ket{\lambda}*\ket{\lambda} = (\mathbf{Q}_2\mathbf{Q}_1 - 2\mathbf{Q}_3\mathbf{Q}_0)\ket{\lambda},
\]
so by Corollary~\ref{cor:ringB}, for any strict partition $\mu$, the coefficient of $Q_\mu$ in $Q_\lambda^2$ equals
\[
\bra{\mu}\mathbf{Q}_2\mathbf{Q}_1\ket{\lambda} - 2\bra{\mu}\mathbf{Q}_3\mathbf{Q}_0\ket{\lambda}.
\]
Each matrix element corresponds to a two-row configuration of the asymmetric six-vertex model on the semi-infinite lattice. Their computation via the graphical clculus of the lattice model is dispalyed in Figure~\ref{fig:schurQ-product}. Summing up the contributions from both matrix elements gives $Q_{(2,1)}^2 = 4Q_{(4,2)}$. This can be verified against the known product rule for Schur's Q-functions, which for example can be found in \cite{Stembridge89}.

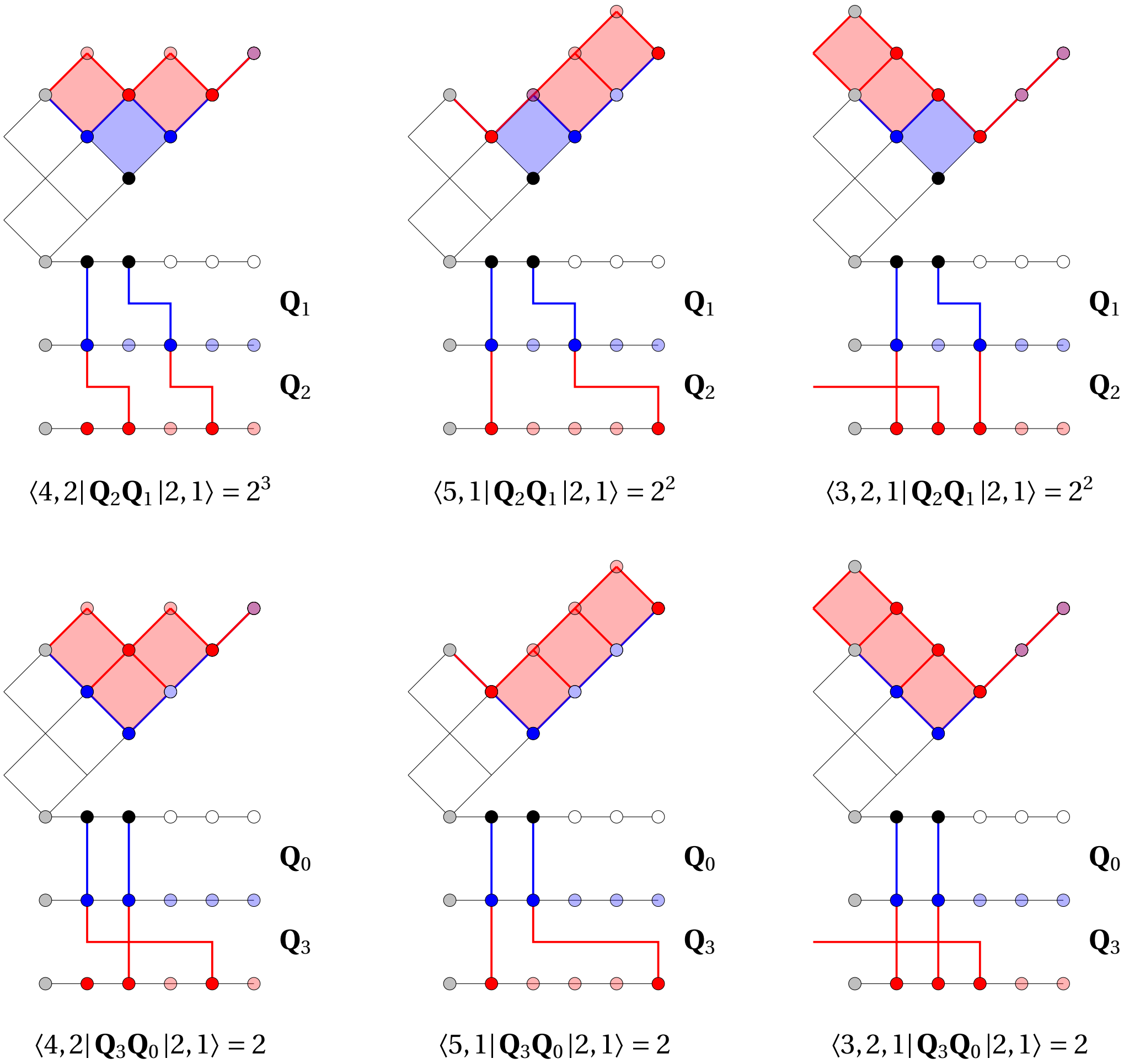
\begin{figure}
\[\begin{array}{c@{\hspace{30pt}}c@{\hspace{30pt}}c}
\scalebox{0.5}{
\begin{tikzpicture}
  
  \draw (0,0)--(5,5);
  \draw (-1,1)--(1,3);
  \draw (-1,3)--(0,4);

  \draw (0,0)--(-1,1);
  \draw (1,1)--(-1,3);
  \draw (2,2)--(0,4);

  \draw[blue, line width=0.5mm] (0,4)--(1,3);
  \draw[blue, line width=0.5mm] (1,3)--(2,4);
  \draw[blue, line width=0.5mm] (2,4)--(3,3);
  \draw[blue, line width=0.5mm] (3,3)--(5,5);

  \draw[red, line width=0.5mm] (0,4)--(1,5);
  \draw[red, line width=0.5mm] (1,5)--(2,4);
  \draw[red, line width=0.5mm] (2,4)--(3,5);
  \draw[red, line width=0.5mm] (3,5)--(4,4);
  \draw[red, line width=0.5mm] (4,4)--(5,5);
  
  \fill[red, opacity=0.3, rotate around={45:(1,3)}] (1,3) rectangle (1+1.41421,3+1.41421);
  \fill[blue, opacity=0.3, rotate around={45:(2,2)}] (2,2) rectangle (2+1.41421,2+1.41421);
  \fill[red, opacity=0.3, rotate around={45:(3,3)}] (3,3) rectangle (3+1.41421,3+1.41421);
  
  \draw[fill=lightgray] (0,4) circle (.15);
  \draw[fill=black] (1,3) circle (.15);
  \draw[fill=black] (2,2) circle (.15);
  \draw[fill=white] (3,3) circle (.15);
  \draw[fill=white] (4,4) circle (.15);
  \draw[fill=white] (5,5) circle (.15);
  
  \draw[fill=blue] (1,3) circle (.15);
  \draw[fill=blue, fill opacity=0.3] (2,4) circle (.15);
  \draw[fill=blue] (3,3) circle (.15);
  \draw[fill=blue, fill opacity=0.3] (4,4) circle (.15);
  \draw[fill=blue, fill opacity=0.3] (5,5) circle (.15);
  
  \draw[fill=red, fill opacity=0.3] (1,5) circle (.15);
  \draw[fill=red] (2,4) circle (.15);
  \draw[fill=red, fill opacity=0.3] (3,5) circle (.15);
  \draw[fill=red] (4,4) circle (.15);
  \draw[fill=red, fill opacity=0.3] (5,5) circle (.15);
  
  \draw (0,0)--(5,0);
  \draw (0,-2)--(5,-2);
  \draw (0,-4)--(5,-4);
  
  \draw[blue, line width=0.5mm] (1,0)--(1,-2);
  \draw[blue, line width=0.5mm] (2,0)--(2,-1)--(3,-1)--(3,-2);
  \draw[red, line width=0.5mm] (1,-2)--(1,-3)--(2,-3)--(2,-4);
  \draw[red, line width=0.5mm] (3,-2)--(3,-3)--(4,-3)--(4,-4);
  
  \draw[fill=lightgray] (0,0) circle (.15);
  \draw[fill=black] (1,0) circle (.15);
  \draw[fill=black] (2,0) circle (.15);
  \draw[fill=white] (3,0) circle (.15);
  \draw[fill=white] (4,0) circle (.15);
  \draw[fill=white] (5,0) circle (.15);
  
  \draw[fill=lightgray] (0,-2) circle (.15);
  \draw[fill=blue] (1,-2) circle (.15);
  \draw[fill=blue, fill opacity=0.3] (2,-2) circle (.15);
  \draw[fill=blue] (3,-2) circle (.15);
  \draw[fill=blue, fill opacity=0.3] (4,-2) circle (.15);
  \draw[fill=blue, fill opacity=0.3] (5,-2) circle (.15);
  
  \draw[fill=lightgray] (0,-4) circle (.15);
  \draw[fill=red] (1,-4) circle (.15);
  \draw[fill=red] (2,-4) circle (.15);
  \draw[fill=red, fill opacity=0.3] (3,-4) circle (.15);
  \draw[fill=red] (4,-4) circle (.15);
  \draw[fill=red, fill opacity=0.3] (5,-4) circle (.15);
  
  \node at (6,-1) {{\huge $\mathbf{Q}_1$}};
  \node at (6,-3) {{\huge $\mathbf{Q}_2$}};
  \node at (2.5,-5.5) {{\huge $\bra{4,2}\mathbf{Q}_2\mathbf{Q}_1\ket{2,1}=2^3$}};
\end{tikzpicture}}
&
\scalebox{0.5}{
\begin{tikzpicture}
  
  \draw (0,0)--(5,5);
  \draw (-1,1)--(1,3);
  \draw (-1,3)--(0,4);

  \draw (0,0)--(-1,1);
  \draw (1,1)--(-1,3);
  \draw (2,2)--(0,4);

  \draw[blue, line width=0.5mm] (0,4)--(1,3);
  \draw[blue, line width=0.5mm] (1,3)--(2,4);
  \draw[blue, line width=0.5mm] (2,4)--(3,3);
  \draw[blue, line width=0.5mm] (3,3)--(5,5);

  \draw[red, line width=0.5mm] (0,4)--(1,3);
  \draw[red, line width=0.5mm] (1,3)--(4,6);
  \draw[red, line width=0.5mm] (4,6)--(5,5);
  \draw[red, line width=0.5mm] (3,5)--(4,4);
  
  \fill[blue, opacity=0.3, rotate around={45:(2,2)}] (2,2) rectangle (2+1.41421,2+1.41421);
  \fill[red, opacity=0.3, rotate around={45:(3,3)}] (3,3) rectangle (3+1.41421,3+1.41421);
  \fill[red, opacity=0.3, rotate around={45:(4,4)}] (4,4) rectangle (4+1.41421,4+1.41421);
  
  \draw[fill=lightgray] (0,4) circle (.15);
  \draw[fill=black] (1,3) circle (.15);
  \draw[fill=black] (2,2) circle (.15);
  \draw[fill=white] (3,3) circle (.15);
  \draw[fill=white] (4,4) circle (.15);
  \draw[fill=white] (5,5) circle (.15);
  
  \draw[fill=blue] (1,3) circle (.15);
  \draw[fill=blue, fill opacity=0.3] (2,4) circle (.15);
  \draw[fill=blue] (3,3) circle (.15);
  \draw[fill=blue, fill opacity=0.3] (4,4) circle (.15);
  \draw[fill=blue, fill opacity=0.3] (5,5) circle (.15);
  
  \draw[fill=red] (1,3) circle (.15);
  \draw[fill=red, fill opacity=0.3] (2,4) circle (.15);
  \draw[fill=red, fill opacity=0.3] (3,5) circle (.15);
  \draw[fill=red, fill opacity=0.3] (4,6) circle (.15);
  \draw[fill=red] (5,5) circle (.15);
  
  \draw (0,0)--(5,0);
  \draw (0,-2)--(5,-2);
  \draw (0,-4)--(5,-4);
  
  \draw[blue, line width=0.5mm] (1,0)--(1,-2);
  \draw[blue, line width=0.5mm] (2,0)--(2,-1)--(3,-1)--(3,-2);
  \draw[red, line width=0.5mm] (1,-2)--(1,-4);
  \draw[red, line width=0.5mm] (3,-2)--(3,-3)--(5,-3)--(5,-4);
  
  \draw[fill=lightgray] (0,0) circle (.15);
  \draw[fill=black] (1,0) circle (.15);
  \draw[fill=black] (2,0) circle (.15);
  \draw[fill=white] (3,0) circle (.15);
  \draw[fill=white] (4,0) circle (.15);
  \draw[fill=white] (5,0) circle (.15);
  
  \draw[fill=lightgray] (0,-2) circle (.15);
  \draw[fill=blue] (1,-2) circle (.15);
  \draw[fill=blue, fill opacity=0.3] (2,-2) circle (.15);
  \draw[fill=blue] (3,-2) circle (.15);
  \draw[fill=blue, fill opacity=0.3] (4,-2) circle (.15);
  \draw[fill=blue, fill opacity=0.3] (5,-2) circle (.15);
  
  \draw[fill=lightgray] (0,-4) circle (.15);
  \draw[fill=red] (1,-4) circle (.15);
  \draw[fill=red, fill opacity=0.3] (2,-4) circle (.15);
  \draw[fill=red, fill opacity=0.3] (3,-4) circle (.15);
  \draw[fill=red, fill opacity=0.3] (4,-4) circle (.15);
  \draw[fill=red] (5,-4) circle (.15);
  
  \node at (6,-1) {{\huge $\mathbf{Q}_1$}};
  \node at (6,-3) {{\huge $\mathbf{Q}_2$}};
  \node at (2.5,-5.5) {{\huge $\bra{5,1}\mathbf{Q}_2\mathbf{Q}_1\ket{2,1}=2^2$}};
\end{tikzpicture}}
&
\scalebox{0.5}{
\begin{tikzpicture}
  
  \draw (0,0)--(5,5);
  \draw (-1,1)--(1,3);
  \draw (-1,3)--(0,4);

  \draw (0,0)--(-1,1);
  \draw (1,1)--(-1,3);
  \draw (2,2)--(0,4);

  \draw[blue, line width=0.5mm] (0,4)--(1,3);
  \draw[blue, line width=0.5mm] (1,3)--(2,4);
  \draw[blue, line width=0.5mm] (2,4)--(3,3);
  \draw[blue, line width=0.5mm] (3,3)--(5,5);

  \draw[red, line width=0.5mm] (0,4)--(-1,5);
  \draw[red, line width=0.5mm] (-1,5)--(0,6);
  \draw[red, line width=0.5mm] (0,6)--(3,3);
  \draw[red, line width=0.5mm] (3,3)--(5,5);
  \draw[red, line width=0.5mm] (0,4)--(1,5);
  
  \fill[red, opacity=0.3, rotate around={45:(0,4)}] (0,4) rectangle (0+1.41421,4+1.41421);
  \fill[red, opacity=0.3, rotate around={45:(1,3)}] (1,3) rectangle (1+1.41421,3+1.41421);
  \fill[blue, opacity=0.3, rotate around={45:(2,2)}] (2,2) rectangle (2+1.41421,2+1.41421);
  
  \draw[fill=lightgray] (0,4) circle (.15);
  \draw[fill=black] (1,3) circle (.15);
  \draw[fill=black] (2,2) circle (.15);
  \draw[fill=white] (3,3) circle (.15);
  \draw[fill=white] (4,4) circle (.15);
  \draw[fill=white] (5,5) circle (.15);
  
  \draw[fill=blue] (1,3) circle (.15);
  \draw[fill=blue, fill opacity=0.3] (2,4) circle (.15);
  \draw[fill=blue] (3,3) circle (.15);
  \draw[fill=blue, fill opacity=0.3] (4,4) circle (.15);
  \draw[fill=blue, fill opacity=0.3] (5,5) circle (.15);
  
  \draw[fill=lightgray] (0,6) circle (.15);
  \draw[fill=red] (1,5) circle (.15);
  \draw[fill=red] (2,4) circle (.15);
  \draw[fill=red] (3,3) circle (.15);
  \draw[fill=red, fill opacity=0.3] (4,4) circle (.15);
  \draw[fill=red, fill opacity=0.3] (5,5) circle (.15);
  
  \draw (0,0)--(5,0);
  \draw (0,-2)--(5,-2);
  \draw (0,-4)--(5,-4);
  
  \draw[blue, line width=0.5mm] (1,0)--(1,-2);
  \draw[blue, line width=0.5mm] (2,0)--(2,-1)--(3,-1)--(3,-2);
  \draw[red, line width=0.5mm] (-1,-3)--(1,-3)--(1,-4);
  \draw[red, line width=0.5mm] (1,-2)--(1,-3)--(2,-3)--(2,-4);
  \draw[red, line width=0.5mm] (3,-2)--(3,-4);
  
  \draw[fill=lightgray] (0,0) circle (.15);
  \draw[fill=black] (1,0) circle (.15);
  \draw[fill=black] (2,0) circle (.15);
  \draw[fill=white] (3,0) circle (.15);
  \draw[fill=white] (4,0) circle (.15);
  \draw[fill=white] (5,0) circle (.15);
  
  \draw[fill=lightgray] (0,-2) circle (.15);
  \draw[fill=blue] (1,-2) circle (.15);
  \draw[fill=blue, fill opacity=0.3] (2,-2) circle (.15);
  \draw[fill=blue] (3,-2) circle (.15);
  \draw[fill=blue, fill opacity=0.3] (4,-2) circle (.15);
  \draw[fill=blue, fill opacity=0.3] (5,-2) circle (.15);
  
  \draw[fill=lightgray] (0,-4) circle (.15);
  \draw[fill=red] (1,-4) circle (.15);
  \draw[fill=red] (2,-4) circle (.15);
  \draw[fill=red] (3,-4) circle (.15);
  \draw[fill=red, fill opacity=0.3] (4,-4) circle (.15);
  \draw[fill=red, fill opacity=0.3] (5,-4) circle (.15);
  
  \node at (6,-1) {{\huge $\mathbf{Q}_1$}};
  \node at (6,-3) {{\huge $\mathbf{Q}_2$}};
  \node at (2.5,-5.5) {{\huge $\bra{3,2,1}\mathbf{Q}_2\mathbf{Q}_1\ket{2,1}=2^2$}};
\end{tikzpicture}}
\\\\

\scalebox{0.5}{
\begin{tikzpicture}
  
  \draw (0,0)--(5,5);
  \draw (-1,1)--(1,3);
  \draw (-1,3)--(0,4);

  \draw (0,0)--(-1,1);
  \draw (1,1)--(-1,3);
  \draw (2,2)--(0,4);

  \draw[blue, line width=0.5mm] (0,4)--(2,2);
  \draw[blue, line width=0.5mm] (2,2)--(5,5);

  \draw[red, line width=0.5mm] (0,4)--(1,5);
  \draw[red, line width=0.5mm] (1,5)--(2,4);
  \draw[red, line width=0.5mm] (2,4)--(3,5);
  \draw[red, line width=0.5mm] (3,5)--(4,4);
  \draw[red, line width=0.5mm] (4,4)--(5,5);
  \draw[red, line width=0.5mm] (1,3)--(2,4);
  \draw[red, line width=0.5mm] (2,4)--(3,3);
  
  \fill[red, opacity=0.3, rotate around={45:(1,3)}] (1,3) rectangle (1+1.41421,3+1.41421);
  \fill[red, opacity=0.3, rotate around={45:(2,2)}] (2,2) rectangle (2+1.41421,2+1.41421);
  \fill[red, opacity=0.3, rotate around={45:(3,3)}] (3,3) rectangle (3+1.41421,3+1.41421);
  
  \draw[fill=lightgray] (0,4) circle (.15);
  \draw[fill=black] (1,3) circle (.15);
  \draw[fill=black] (2,2) circle (.15);
  \draw[fill=white] (3,3) circle (.15);
  \draw[fill=white] (4,4) circle (.15);
  \draw[fill=white] (5,5) circle (.15);
  
  \draw[fill=blue] (1,3) circle (.15);
  \draw[fill=blue] (2,2) circle (.15);
  \draw[fill=blue, fill opacity=0.3] (3,3) circle (.15);
  \draw[fill=blue, fill opacity=0.3] (4,4) circle (.15);
  \draw[fill=blue, fill opacity=0.3] (5,5) circle (.15);
  
  \draw[fill=red, fill opacity=0.3] (1,5) circle (.15);
  \draw[fill=red] (2,4) circle (.15);
  \draw[fill=red, fill opacity=0.3] (3,5) circle (.15);
  \draw[fill=red] (4,4) circle (.15);
  \draw[fill=red, fill opacity=0.3] (5,5) circle (.15);
  
  \draw (0,0)--(5,0);
  \draw (0,-2)--(5,-2);
  \draw (0,-4)--(5,-4);
  
  \draw[blue, line width=0.5mm] (1,0)--(1,-2);
  \draw[blue, line width=0.5mm] (2,0)--(2,-2);
  \draw[red, line width=0.5mm] (1,-2)--(1,-3)--(2,-3)--(2,-4);
  \draw[red, line width=0.5mm] (2,-2)--(2,-3)--(4,-3)--(4,-4);
  
  \draw[fill=lightgray] (0,0) circle (.15);
  \draw[fill=black] (1,0) circle (.15);
  \draw[fill=black] (2,0) circle (.15);
  \draw[fill=white] (3,0) circle (.15);
  \draw[fill=white] (4,0) circle (.15);
  \draw[fill=white] (5,0) circle (.15);
  
  \draw[fill=lightgray] (0,-2) circle (.15);
  \draw[fill=blue] (1,-2) circle (.15);
  \draw[fill=blue] (2,-2) circle (.15);
  \draw[fill=blue, fill opacity=0.3] (3,-2) circle (.15);
  \draw[fill=blue, fill opacity=0.3] (4,-2) circle (.15);
  \draw[fill=blue, fill opacity=0.3] (5,-2) circle (.15);
  
  \draw[fill=lightgray] (0,-4) circle (.15);
  \draw[fill=red] (1,-4) circle (.15);
  \draw[fill=red] (2,-4) circle (.15);
  \draw[fill=red, fill opacity=0.3] (3,-4) circle (.15);
  \draw[fill=red] (4,-4) circle (.15);
  \draw[fill=red, fill opacity=0.3] (5,-4) circle (.15);
  
  \node at (6,-1) {{\huge $\mathbf{Q}_0$}};
  \node at (6,-3) {{\huge $\mathbf{Q}_3$}};
  \node at (2.5,-5.5) {{\huge $\bra{4,2}\mathbf{Q}_3\mathbf{Q}_0\ket{2,1}=2$}};
\end{tikzpicture}}
&
\scalebox{0.5}{
\begin{tikzpicture}
  
  \draw (0,0)--(5,5);
  \draw (-1,1)--(1,3);
  \draw (-1,3)--(0,4);

  \draw (0,0)--(-1,1);
  \draw (1,1)--(-1,3);
  \draw (2,2)--(0,4);

  \draw[blue, line width=0.5mm] (0,4)--(2,2);
  \draw[blue, line width=0.5mm] (2,2)--(5,5);

  \draw[red, line width=0.5mm] (0,4)--(1,3);
  \draw[red, line width=0.5mm] (1,3)--(4,6);
  \draw[red, line width=0.5mm] (4,6)--(5,5);
  \draw[red, line width=0.5mm] (2,4)--(3,3);
  \draw[red, line width=0.5mm] (3,5)--(4,4);
  
  \fill[red, opacity=0.3, rotate around={45:(2,2)}] (2,2) rectangle (2+1.41421,2+1.41421);
  \fill[red, opacity=0.3, rotate around={45:(3,3)}] (3,3) rectangle (3+1.41421,3+1.41421);
  \fill[red, opacity=0.3, rotate around={45:(4,4)}] (4,4) rectangle (4+1.41421,4+1.41421);
  
  \draw[fill=lightgray] (0,4) circle (.15);
  \draw[fill=black] (1,3) circle (.15);
  \draw[fill=black] (2,2) circle (.15);
  \draw[fill=white] (3,3) circle (.15);
  \draw[fill=white] (4,4) circle (.15);
  \draw[fill=white] (5,5) circle (.15);
  
  \draw[fill=blue] (1,3) circle (.15);
  \draw[fill=blue] (2,2) circle (.15);
  \draw[fill=blue, fill opacity=0.3] (3,3) circle (.15);
  \draw[fill=blue, fill opacity=0.3] (4,4) circle (.15);
  \draw[fill=blue, fill opacity=0.3] (5,5) circle (.15);
  
  \draw[fill=red] (1,3) circle (.15);
  \draw[fill=red, fill opacity=0.3] (2,4) circle (.15);
  \draw[fill=red, fill opacity=0.3] (3,5) circle (.15);
  \draw[fill=red, fill opacity=0.3] (4,6) circle (.15);
  \draw[fill=red] (5,5) circle (.15);
  
  \draw (0,0)--(5,0);
  \draw (0,-2)--(5,-2);
  \draw (0,-4)--(5,-4);
  
  \draw[blue, line width=0.5mm] (1,0)--(1,-2);
  \draw[blue, line width=0.5mm] (2,0)--(2,-2);
  \draw[red, line width=0.5mm] (1,-2)--(1,-4);
  \draw[red, line width=0.5mm] (2,-2)--(2,-3)--(5,-3)--(5,-4);
  
  \draw[fill=lightgray] (0,0) circle (.15);
  \draw[fill=black] (1,0) circle (.15);
  \draw[fill=black] (2,0) circle (.15);
  \draw[fill=white] (3,0) circle (.15);
  \draw[fill=white] (4,0) circle (.15);
  \draw[fill=white] (5,0) circle (.15);
  
  \draw[fill=lightgray] (0,-2) circle (.15);
  \draw[fill=blue] (1,-2) circle (.15);
  \draw[fill=blue] (2,-2) circle (.15);
  \draw[fill=blue, fill opacity=0.3] (3,-2) circle (.15);
  \draw[fill=blue, fill opacity=0.3] (4,-2) circle (.15);
  \draw[fill=blue, fill opacity=0.3] (5,-2) circle (.15);
  
  \draw[fill=lightgray] (0,-4) circle (.15);
  \draw[fill=red] (1,-4) circle (.15);
  \draw[fill=red, fill opacity=0.3] (2,-4) circle (.15);
  \draw[fill=red, fill opacity=0.3] (3,-4) circle (.15);
  \draw[fill=red, fill opacity=0.3] (4,-4) circle (.15);
  \draw[fill=red] (5,-4) circle (.15);
  
  \node at (6,-1) {{\huge $\mathbf{Q}_0$}};
  \node at (6,-3) {{\huge $\mathbf{Q}_3$}};
  \node at (2.5,-5.5) {{\huge $\bra{5,1}\mathbf{Q}_3\mathbf{Q}_0\ket{2,1}=2$}};
\end{tikzpicture}}
&
\scalebox{0.5}{
\begin{tikzpicture}
  
  \draw (0,0)--(5,5);
  \draw (-1,1)--(1,3);
  \draw (-1,3)--(0,4);

  \draw (0,0)--(-1,1);
  \draw (1,1)--(-1,3);
  \draw (2,2)--(0,4);

  \draw[blue, line width=0.5mm] (0,4)--(2,2);
  \draw[blue, line width=0.5mm] (2,2)--(5,5);

  \draw[red, line width=0.5mm] (0,4)--(-1,5);
  \draw[red, line width=0.5mm] (-1,5)--(0,6);
  \draw[red, line width=0.5mm] (0,6)--(3,3);
  \draw[red, line width=0.5mm] (3,3)--(5,5);
  \draw[red, line width=0.5mm] (0,4)--(1,5);
  \draw[red, line width=0.5mm] (1,3)--(2,4);
  
  \fill[red, opacity=0.3, rotate around={45:(0,4)}] (0,4) rectangle (0+1.41421,4+1.41421);
  \fill[red, opacity=0.3, rotate around={45:(1,3)}] (1,3) rectangle (1+1.41421,3+1.41421);
  \fill[red, opacity=0.3, rotate around={45:(2,2)}] (2,2) rectangle (2+1.41421,2+1.41421);
  
  \draw[fill=lightgray] (0,4) circle (.15);
  \draw[fill=black] (1,3) circle (.15);
  \draw[fill=black] (2,2) circle (.15);
  \draw[fill=white] (3,3) circle (.15);
  \draw[fill=white] (4,4) circle (.15);
  \draw[fill=white] (5,5) circle (.15);
  
  \draw[fill=blue] (1,3) circle (.15);
  \draw[fill=blue] (2,2) circle (.15);
  \draw[fill=blue, fill opacity=0.3] (3,3) circle (.15);
  \draw[fill=blue, fill opacity=0.3] (4,4) circle (.15);
  \draw[fill=blue, fill opacity=0.3] (5,5) circle (.15);
  
  \draw[fill=lightgray] (0,6) circle (.15);
  \draw[fill=red] (1,5) circle (.15);
  \draw[fill=red] (2,4) circle (.15);
  \draw[fill=red] (3,3) circle (.15);
  \draw[fill=red, fill opacity=0.3] (4,4) circle (.15);
  \draw[fill=red, fill opacity=0.3] (5,5) circle (.15);
  
  \draw (0,0)--(5,0);
  \draw (0,-2)--(5,-2);
  \draw (0,-4)--(5,-4);
  
  \draw[blue, line width=0.5mm] (1,0)--(1,-2);
  \draw[blue, line width=0.5mm] (2,0)--(2,-2);
  \draw[red, line width=0.5mm] (-1,-3)--(1,-3)--(1,-4);
  \draw[red, line width=0.5mm] (1,-2)--(1,-3)--(2,-3)--(2,-4);
  \draw[red, line width=0.5mm] (2,-2)--(2,-3)--(3,-3)--(3,-4);
  
  \draw[fill=lightgray] (0,0) circle (.15);
  \draw[fill=black] (1,0) circle (.15);
  \draw[fill=black] (2,0) circle (.15);
  \draw[fill=white] (3,0) circle (.15);
  \draw[fill=white] (4,0) circle (.15);
  \draw[fill=white] (5,0) circle (.15);
  
  \draw[fill=lightgray] (0,-2) circle (.15);
  \draw[fill=blue] (1,-2) circle (.15);
  \draw[fill=blue] (2,-2) circle (.15);
  \draw[fill=blue, fill opacity=0.3] (3,-2) circle (.15);
  \draw[fill=blue, fill opacity=0.3] (4,-2) circle (.15);
  \draw[fill=blue, fill opacity=0.3] (5,-2) circle (.15);
  
  \draw[fill=lightgray] (0,-4) circle (.15);
  \draw[fill=red] (1,-4) circle (.15);
  \draw[fill=red] (2,-4) circle (.15);
  \draw[fill=red] (3,-4) circle (.15);
  \draw[fill=red, fill opacity=0.3] (4,-4) circle (.15);
  \draw[fill=red, fill opacity=0.3] (5,-4) circle (.15);
  
  \node at (6,-1) {{\huge $\mathbf{Q}_0$}};
  \node at (6,-3) {{\huge $\mathbf{Q}_3$}};
  \node at (2.5,-5.5) {{\huge $\bra{3,2,1}\mathbf{Q}_3\mathbf{Q}_0\ket{2,1}=2$}};
  
\end{tikzpicture}}
\end{array}\]
\caption{Computation of the product $Q_{(2,1)}^2 =4 Q_{(4,2)}$ from Example \ref{ex:SchurQproduct}.}
\label{fig:schurQ-product}
\end{figure}

\end{example}
\subsection{Vertex operators for Schur's Q-functions}
Another immediate consequence of Theorem \ref{thm:BFQint} is the following  new combinatorial description of the vertex operator for Schur's Q-functions \eqref{SchursQ}.
\begin{corollary}\label{cor:vertexQ}
We have the following realisation of the neutral (Majorana) fermions \eqref{Majorana2} in terms of the six-vertex lattice model over $\Bbbk=\Z\left[\frac{1}{2}\right]$,
\[
\sigma^{(0)}_B\circ\bQ(z)\bQ^\Perp(-z^{-1})=\B(z)\circ\sigma^{(0)}_B\;,
\]
where $\Phi(z)=Q(z)Q^{\Perp}(-z^{-1})$ is the bosonic vertex operator defined in terms of the twisted Heisenberg algebra $\h_B$ from Lemma \ref{lem:heisB} and $\mathbf{Q}(z)=A^+(z)+B^+(z),\mathbf{Q}^{\Perp}=\tilde A^+(z)+\frac{1}{2}\tilde B^+(z)$ are the transfer matrices of the asymmetric six-vertex model on the semi-infinite lattice.
\end{corollary}

\begin{proof}
    The result is a direct consequence of Theorem \ref{thm:BFQint} which identified the respective transfer matrices $\mathbf{Q}(z),\mathbf{Q}^{\Perp}(z)$ with the half-vertex operators $Q,Q^\Perp$; compare with \eqref{6v2Q}. Applying the known construction of the bosonic vertex operator from e.g. \cite[III.8, Ex.8]{Macdonald:symmetric} the assertion follows.
\end{proof}
\begin{remark}\rm
    To emphasise the difference between our description of the vertex operator and the known one \cite{jing1991vertex} using the representation \eqref{HB} of the twisted Heisenberg algebra, we note that over the rationals $\Bbbk=\Q$ we have the identity (compare with \cite[III.8.Ex.6]{Macdonald:symmetric})
    \[
    \bQ_n=\sum_{\mu\in\OP(n)}2^{\ell(\mu)}H^B_{-\mu}/z_\mu,
    \]
    where $H_{-\mu}^B=H_{-\mu_1}^B H_{-\mu_2}^B\cdots$. The left hand side of this identity is a single sum over the row configurations of the asymmetric six-vertex model, the right hand side involves products of infinite sums in terms of fermions using \eqref{HB}. Thus, the lattice model description provides a significant combinatorial simplification when computing the action of the vertex operator.
\end{remark}
\subsection{The spin-characters of the symmetric group}
The combinatorial computation of spin characters is more involved than the one of linear characters. A first recurrence formula for the computation of spin characters was given by Morris \cite{Morris} and a simplified one by Morris and Olson in \cite{MorrisOlsson}. Here we shall follow the notation and discussion in \cite[III.8, Ex.11]{Macdonald:symmetric} using the following result from {\em loc. cit.}:
\begin{lemma}[Macdonald]\label{lem:Mac}
Let $\lambda\in\SP$ and $m$ be odd. Then
\begin{equation}\label{pPerpQ}
p^{\Perp}_mQ_\lambda=\frac{m}{2}\,\frac{\partial}{\partial p_m}Q_\lambda=\sum_{\mu}\varepsilon(\lambda/\mu)Q_\mu\;,
\end{equation}
where the sum runs over all strict partitions $\mu\in\SP$ such that the difference of the shifted Young diagrams is either 
\begin{itemize}
    \item[(i)] a (connected) border strip of length $m$ in which case $\varepsilon(\lambda/\mu)=(-1)^{\op{ht}(\lambda/\mu)}$, where $\op{ht}(\lambda/\mu)=j-i$ if the strip starts in row $i$ and ends in row $j$;
    \item[(ii)] a `double strip', i.e. there exist $i>j$ such that $m=\lambda_i+\lambda_j$ in which case $\mu$ is the partition with both parts deleted and $\varepsilon(\lambda/\mu)=2(-1)^{j-i-1+\lambda_j}$.
\end{itemize}    
\end{lemma}
N.B. employing the bilinear form \eqref{Bform2p}, which amounts to the relation
\begin{equation}\label{GammaformQ}
\langle Q_\lambda,Q_\mu\rangle_B=2^{\ell(\lambda)}\delta_{\lambda\mu}\;,
\end{equation}
the multiplication rule with respect to power sums is immediately deduced from \eqref{pPerpQ} via $\langle P_\mu,p_m^{\Perp}Q_\lambda\rangle_B=\langle p_m P_\mu,Q_\lambda\rangle_B=\varepsilon(\lambda/\mu)$, where we set $\varepsilon(\lambda/\mu)=0$ unless it is one of the two cases described in Lemma \ref{lem:Mac}.

Using the latter lemma repeatedly, one obtains the following combinatorial formula (see e.g. \cite[III.8,Ex.11c]{Macdonald:symmetric}) for the scalar product $X^\lambda(\mu)=\langle Q_\lambda,p_\mu\rangle_B$ which is a specialisation of Green's polynomials from which the spin character can be obtained via \eqref{p2Q}.
\begin{proposition}[\cite{Morris,MorrisOlsson,Macdonald:symmetric}]\label{prop:spinchar}
Let $\lambda\in\SP(n)$ and $\mu\in\OP(n)$ and set $\ell=\ell(\mu)$. The scalar product 
\begin{equation}\label{Green2phi}
X^\lambda(\mu)=\langle Q_\lambda,p_\mu\rangle_B=
2^{\frac{\ell(\lambda)-\ell(\mu)}{2}}\varepsilon_\lambda\;\varphi^\lambda(\mu)
\end{equation}
is given by
\begin{equation}\label{Green}
X^\lambda(\mu)=\sum_{S}\varepsilon(S)
\end{equation}
where the sum runs over all sequences $S=(\lambda^{(0)},\lambda^{(1)},\ldots,\lambda^{(\ell)})\subset\SP$ such that $S(\lambda^{(i)})/S(\lambda^{(i-1)})$ is either a connected border strip or a double strip containing $\mu_i$ boxes and $\varepsilon(S)=\prod_{i=1}\varepsilon(\lambda^{(i)})/\lambda^{(i-1)})$.
\end{proposition}

In order to compute $X^\lambda(\mu)$ via lattice models, we now introduce a new presentation of the twisted Heisenberg algebra on the fermionic Fock space.
\begin{corollary}\label{cor:Q2H}
We have the following alternative realisation of the twisted Heisenberg algebra \eqref{heisB} over the fermionic Fock space of type B,
\begin{eqnarray}\label{H2Q}
H^B_{-2n-1}=\frac{1}{4}\sum_{i\in\Z}(-1)^{i-1}\Phi_i\Phi_{2n+1-i}
=\bigl(n+\tfrac{1}{2}\bigr)\,\bQ_{2n+1}+\sum_{a=1}^{n}(-1)^{a}\bigl(n-a+\tfrac{1}{2}\bigr)\,\bQ_{a}\bQ_{2n+1-a}\;.
\end{eqnarray}
The analogous expressions hold for $H^B_{2n+1}=(H^B_{-2n-1})^\Perp$ using the adjoint operators $\bQ^\Perp_a$ instead. Vice versa, we have over $\Bbbk=\Q$ that
\begin{equation}\label{Q2H}
    \bQ(z)=\exp\left(\sum_{n\in 2\Z_{\ge 0}+1}\frac{2z^n}{n}H^B_{-n}\right)\qquad\text{and}\qquad
    \bQ^{\Perp}(z)=\exp\left(\sum_{n\in 2\Z_{\ge 0}+1}\frac{2z^n}{n}H^B_{n}\right)\;.
\end{equation}
\end{corollary}
Note that the last identities \eqref{Q2H} realise the transfer matrices of the asymmetric six-vertex model on the semi-infinite lattice in form of an exponential. The analogous result for type A, the double infinite lattice, was discussed in \cite{korff21,Hardt}.
\begin{proof}
Recall from \cite[III.8]{Macdonald:symmetric} the identities $Q(z)Q(-z)=1$ and $Q(-z)Q'(z)=2\sum_{n\ge 0}z^{2n}p_{2n+1}$. Using Theorem \ref{thm:BFQint} it then follows that the operator
    \[
    H^B_{-2n-1}=\frac{1}{2}\sum_{a=0}^{2n}(-1)^{2n-a}(a+1)\bQ_{a+1}\bQ_{2n-a},\qquad\forall n\in\N
    \]
corresponds under the boson-fermion correspondence $\sigma_B^{(0)}:\mc{F}_B^{(0)}\to\Gamma$ to the multiplication by the power sum $p_{2n+1}$. Because $\sigma_B^{(0)}$ is also an isometry (by construction) we have that its adjoint $H^B_{2n+1}=(H_{-2n-1}^B)^{\Perp}$ corresponds to the differential operator $p_{2n+1}^\Perp$ and, thus, the $H^B_n$ for $n$ odd satisfy \eqref{heisB}. The sum can be further simplified to yield the stated expression.

The alternative formulae in terms of the neutral fermions \eqref{Majorana2} then follow by using the known boson-fermion correspondence with \eqref{HB} over $\Q(\sqrt{2})$ and observing that $\sqrt{2}\phi(z)=\Phi(z)$.
\end{proof}

\begin{figure}
\centering
\includegraphics[width=.9\textwidth]{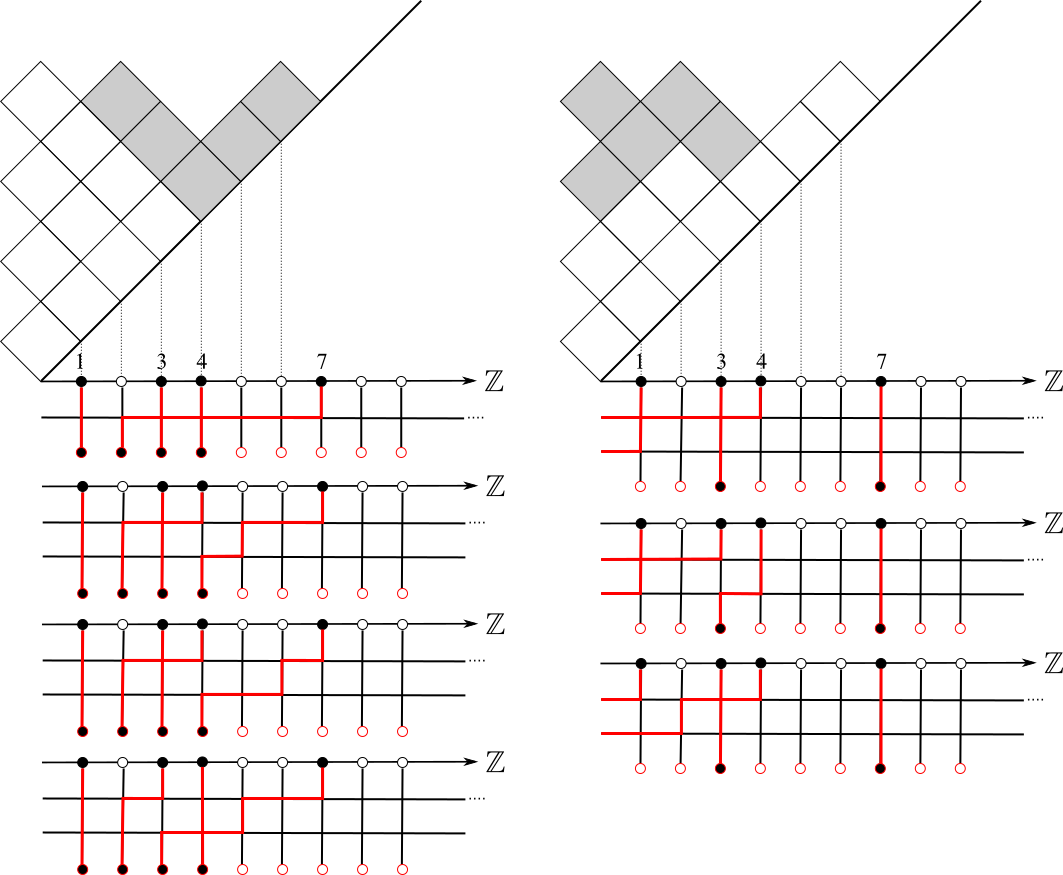} 
\caption{Lattice configurations for the computation of spin characters; see Example \ref{ex:spinchar}.}\label{fig:spin}
\end{figure}

\begin{example}\label{ex:spinchar}\rm
    Let $\lambda=(7,4,3,1)$ and consider $n=5$. Then it follows from \eqref{BFtypeB} that
    \[
    H_5^B\ket{\lambda}=-\phi_{2}\phi_{-7}\ket{\lambda}-\phi_{-4}\phi_{-1}\ket{\lambda}=\ket{4,3,2,1}+\ket{7,3}\;.
    \]
    Here the first term is a connected border strip, case (i), of height 3 and the second a double strip, case (ii). 
    We now compare this result against the expression \eqref{H2Q} using the (adjoint) six-vertex model,
    \[
    2H_5^B=5\bQ^\perp_5-3\bQ^\perp_4\bQ^\perp_1+\bQ^\perp_3\bQ^\perp_2\;.
    \]
    There are four possible lattice configurations for the first term $\nu=(4,3,2,1)$ displayed on the left in Figure \ref{fig:spin} with weights (and multiplicities) $5\times 2,-3\times 2^3,2^3,2^3$ adding to a total of $10-24+16=2$ in agreement with the expression obtained from the formula using the Majorana fermions \eqref{Majorana2}. We note that the six-vertex configuration involves sums over disconnected border strips. 
    
    Analogously, one finds 3 configurations for the second term involving $\nu=(7,3)$ (see the configuration on the right in Figure \ref{fig:spin}) adding to a total of $\q^{-2}(5-3\times 2+2)=2$ which matches the coefficient obtained previously via the Majorana fermions. There are many more terms from allowed lattice configurations which cancel.
\end{example}

Using the results of Stembridge from \cite[Section 7, Thm 7.1]{Stembridge89} for $\Gamma$ we can give now a fermionic formula for the computation of spin-characters using lattice models.
\begin{corollary}
     Let $\mu\in\OP(n)$ be an odd partition and $\lambda\in\SP(n)$, then we have the following expression for the irreducible spin-characters $\varphi^\lambda$ of the symmetric group,
     \begin{equation}\label{H2Green}
\varepsilon_\lambda\;\varphi^\lambda(\mu)=\q^{\ell(\lambda)-\ell(\mu)}X^\lambda(\mu)=
\q^{-\ell(\mu)}\bra{0}H^B_\mu\ket{\lambda}\;,
\end{equation}
where $\varepsilon_\lambda=\sqrt{2}$ if $\lambda$ is odd and $\varepsilon_\lambda=1$ if $\lambda$ is even and the matrix elements of $H^B_\mu=H^B_{\mu_1}H^B_{\mu_2}\ldots$ can be computed using \eqref{H2Q}.
\end{corollary}
\begin{proof}
The assertion is a direct consequence of Theorem \ref{thm:BFQint} and the previous corollary which implies that under the boson-fermion correspondence the operators in \eqref{H2Q} are mapped to power sums when extending the base to $\Q$. Employing Proposition \ref{prop:spinchar} then completes the proof. 
\end{proof}

%
\bibliographystyle{abbrv}
\bibliography{bib.bib}

\end{document}